\documentclass[a4paper,fleqn]{cas-sc}

\usepackage[numbers,sort&compress]{natbib}
\def\tsc#1{\csdef{#1}{\textsc{\lowercase{#1}}\xspace}}
\tsc{WGM}
\tsc{QE}

\usepackage[utf8]{inputenc}
\usepackage[british]{babel}

\usepackage{amsmath,amssymb,amsthm}
\usepackage{mathtools}
\usepackage{enumitem}
\usepackage{xcolor}
\usepackage{hyperref}
\usepackage{todonotes}
\usepackage{algorithm, algpseudocode}
\usepackage{booktabs} 
\usepackage{tabularx}
\usepackage{placeins}

\allowdisplaybreaks
\numberwithin{equation}{section}

\definecolor{seaborngreen}{rgb}{0.3333333333333333, 0.6588235294117647, 0.40784313725490196}
\definecolor{seaborncyan}{rgb}{0.39215686274509803, 0.7098039215686275, 0.803921568627451}
\definecolor{seabornblue}{rgb}{0.2980392156862745, 0.4470588235294118, 0.6901960784313725}
\definecolor{seabornpurple}{rgb}{0.5058823529411764, 0.4470588235294118, 0.6980392156862745}
\definecolor{seabornred}{rgb}{0.7686274509803922, 0.3058823529411765, 0.3215686274509804}
\definecolor{seabornorange}{rgb}{0.958, 0.476, 0.206}
\definecolor{seabornsand}{rgb}{0.8, 0.7254901960784313, 0.4549019607843137}

\newtheorem{theorem}{Theorem}[section]

\newtheorem{lemma}[theorem]{Lemma}

\newtheorem{assumption}[theorem]{Assumption}
\newtheorem{problem}[theorem]{Problem}

\newtheorem{remark}[theorem]{Remark}

\def\Th{\mathcal{T}_h}
\def\c{\mathbf{c}}
\def\ddt{\frac{d}{dt}}
\def\dt{\partial_t}

\def\div{\operatorname{div}}
\def\la{\langle}
\def\ra{\rangle}
\def\vv{\mathbf{v}}
\def\ww{\mathbf{w}}
\def\u{\mathbf{u}}
\def\BB{\mathbf{B}}
\def\CC{\mathbf{C}}
\def\DD{\mathbf{D}}
\def\ZZ{\mathbf{Z}}
\def\tr#1{\mathrm{tr}(#1)}

\DeclarePairedDelimiter{\norm}{\|}{\|}
\DeclarePairedDelimiter{\snorm}{|}{|}
\def\Itau{\mathcal{I}_\tau}

\def\Xh{\mathcal{X}_h}
\def\Vh{\mathcal{V}_h}
\def\Qh{\mathcal{Q}_h}
\def\Mh{\mathcal{M}_h}

\def\RR{\mathbb{R}}
\def\J{\mathbf{J}}
\def\softd{{\leavevmode\setbox1=\hbox{d}%
		\hbox to 1.05\wd1{d\kern-0.4ex{\char039}\hss}}}

\begin{document}
\let\WriteBookmarks\relax
\def\floatpagepagefraction{1}
\def\textpagefraction{.001}

\shorttitle{Energy-stable discretisations for viscoelastic Cahn--Hilliard--Navier--Stokes models}   

\shortauthors{A. Brunk and D. Trautwein}  

\title [mode = title]{Energy-stable discretisations for viscoelastic Cahn--Hilliard--Navier--Stokes models with unmatched densities and coupled elastic energies}  

\author[1]{Aaron Brunk}[orcid=0000-0003-4987-2398]%
\ead{abrunk@uni-mainz.de}

\ead[url]{https://aaronbrunk1.github.io}

\credit{}

\affiliation[1]{organization={Institute of Mathematics, Johannes Gutenberg University Mainz},
            addressline={Staudinger Weg 9}, 
            city={Mainz},
            postcode={55128}, 
            country={Germany}}

\author[2]{Dennis Trautwein}[orcid=0009-0000-5136-4566]
\cormark[2]

\ead{dennis.trautwein@ur.de}

\ead[url]{}

\affiliation[2]{organization={Faculty of Mathematics, University of Regensburg},
            addressline={Universitätsstraße 31}, 
            city={Regensburg},
            postcode={93053}, 
            country={Germany}}
\cortext[2]{Corresponding author}

\begin{abstract}
We present two fully discrete, energy-stable finite element schemes for a
viscoelastic Cahn--Hilliard--Navier--Stokes model with unmatched densities, in
which the elastic energy density may depend on the phase-field variable. The first
scheme applies to general energy densities that are strictly convex in the left
Cauchy--Green tensor, while the second is tailored to separable energies and uses
a transport term that satisfies a discrete chain rule. Both schemes are based on
implicit time integration and standard finite elements. We prove that their
solutions conserve the phase mass and satisfy a discrete energy dissipation
inequality. 
Numerical experiments indicate second-order convergence in space in the
$L^2$-norm and confirm the structure-preserving properties. We further apply the
schemes to two-phase flows with an Oldroyd-B phase, namely the relaxation of a
deformed droplet, the coalescence of two droplets and phase separation, and
illustrate the influence of elastic stresses on the interface dynamics.
\end{abstract}


\maketitle

\section{Introduction}
Complex fluids, including polymer solutions, emulsions, and multiphase flows, require a rigorous understanding of the interplay among hydrodynamics, phase separation, and viscoelasticity \cite{Tanaka1997}. Traditional Navier--Stokes models alone cannot capture the intricate dynamics of such systems, particularly when microstructural effects and interfacial phenomena dominate. To overcome these limitations, researchers have developed coupled models that integrate phase-field methods with viscoelastic fluid dynamics, providing a robust theoretical framework for simulating multiphase viscoelastic flows.

Among these models, the Cahn--Hilliard--Navier--Stokes (CHNS) system, also known as \emph{model~H} \cite{Hohenberg}, has emerged as a powerful approach for describing the evolution of binary fluid mixtures. The Cahn--Hilliard equation \cite{CH_58}, originally proposed to model phase separation in binary alloys, represents interfaces through smooth transitions between phases, avoiding explicit tracking of moving boundaries. Its coupling with the Navier--Stokes equations accounts for both hydrodynamic transport and interfacial dynamics in immiscible or partially miscible mixtures \cite{AndersonMcFaddenWheeler1998}.

The classical CHNS formulation assumes Newtonian fluid behaviour and matching densities. Extensions to unmatched densities employ
different averaged velocities and order parameters \cite{AbelsGG_2012, tenEikelder2024, LowengrubTruskinovsky1998}. For an overview, see \cite{tenEikelder2023}. In this work, we adopt the incompressible two-phase flow formulation introduced by Abels, Garcke, and Grün \cite{AbelsGG_2012}. However, we emphasise that the proposed methodologies may, in principle, be generalised to the quasi-incompressible formulations considered in \cite{tenEikelder2024, AaronMarco}. 

To account for non-Newtonian behaviour, viscoelastic CHNS models supplement the momentum balance with elastic stresses and couple it to constitutive equations, for example, of the Oldroyd-B \cite{Oldroyd_1950}, Giesekus \cite{giesekus_1982}, or FENE-P (finitely extensible nonlinear elastic dumbbell with Peterlin approximation) types \cite{barrett_2018_fene-p}. The resulting interaction between interfacial tension, elastic stresses, and hydrodynamic flow enables the description of droplet elongation, coalescence, and viscoelastic phase separation. 
Viscoelasticity has been incorporated through direct stress-tensor formulations \cite{Helfand, doi1992dynamic, Tanaka1997}, closure approximations of micro--macro models \cite{debiec_suli_2025_viscoelastic3d_defectmeasures}, and continuum mechanical formulations based on the left Cauchy--Green tensor associated with the elastic response \cite{Malek2018}. Although direct coupling between phase separation and elasticity already appears in early work \cite{Helfand, doi1992dynamic}, many formulations use a phase-field-independent elastic energy that is identical across the phases. Mokbel, Abels, and Aland \cite{mokbel_abels_aland_2018} introduced an Oldroyd-B-type model with an explicitly phase-field-dependent elastic energy to represent distinct rheological properties of the phases, and applied it to phase-field approximations of fluid--structure interaction. The existence of solutions to a diffusive version of this model was subsequently studied in \cite{LiuTrautwein}.

These coupled models are relevant to polymer blends, surfactant-laden flows, and biological fluids. Applications include fluid--structure interaction \cite{aznaran_bukac_2026_viscoelastic_error_estimates, mokbel_abels_aland_2018}, coupling to mechanics \cite{schmeller_2023_gradient_flows}, droplet dynamics and polymeric fluids \cite{yue_feng_liu_shen_2004, yue_feng_liu_shen_2005, sieber_2020}, and biological tumour growth \cite{GKT_2022_viscoelastic, GT_2023_DCDS}. 
Alongside phase-field approaches, viscoelastic two-phase flows have been approximated using front tracking \cite{GNT_2024, IZBASSAROV2015122}, lattice Boltzmann methods \cite{phanthien_2019_viscoelastic}, level-set methods \cite{pillapakkam_2001_viscoelastic}, and volume-of-fluid methods \cite{bonito_2006_viscoelastic, renardy_2005_viscoelastic, BotheNPB_2022_viscoelastic}.

For the CHNS system with matching densities, numerous energy-stable
and convergent discretisations are available; see the recent review \cite{enumath2025} and the references therein. For the Abels--Garcke--Gr\"un (AGG) model \cite{AbelsGG_2012} with unmatched densities, energy-stable schemes have been proposed in \cite{GARCKE, grun2014two}, while convergence properties have been investigated in \cite{chen2025optimal, grun2013convergent, grun2016fully}. Structure-preserving discretisations that additionally preserve bounds on the phase-field variable have been developed in \cite{acosta2023property}. Further numerical approaches to quasi-incompressible models are presented in \cite{AaronMarco}.

For purely viscoelastic systems without Cahn--Hilliard coupling, suitable
discretisations have been developed in \cite{barrett_boyaval_2009, barrett_2018_fene-p, T_2024_Enumath}. Schemes for coupled systems with phase-field-independent elastic energies are studied in \cite{GKT_2022_viscoelastic,GT_2023_DCDS,sieber_2020}.
A key ingredient in the latter works is a discrete chain rule for the convective terms in the viscoelastic constitutive equations. In two space dimensions, an additional $L^2$-like structure is often available. This structure is used in existence proofs \cite{Constantin2012, Lukacova2015} and in stable, provably convergent numerical methods \cite{barrett_boyaval_2009, Lukacova17a}. 
In contrast to approaches relying on diffusive regularisations or artificial cut-offs, convergence along subsequences in two space dimensions has recently been established for the viscoelastic Giesekus model without either modification \cite{ST_2025}.

The simultaneous treatment of unmatched densities and general elastic energies coupled to the phase-field variable remains a gap in these numerical developments. To our knowledge, energy-stable discretisations for this strongly coupled model class are not yet available. In this work, we extend the model of Mokbel, Abels, and Aland \cite{mokbel_abels_aland_2018} to general elastic energy densities and examine its mathematical structure and the implications of phase-dependent elasticity.
We construct two fully discrete schemes based on implicit time integration and standard finite elements. The first scheme applies to general elastic energy densities that are strictly convex in the left Cauchy--Green tensor. The second scheme is tailored to separable energies, i.e., products of a phase-dependent elastic modulus and an energy density of the left Cauchy--Green tensor, and uses a transport term that satisfies a discrete chain rule. We prove that solutions of both schemes conserve the phase mass and satisfy a discrete energy dissipation inequality.
Numerical experiments with unmatched densities indicate second-order convergence in space in the $L^2$-norm. We further apply the schemes to two-phase flows with an Oldroyd-B phase, namely the relaxation of a deformed droplet, the coalescence of two droplets and phase separation.
These results provide a numerical framework for investigating the interaction between phase separation, viscoelasticity, and hydrodynamics in mixtures with unmatched densities.

The manuscript is organised as follows. In Section~\ref{sec:Model}, we introduce the continuous model and detail its associated energy structure. Section~\ref{sec:Not} discusses suitable choices for the total energy, introduces thermodynamically compatible operators for stress diffusion, and establishes the primary notation used throughout the paper. In Sections~\ref{sec:time} and~\ref{sec:Full}, we derive time-discrete and fully discrete approximations, respectively. These numerical schemes preserve the fundamental thermodynamic structures of the continuous system, namely, mass conservation and energy dissipation, thereby ensuring the energy stability of the resulting methods.
In Section~\ref{sec:exp}, we present numerical experiments. We first study the experimental order of convergence and compare the two schemes. We then consider the relaxation of a deformed droplet, the coalescence of two touching droplets, and phase separation with a viscoelastic phase, and examine the influence of the elastic stresses and the structure-preserving properties of the schemes.

\section{Model equations}\label{sec:Model}

The governing system of equations was originally derived in \cite{mokbel_abels_aland_2018} to approximate fluid--structure interaction using the Oldroyd-B model. Here, we generalise this framework to accommodate arbitrary elastic energy densities. The structure of the viscoelastic stress tensor in the absence of a phase-field variable is well established in the literature and can, for instance, be derived via the GENERIC formalism \cite{MACKAY201959}.

The model consists of a coupled system of partial differential equations governing the evolution of the incompressible, volume-averaged mixture velocity $\vv\colon\, (0,T)\times\Omega\to\RR^d$, the left Cauchy--Green (or conformation) tensor $\BB\colon\, (0,T)\times\Omega\to\RR^{d\times d}_{\operatorname{sym}}$, the phase-field variable $\phi\colon\, (0,T)\times\Omega\to\RR$, and the auxiliary chemical potential $\mu\colon\, (0,T)\times\Omega\to\RR$. In this context, the phase-field variable $\phi$ typically corresponds to the local volume fraction of the fluid phases. The system is formulated on a bounded Lipschitz domain $\Omega\subset\RR^d$, for $d\in\{2,3\}$, up to a final time $T > 0$, and reads:
\begin{subequations}\label{eq:AGG}
\begin{align}
     \label{eq:AGGmom} 
     \dt(\rho(\phi)\vv) &+ \div(\vv\otimes(\rho(\phi)\vv+\J)) - \div(\nu(\phi)\mathbb{D}\vv) 
     +\div(p\mathbf{I} + \gamma\nabla\phi\otimes\nabla\phi-2\partial_\BB W(\phi,\BB)\BB)  = 0, 
     \\
     \div(\vv) & = 0, \label{eq:AGGcont}
     \\
     \dt\BB &+ (\vv\cdot\nabla)\BB - \nabla\vv\BB - \BB\nabla\vv^\top + \beta(\phi)\BB\partial_\BB W(\phi,\BB) + \mathcal{F}(\phi,\BB)= 0, \label{eq:AGGvisco}\\
     \dt \phi &+ \vv\cdot\nabla\phi - \div(m(\phi)\nabla\mu) = 0,\label{eq:AGGphase}\\
     \mu & = -\gamma\Delta\phi + \Psi'(\phi) + \partial_\phi W(\phi,\BB). \label{eq:AGGchem}
\end{align}
\end{subequations}

In the general scenario with unmatched densities, the mixture density $\rho(\phi)$, the dynamic viscosity $\nu(\phi)$, and the diffusive mass flux $\mathbf{J}$ are defined by:
\begin{align*}
    \rho(\phi) &\coloneqq \frac{\rho_1-\rho_{-1}}{2}\phi + \frac{\rho_1+\rho_{-1}}{2},\qquad  
    \nu(\phi)\coloneqq \frac{\nu_1-\nu_{-1}}{2}\phi + \frac{\nu_1+\nu_{-1}}{2}, 
    \\
    \mathbf{J} &\coloneqq \frac{\rho_{-1}-\rho_1}{2}m(\phi)\nabla\mu 
    = -\rho'(\phi) m(\phi) \nabla\mu,
\end{align*}
and $\mathbb{D}\vv \coloneqq \frac{1}{2}(\nabla\vv+\nabla\vv^\top)$ denotes the symmetric velocity gradient. The parameter $\gamma$ and the parametric functions $\beta(\phi)$ and $m(\phi)$ are the interfacial energy coefficient, relaxation rate, and phase-field mobility, respectively. The term $\mathcal{F}(\phi,\BB)$ denotes an abstract operator accounting for stress diffusion.

We introduce the energy $E(\vv,\BB,\phi)$ and accordingly the free energy density $e$ as
\begin{align}
    e(\phi,\BB) &\coloneqq W(\phi,\BB) + \frac{\gamma}{2}|\nabla\phi|^2 + \Psi(\phi), \qquad \qquad 
    E(\vv,\BB,\phi) \coloneqq \int_\Omega 
    \Big( \frac{\rho(\phi)}{2}|\vv|^2 
    + e(\phi,\BB) \Big) \mathrm{d}x. 
\end{align}
The total energy comprises the kinetic energy density $\frac{1}{2}\rho(\phi)|\vv|^2$, the elastic energy density $W(\phi,\BB)$, 
and the Ginzburg-Landau mixing energy density $\frac{\gamma}{2} |\nabla\phi|^2 + \Psi(\phi)$ accounting for phase-separation. Hence, the chemical potential $\mu = \delta_\phi E(0,\BB,\phi)$ is the variational derivative of the free energy and not the full energy.

For convenience, Table~\ref{tab:model_quantities} summarises the principal unknowns, material parameters, constitutive functions, and derived quantities appearing in the model.

\begin{table}[pos=!htbp]
\centering
\begin{tabular}{@{}ll@{\qquad}ll@{}}
\toprule
\textbf{Symbol} & \textbf{Description} &
\textbf{Symbol} & \textbf{Description} \\
\midrule
\multicolumn{4}{@{}l}{\textit{Primary unknowns}}\\
$\vv$ & Mixture velocity & $p$ & Pressure \\
$\BB$ & Conformation tensor & $\phi$ & Phase-field variable \\
$\mu$ & Chemical potential & & \\
\addlinespace
\multicolumn{4}{@{}l}{\textit{Parameters and model functions}}\\
$\rho(\phi)$ & Mixture density & $\nu(\phi)$ & Dynamic viscosity \\
$\gamma$ & Interfacial energy & $\Psi(\phi)$ & Bulk mixing energy \\
$W(\phi,\BB)$ & Elastic energy density & $m(\phi)$ & Phase-field mobility \\
$\beta(\phi)$ & Relaxation rate & $\mathbb D\vv$ & Symmetric velocity gradient \\
$\mathbf J$ & Diffusive mass flux & $\mathcal{F}(\phi,\BB)$ & Stress diffusion operator \\
$e(\phi,\BB)$ & Free energy density &  $\varepsilon$ & Stress diffusion coefficient \\
$E(\vv,\BB,\phi)$ & Total energy functional & & (see Section~\ref{subsec:stressdiff}) \\
\bottomrule
\end{tabular}
\caption{Overview of the principal quantities appearing in
the governing system \eqref{eq:AGG}.}
\label{tab:model_quantities}
\end{table}

Subject to physical assumptions on the coefficient functions (cf.~Assumption~\ref{Assumptions}) and appropriate boundary conditions (cf.~Assumption~\ref{ass:boundary}), which we discuss in the next section, the system formally satisfies a thermodynamic dissipation inequality. Specifically, the energy decreases over time according to the law:
\begin{align}
  \frac{\mathrm{d}}{\mathrm{d}t} E(\vv,\BB,\phi) 
  &= - \int_\Omega \Big( \nu(\phi) |\mathbb{D}\vv|^2 + m(\phi)|\nabla\mu|^2 + \beta(\phi)\left( \BB \partial_\BB W(\phi,\BB)\right): \partial_\BB W(\phi,\BB)
  \notag
  \\*
  &\qquad\qquad+ \mathcal{F}(\phi,\BB) : \partial_\BB W(\phi,\BB)  \Big) \mathrm{d}x \leq 0 . 
\end{align}

The operator $\mathcal{F}(\phi,\BB)$, which appears in both the conformation tensor evolution \eqref{eq:AGGvisco} and the associated energy dissipation law, serves as a placeholder for a thermodynamically consistent stress diffusion mechanism. We discuss explicit choices for this operator in detail in Subsection~\ref{subsec:stressdiff}.

\section{Preliminaries and reformulation}\label{sec:Not}

\subsection{Notation}

We consider the above system on a Lipschitz domain $\Omega\subset\RR^d$ with space dimension $d\in\{2,3\}.$ 
Vector-valued and matrix-valued quantities are written in bold lowercase and bold uppercase, respectively. We denote the sets of symmetric and symmetric positive-definite
matrices by $\RR^{d\times d}_{\mathrm{sym}}$ and $\RR^{d\times d}_{\mathrm{spd}}$.
The Euclidean and Frobenius inner products are denoted by $\vv\cdot\ww=\vv^\top\ww$ for $\vv,\ww\in\mathbb{R}^d$ and $\BB:\CC=\tr{\BB^\top\CC}$ for $\BB,\CC\in\mathbb{R}^{d\times d}$, respectively, where $\tr{\BB}$ denotes the trace of $\BB$.
The corresponding norms are both denoted by $\snorm{\cdot}$.
We write $\mathbf0$ for the zero vector or matrix and $\mathbf I$ for the identity matrix.
The tensor products used below are defined component-wise by $(\vv\otimes\ww)_{i,j} = \vv_i \ww_j$, $i,j\in\{1,\dots,d\}$, and $(\BB \otimes\vv)_{i,j,k} = \vv_k \BB_{i,j}$, $i,j,k\in\{1,\dots,d\}$, where $\vv,\ww\in\mathbb{R}^d$ and $\BB\in\mathbb{R}^{d\times d}$. 

For vector and matrix fields, we use the conventions $(\nabla\vv)_{ij}=\partial_{x_j} \vv_i$, $(\nabla\BB)_{ijk}=\partial_{x_k} \BB_{ij}$, $\div\vv=\sum_{j=1}^d\partial_{x_j} \vv_j$, and $(\div\BB)_i=\sum_{j=1}^d\partial_{x_j} \BB_{ij}$.
In particular, we define $\div(\BB\otimes\vv) =\sum_{j=1}^d\partial_{x_j}( \vv_j\BB)$ and $(\vv\cdot\nabla)\BB =\sum_{j=1}^d v_j\partial_{x_j}\BB$.
For matrix fields $\BB,\CC$, we set $\nabla\BB:\nabla\CC :=\sum_{k=1}^d (\partial_{x_k}\BB):(\partial_{x_k}\CC)$.
For symmetric matrices $\BB,\CC$ and any matrix $\DD$, we use the identity
\begin{equation}\label{eq:pairing_O1}
    (\DD\BB):\CC=\tr{\DD\BB \CC}
    =\tr{\BB \CC\DD}=(\CC\BB):\DD.
\end{equation}

We use the standard Lebesgue and Sobolev spaces $L^p(\Omega)$ and $W^{k,p}(\Omega)$, $p\in[1,\infty]$, $k\geq 0$, with norms $\norm{\cdot}_{0,p}$ and $\norm{\cdot}_{k,p}$. For $p=2$, we write $H^k(\Omega)=W^{k,2}(\Omega)$ and $\norm{\cdot}_k=\norm{\cdot}_{k,2}$. The domain $\Omega$ is omitted when clear from the context.
For $s\geq0$, we use the convention $H^{-s}(\Omega):=H^s(\Omega)'$, with dual norm
\begin{align} \label{eq:dualnorm}
    \norm{r}_{-s} = \sup \left\{ \frac{\la r, v\ra}{\|v\|_{s}} \mid v \in H^s(\Omega) \setminus \{0\} \right\}.
\end{align}
The notation $\la\cdot,\cdot\ra$ denotes both the duality pairing and the $L^2$ inner product, as appropriate. For vector and matrix fields, the latter uses the Euclidean and Frobenius inner products, respectively.
We write $L^2(\Omega)^{d\times d}_{\mathrm{sym}} = \{\BB\in L^2(\Omega)^{d\times d} \mid \BB(x)\in\RR^{d\times d}_{\mathrm{sym}} \text{ for a.e. }x\in\Omega\}$, and the notation $H^1(\Omega)^{d\times d}_{\mathrm{sym}}$ is understood analogously.
The velocity spaces $\mathcal X \subset H^1(\Omega)^d$ and $L^2_{\mathrm{div}}(\Omega)^d \subset L^2(\Omega)^d$ are defined after Assumption~\ref{ass:boundary}, according to the boundary conditions under consideration.
For a Banach space $X$, we abbreviate the Bochner spaces by $L^p(X):=L^p(0,T;X)$ and $W^{k,p}(X):=W^{k,p}(0,T;X)$.

To abbreviate the transport terms, we introduce the trilinear forms for the scalar-valued, the vector-valued and the matrix-valued cases
\begin{align*}
    \c(\ww;a,b) = \la \ww, \nabla a \cdot b \ra, \quad  
    \c(\ww;\vv,\u) = \la (\ww\cdot\nabla)\vv, \u \ra, 
    \quad \c(\ww;\BB,\CC) = \sum_{i,j=1}^d \c(\ww;\BB_{ij},\CC_{i,j}) ,
\end{align*}
for any $a,b\in H^1(\Omega)$, $\ww, \vv, \u \in H^1(\Omega)^d$, and $\BB, \CC \in H^1(\Omega)^{d\times d}$. 
During the weak formulation, we will also employ the well-known skew-symmetric form given by
\[
 \mathbf c_\mathrm{skw}(\ww;\vv,\mathbf{u}) 
 = \frac12\{\mathbf c(\ww;\vv,\mathbf{u}) - \mathbf c(\ww;\mathbf{u},\vv)\},
 \qquad \text{ where} \quad \mathbf c_\mathrm{skw}(\ww;\vv,\vv)=0,
\]
for all $\ww, \vv, \u \in H^1(\Omega)^d$.
In the following subsection, we also use several properties of the so-called entropy variables and their connection to the Legendre transform for matrix-valued functions. 

\subsection{Model parameters and assumptions}

Throughout this manuscript, we impose the following assumptions on the model parameters, constitutive functions, and initial data.

\begin{assumption} \label{Assumptions} ~\\[-0.3cm]
\begin{enumerate}[label=\textup{(A\arabic*)}, ref=A\arabic*, leftmargin=1.2cm,series=assA] \itemsep.1em
\item 
$\Psi\in C^2(\RR,\RR)$ is bounded from below. 

\item 
The elastic energy $W\colon\mathbb{R}\times \mathcal{U}\to \RR$ is $C^2$ and bounded from below. For each fixed $\phi$, $W(\phi,\cdot)$ is convex and $\mathcal{U}\subset \mathbb{R}^{d\times d}_{\operatorname{sym}}$ is a convex domain of admissibility. We assume that the matrix function $W(\phi,\cdot)$ is defined via its spectral decomposition, cf. Subsection \ref{sec:mat}.

\item  The parameters
$\gamma, \rho_1, \rho_{-1}, \nu_1, \nu_{-1}, \varepsilon>0$ are fixed and $(\vv_0,\BB_0,\phi_0)\in L^2_{\mathrm{div}}(\Omega)^d \times L^2(\Omega)^{d\times d}_{\mathrm{sym}} \times H^1(\Omega)$, with $\BB_0(x)\in\mathcal U$ for almost every $x\in\Omega$. Furthermore, we require finite-energy initial data, i.e., $E(\vv_0,\BB_0,\phi_0) <\infty.$ 

\item 
In the separable case $W(\phi,\BB)=\kappa(\phi)\tilde W(\BB)$ we additionally require $0 < \kappa_{-1} \leq \kappa(s) \leq \kappa_1 $ for $\kappa_{-1},\kappa_1 > 0$ and $\tilde W(\BB)\colon\mathcal{U}\to \RR$ strictly convex.

\item $m(s),\beta(s) \in C^0(\RR;\RR_{>0})$ satisfy $
x_{-1}\leq x(s)\leq x_1$ with $x_{-1},x_1>0$ where $x \in \{m,\beta\}$.
\end{enumerate}
\end{assumption}

In the following, we say a matrix $\BB \in\mathbb{R}^{d\times d}_{\mathrm{sym}}$ is admissible if $\BB\in\mathcal U$.
A tensor field is called admissible if it takes values in $\mathcal U$ almost everywhere.
For example, the admissible domain for the FENE-P energy (see Section~\ref{sec:elastic-energies}) is
\begin{align*}
    \mathcal U
    =\{\BB\in\mathbb R^{d\times d}_{\mathrm{spd}} \mid
        \operatorname{tr}(\BB)<b_\infty\}.
\end{align*}

\subsection{Matrix-valued functions and dual representations}\label{sec:mat}

Let $\operatorname{dom}(g) \subset \mathbb{R}$ be an open interval, and let $g\colon\, \operatorname{dom}(g) \to \mathbb{R}$ be a continuously differentiable, strictly convex scalar function. 
This functional assignment naturally extends to the space of real symmetric matrices. 
Specifically, let $\BB \in \mathbb{R}^{d\times d}_{\operatorname{sym}}$ admit the spectral decomposition $\BB = \mathbf{U} \mathbf{D} \mathbf{U}^\top$, where $\mathbf{U} \in \mathbb{R}^{d\times d}$ is orthogonal and $\mathbf{D} \in \mathbb{R}^{d\times d}$ is the diagonal matrix of eigenvalues $\mathbf{D}_{ii}$. Provided $\mathbf{D}_{ii} \in \operatorname{dom}(g)$ for all $i \in \{1,\ldots,d\}$, the matrix-valued function $g(\BB) \in \mathbb{R}^{d\times d}_{\operatorname{sym}}$ is defined via
\begin{align}
    g(\BB) \coloneqq \mathbf{U} g(\mathbf{D}) \mathbf{U}^\top,
\end{align}
where the diagonal components are given by $g(\mathbf{D})_{ij} \coloneqq \delta_{ij}\, g(\mathbf{D}_{ii})$. This directly implies that $\BB$ and the functional derivative of $g$ commute with each other.

The strict convexity of $g$ implies that its derivative $g'$ is strictly monotonically increasing and, consequently, injective. It follows that there exists a continuously differentiable and strictly convex primitive function $F \colon \operatorname{dom}(F) \to \mathbb{R}$, with $\operatorname{dom}(F)\subset\mathbb{R}$, whose derivative $F'$ corresponds to the inverse function of $g'$, thereby satisfying
\begin{align}
    F' = [g']^{-1}, \quad \text{i.e.,} \quad F' \circ g' = \operatorname{id}. \label{eq:F_id}
\end{align}
Extending these mappings to matrix-valued functions yields a chain rule identity under the introduction of the conjugate entropy variable $\mathbf{Z} \coloneqq \partial_{\BB} \, \tr{g(\BB)} = g'(\BB)$, expressed as
\begin{align}
    \partial_{x_j} \operatorname{tr}(F(\mathbf{Z}))
    = \BB : \partial_{x_j} g'(\BB) \qquad \forall \, j\in\{1,\ldots,d\}.
    \label{eq:chain_entropy_simple}
\end{align}
This identity is verified by directly computing the derivative $\partial_{x_j} \operatorname{tr}(F(g'(\BB))) = F'(g'(\BB)) : \partial_{x_j} g'(\BB)$ and subsequently applying the inversion property $F'(g'(\BB)) = \BB$ inherited from \eqref{eq:F_id}.

Since $g$ is continuously differentiable and strictly convex, the scalar mapping $F\colon\, \operatorname{dom}(F)\to\mathbb{R}$ coincides, up to an additive constant, with the standard Legendre--Fenchel transform of $g$, defined by
\begin{align}
    \label{eq:energy_dual_scalar}
    g^*(z) \coloneqq \sup_{b \in \operatorname{dom}(g)} 
    \left( z b - g(b) \right)
    \quad \forall \, z\in 
    \operatorname{dom}(g^*) \coloneqq \{ y \in \mathbb{R} \mid g^*(y) < +\infty \}.
\end{align}
The strict convexity of $g^*$ is inherited directly from $g$. Noting that $(g^*)'(z) = (g')^{-1}(z) = F'(z)$, the supremum in \eqref{eq:energy_dual_scalar} is uniquely attained at $b = (g')^{-1}(z)$. Consequently, the Legendre transform can be recast in terms of the primal variable as
\begin{align}
    g^{\sharp}(b) \coloneqq g^*(g'(b)) = g'(b) b - g(b) \quad \forall\, b\in\operatorname{dom}(g) \subset\mathbb{R}.
\end{align}

Now, let $G \colon\, \operatorname{dom}(G)\to\mathbb{R}$ denote a strictly convex and continuously differentiable function defined over a convex domain $\operatorname{dom}(G) \subset \mathbb{R}^{d\times d}_{\operatorname{sym}}$. The dual functional for $G$, expressed in terms of the primal variable, reads
\begin{align}\label{eq:energy_dual}
    G^{\sharp}(\mathbf{B}) \coloneqq \partial_{\mathbf{B}}G(\mathbf{B}) : \mathbf{B} - G(\mathbf{B}) 
    \quad \forall\, \mathbf{B} \in \operatorname{dom}(G).
\end{align}
Differentiating \eqref{eq:energy_dual} with respect to the spatial coordinates yields the identity
\begin{align}
\label{eq:chain_entropy}
    \partial_{x_j} G^{\sharp}(\mathbf{B})= \mathbf{B} : \partial_{x_j} \partial_{\mathbf{B}}G(\mathbf{B})  \qquad \forall\, j\in\{1,\ldots,d\}.
\end{align}

\subsection{Elastic energy densities and their duals}
\label{sec:elastic-energies}
In this paper, we will construct numerical methods that are valid for a broad class of elastic free energies. The main assumption in the manuscript is that the elastic free energy with respect to $\BB$ is strictly convex on $\mathcal{U}$, i.e. the set of positive definite and symmetric matrices or a convex subset of it.

Inspired by the phase-field approach, a natural material-dependent elastic energy is given by $\kappa(\phi)\tilde W(\BB)$, i.e., both materials have the same form of elastic energy with physically different coefficients. We use this special structure of the elastic energy to derive valid numerical approximations, based on the discrete chain rule techniques developed in \cite{barrett_boyaval_2009, barrett_2018_fene-p, GT_2023_DCDS}. Apart from that, we also allow for a general $\phi$-dependency. In this case, the techniques from these works do not seem applicable. Hence, for such elastic energies, we will develop different numerical approximations, which do not rely on discrete chain rules.

\medskip
We now discuss the application to several cases from the literature.
\begin{enumerate}[leftmargin=0.8cm] 
\itemsep.5em
\item The constitutive assumption on the elastic energy stems from frame-indifference and isotropy, which reduces the elastic energy dependence essentially to the invariants of $\BB$. Frame-indifference also allows retaining the connection between the left Cauchy--Green tensor $\BB$ and its representation as $\BB=\mathbf{F}\mathbf{F}^\top$ on the energy level, i.e., frame-indifference implies that $\hat W(\mathbf{F})=W(\mathbf{F}\mathbf{F}^\top)$ \cite{Ciarlet2021}. This holds regardless of poly-convexity or convexity assumptions, since they do not carry over without additional assumptions like monotonicity. A simple example is $W(\BB)=-\tr{\BB}$ which is convex, while $\hat W(\mathbf{F})=-\snorm{\mathbf{F}}^2$ is concave. 

\item A common example within this framework is given by the trace functional $\tilde{W}(\mathbf{B}) \coloneqq \operatorname{tr}(g(\mathbf{B}))$, where $g\colon\, \operatorname{dom}(g) \to \mathbb{R}$ is a continuously differentiable, strictly convex scalar function with $\operatorname{dom}(g) \subset (0,\infty)$ being an open interval. By construction, $\tilde{W}(\mathbf{B})$ depends exclusively on the spectrum of $\mathbf{B}$ and remains invariant under orthogonal transformations of the underlying eigenvectors. Under these conditions, the functional $\tilde{W}(\mathbf{B})$ is strictly convex on (a subset of) the set of symmetric positive definite matrices (see, e.g., \cite{Ball1976}). For this specific choice of $\tilde{W}(\mathbf{B})$, a straightforward evaluation utilising the inversion property \eqref{eq:F_id} reveals that $\tilde{W}^{\sharp}(\mathbf{B}) = \operatorname{tr}(g^*(g'(\mathbf{B})))$, which coincides with $\operatorname{tr}(F(g'(\mathbf{B})))$ up to an additive constant. 

\item For the Oldroyd-B model \cite{barrett_boyaval_2009}, the scalar function is $g(b) = \frac{1}{2}(b - \ln b - 1)$ for $b > 0$. The derivative is $g'(b) = \frac{1}{2}(1 - b^{-1})$. The inverse map and its corresponding primitive are:
\begin{align*}
    F'(z) = (g')^{-1}(z) = \frac{1}{1- 2z},
    \quad
    F(z) = -\frac12 \ln(1-2z), 
    \quad \forall\, z\in (-\infty, \frac12).
\end{align*}
Extended to symmetric matrices, we define the energy density $\tilde{W}(\BB) = \tr{g(\BB)} = \frac12 \tr{\BB - \ln\BB - \mathbf{I}}$. The entropy variable is $\ZZ \coloneqq \partial_{\BB} \tilde{W}(\BB) = \frac12 (\mathbf{I} - \BB^{-1})$ and we define the dual energy by the primitive
\begin{align*}
    \tr{F(\ZZ)} 
    = -\frac{1}{2}\tr{\ln(\mathbf{I} - 2\ZZ)}
    = -\frac{1}{2}\tr{\ln(\BB^{-1})}
    = \frac12 \tr{\ln(\BB)}
    = \tilde{W}^{\sharp}(\BB).
\end{align*}

\item A stabilised energy density suitable for existence analysis was proposed in \cite{bathory_2021_viscoelastic_3D} and is given by $\tilde{W}(\BB) = (1-\tilde\beta) \tr{\BB - \ln\BB - \mathbf{I}} + \frac{1}{2} \tilde\beta |\BB - \mathbf{I}|^2$, where $\tilde\beta\in(0,1)$ is a constant. Starting from the scalar function $g(b) = (1-\tilde\beta)(b - \ln b - 1) + \frac{1}{2}\tilde\beta(b-1)^2$ for $b>0$, we compute its derivative $ g'(b) = (1-\tilde\beta)\left(1 - \frac{1}{b}\right) + \tilde\beta(b - 1)$. Setting $z = g'(b)$ and solving the resulting quadratic equation $\tilde\beta b^2 + (1 - 2\tilde\beta - z)b - (1-\tilde\beta) = 0$ for the positive root yields the inverse map $F'(z)$, from which a primitive $F(z)$ can be computed. 
More conveniently, we use \eqref{eq:energy_dual} to explicitly write the dual energy in terms of the conformation tensor $\BB$:
\begin{align*}
    \tilde{W}^{\sharp}(\BB) = (1-\tilde\beta) \tr{\ln\BB} + \frac{1}{2}\tilde\beta \tr{\BB^2 - \mathbf{I}} .
\end{align*}

\item Let $b_\infty>d$ be given. The FENE-P energy density \cite{barrett_2018_fene-p} is defined via $\tilde{W}(\BB) = - \frac{b_\infty}{2} \ln\left( 1-\frac{\tr{\BB}}{b_\infty}\right) - \frac{1}{2} \tr {\ln(\BB)} - \frac{d}{2}$ for all $\BB \in \mathbb{R}^{d\times d}_{\mathrm{spd}}$ with $\tr{\BB}<b_\infty$, which is strictly convex on its domain of definition. We compute the dual energy evaluated directly in the primal variable $\BB$ via \eqref{eq:energy_dual}, where
\begin{align*}
    \partial_{\BB} \tilde{W}(\BB) 
    = \frac{1}{2} \lambda(\BB) \mathbf{I} - \frac{1}{2} \BB^{-1}, 
    \quad 
    \lambda(\BB) \coloneqq \left( 1 - \frac{\tr{\BB}}{b_\infty} \right)^{-1} .
\end{align*}
This gives rise to 
\begin{align*}
    \tilde{W}^{\sharp}(\BB)
    = \frac{b_\infty}{2}\big(\lambda(\BB) - 1 - \ln \lambda(\BB)\big) + \frac{1}{2} \tr{\ln(\BB)}.
\end{align*}

\item The Peterlin energy density \cite{brunk_2022_3d} is given by $\tilde{W}(\BB) = \frac{1}{4} \tr{\BB}^2 - \frac{1}{2} \tr{\ln (\BB)} - \frac{d}{4}$ for all symmetric positive definite matrices $\BB\in\mathbb{R}^{d\times d}$. As with the FENE-P model, we compute the dual energy evaluated directly by \eqref{eq:energy_dual}, where
\begin{align*}
    \partial_{\BB} \tilde{W}(\BB) = \frac{1}{2} \tr{\BB} \mathbf{I} - \frac{1}{2} \BB^{-1}. 
\end{align*}
Hence, we have
\begin{align*}
    \tilde{W}^{\sharp}(\BB) = \frac{1}{4} \tr{\BB}^2 + \frac{1}{2} \tr{\ln (\BB)} - \frac{d}{4} .
\end{align*}
\end{enumerate}

\subsection{Stress diffusion}\label{subsec:stressdiff}
In this subsection, we discuss admissible formulations for the stress diffusion operator $\mathcal{F}(\phi,\BB)$ that are compatible with the second law of thermodynamics, specifically the requirement of energy dissipation. To ensure thermodynamic consistency, the operator must satisfy the dissipation inequality $\langle \mathcal{F}(\phi,\BB), \frac{\delta E}{\delta\BB} \rangle \geq 0$ under appropriate boundary conditions. For the sake of simplicity, we assume periodic boundary conditions in the following discussion. Extensions to non-periodic domains are addressed subsequently.

When the elastic energy density is independent of the phase-field variable, i.e., $W(\phi,\BB) = \tilde{W}(\BB)$, the standard choice employed in the literature is the elliptic operator $\mathcal{F}(\phi,\BB) = -\varepsilon\Delta\BB$, see, e.g., \cite{barrett_boyaval_2009, barrett_2018_fene-p, Brunk_Lukacova_2021}. The required non-negativity follows directly from the convexity of $\tilde{W}$, under suitable boundary conditions, as integration by parts yields
\begin{align*}
    \varepsilon\left\langle -\Delta\BB, \partial_\BB \tilde W(\BB)\right\rangle 
    = \varepsilon\left\langle \nabla\BB, \partial^2_\BB \tilde W(\BB) \nabla\BB \right\rangle \geq 0.
\end{align*}

However, if the elastic energy depends on $\phi$, this simple Laplacian formulation generally fails, as integration by parts introduces additional terms involving gradients of the phase-field variable. For a separable elastic energy density of the form $W(\phi,\BB) = \kappa(\phi)\tilde{W}(\BB)$, one may compensate for the phase-field dependence by choosing $\mathcal{F}(\phi,\BB) = -\varepsilon\frac{1}{\kappa(\phi)}\Delta\BB$. This specific scaling ensures the correct dissipation sign (cf.~\cite{LiuTrautwein}):
\begin{align*}
    \varepsilon\left\langle -\tfrac{1}{\kappa(\phi)}\Delta\BB, \kappa(\phi)\partial_\BB\tilde W(\BB)\right\rangle = \varepsilon\left\langle \nabla\BB, \partial^2_\BB \tilde W(\BB) \nabla\BB \right\rangle \geq 0.
\end{align*}
Nevertheless, for more general, non-separable energy densities $W(\phi,\BB)$, this modified structure remains insufficient to guarantee a valid stress diffusion operator.

To address the fully general case, we propose the symmetric differential operator
\begin{align*}
    \mathcal{F}(\phi,\BB) \coloneqq - \varepsilon\left( \BB \Delta \left( \BB\partial_\BB W(\phi,\BB)\right) + \Delta\left(\BB\partial_\BB W(\phi,\BB)\right)\BB \right).
\end{align*}
Integration by parts readily verifies that this operator intrinsically guarantees positive energy dissipation:
\begin{align*}
    \left\langle \mathcal{F}(\phi,\BB), \partial_\BB W(\phi,\BB) \right\rangle = 2\varepsilon \norm*{\nabla\left(\BB\partial_\BB W(\phi,\BB)\right) }_{0}^2 \geq 0.
\end{align*}

Although this choice may seem unconventional at first, its structure is physically motivated. Consider the standard Oldroyd-B model, where the energy density is given by $W(\BB)=\tfrac{1}{2}(\tr{\BB} - \tr{\ln\BB} - d)$. In this case, we have $\BB\partial_\BB W(\BB) = \tfrac{1}{2}(\BB - \mathbf{I})$, and our proposed operator reduces to $-\tfrac{\varepsilon}{2}(\BB\Delta\BB + (\Delta\BB)\BB)$. This precisely matches the stress diffusion mechanism proposed by M\'{a}lek et al.~\cite{Malek2018} for Oldroyd-B fluids. This is the only form of the above in which the dissipation rate is proportional to the stress tensor. In contrast, simple Laplacian formulations generally dissipate the left Cauchy--Green tensor.

Throughout the remainder of this manuscript, we adopt this generalised choice for $\mathcal{F}(\phi,\BB)$, noting that other specific forms may be substituted when appropriate simplifying assumptions regarding the energy density hold.

To make the above energetic computations rigorous, we consider two different sets of boundary conditions.
\begin{assumption} \label{ass:boundary} ~
\begin{enumerate}[label=\textup{(B\arabic*)}, ref=B\arabic*, leftmargin=1.2cm] \itemsep.1em
\item 
The domain is equivalent to the $d$-dimensional flat torus, $\Omega\equiv\mathbb{T}^d$, i.e. we employ periodic boundary conditions.

\item 
$\vv\vert_{\partial\Omega} = \mathbf{0}$, $\nabla\phi\cdot\mathbf{n}\vert_{\partial\Omega} = \nabla\mu\cdot\mathbf{n}\vert_{\partial\Omega} = \mathbf{0}$ and $\nabla (\BB\partial_\BB W(\phi,\BB))_{ij}\cdot\mathbf{n}=0$ for all $i,j\in\{1,\ldots,d\}$. For the alternative stress diffusion, we may replace the last boundary conditions by $\nabla(\BB)_{ij}\cdot\mathbf{n}=0$ for all $i,j\in\{1,\ldots,d\}$.
\end{enumerate}
\end{assumption}

The velocity spaces associated with Assumption~\ref{ass:boundary} are defined by
\begin{align*}
    \mathcal X :=
    \begin{cases}
        H^1(\mathbb T^d)^d,
        & \text{in the periodic case \textup{(B1)}},\\
        H^1_0(\Omega)^d,
        & \text{in the no-slip case \textup{(B2)}} ,
    \end{cases}
    \qquad
    \mathcal X_{\mathrm{div}}
    := \{ \ww\in\mathcal X \mid
              \operatorname{div}\ww=0 \}.
\end{align*}

Moreover, we write
\begin{align*}
    L^2_{\mathrm{div}}(\Omega)^d
    := \overline{\mathcal X_{\mathrm{div}}}^{\,L^2(\Omega)^d},
    \qquad 
    L^2_0(\Omega) := \{q\in L^2(\Omega) \mid
                  \la q, 1 \ra =0 \} .
\end{align*}
In the periodic case, the function spaces are always understood as spaces on $\mathbb T^d$.

\subsection{Variational reformulation}

This section derives a suitable variational formulation of the system \eqref{eq:AGG} that can be directly adapted for spatial and temporal discretisation.

To derive a suitable variational formulation, we introduce a modified pressure, following \cite{AbelsGG_2012, LiuTrautwein}. This allows us to reformulate the capillary force term $\div(\gamma\nabla\phi\otimes\nabla\phi)$ in \eqref{eq:AGGmom} in a form that is more convenient for mathematical analysis and numerical discretisation. In particular, the resulting formulation makes the coupling between the governing equations more transparent and facilitates the derivation of energy estimates and energy-stable numerical schemes. As usual, the pressure term vanishes for divergence-free test functions, but is retained in the mixed variational formulation to enforce the incompressibility constraint weakly.

\begin{lemma}
Let $(\vv,p,\BB,\phi,\mu)$ be a sufficiently regular admissible solution satisfying Assumption~\ref{ass:boundary}. Then, with the modified pressure $\pi=p+e(\phi,\BB)-\phi\mu$, the following variational identities hold: \begin{subequations}
    \begin{align}
        \label{eq:var1}
      \la \rho\dt\vv &+ \tfrac{1}{2}\vv\dt\rho, \ww\ra + \mathbf{c}_\mathrm{skw}(\rho\vv+\mathbf{J};\vv,\ww) + \la \nu(\phi)\mathbb{D}\vv,\mathbb{D}\ww \ra - \la \pi,\div(\ww) \ra
      \notag
      \\
      & + \la \phi\nabla\mu,\ww \ra +2 \la \partial_\BB W(\phi,\BB)\BB,\nabla\ww \ra - \mathbf{c}(\ww;\BB,\partial_\BB W(\phi,\BB)) = 0, 
      \\[0.1cm]
      \la \div(\vv),q \ra &=0,\label{eq:var2}
      \\[0.1cm]
      \la \dt\BB,\CC \ra &+\mathbf{c}(\vv;\BB,\CC) - 2\la \nabla\vv,\CC\BB \ra + \la \beta(\phi)\BB\partial_\BB W(\phi,\BB),\CC \ra 
       \notag
        \\
      &+ \varepsilon\la \nabla(\BB\partial_\BB W(\phi,\BB)),\nabla(\BB\CC + \CC\BB) \ra=0, \label{eq:var3}
      \\[0.1cm]
      \la \dt\phi,\psi \ra & - \mathbf{c}(\vv;\psi,\phi) + \la m(\phi)\nabla\mu,\nabla\psi \ra = 0,\label{eq:var4}
      \\[0.1cm] 
      \la \mu,\xi \ra &- \gamma\la \nabla\phi,\nabla\xi \ra - \la \Psi'(\phi) + \partial_\phi W(\phi,\BB),\xi \ra = 0 \label{eq:var5}
    \end{align}
\end{subequations}
for almost every $t\in(0,T)$ and all 
test functions
\begin{align*}
    (\ww,q,\CC,\psi,\xi)
    \in
    \mathcal X
    \times L^2_0(\Omega)
    \times H^1(\Omega)^{d\times d}_{\mathrm{sym}}
    \times H^1(\Omega)
    \times H^1(\Omega) .
\end{align*}
\end{lemma}

\begin{lemma}
Let $W(\phi,\BB)=\kappa(\phi)\tilde W(\BB)$ and let $(\vv,p,\BB,\phi,\mu)$ be a sufficiently regular admissible solution of \eqref{eq:AGG} satisfying Assumption~\ref{ass:boundary}. 
Then, with the modified pressure $\pi=p+e(\phi,\BB)-\phi\mu$, the following variational identities hold:
 \begin{subequations}
    \begin{align}
      \la \rho\dt\vv &+ \tfrac{1}{2}\vv\dt\rho, \ww\ra + \mathbf{c}_\mathrm{skw}(\rho\vv+\mathbf{J};\vv,\ww) + \la  \nu(\phi)\mathbb{D}\vv,\mathbb{D}\ww \ra - \la \pi,\div(\ww) \ra + \la \phi\nabla\mu,\ww \ra \notag
      \\
      &
      +2 \la \kappa(\phi)\partial_\BB \tilde W(\BB)\BB,\nabla\ww \ra
       + \la \div(\kappa(\phi)\ww),
      \tilde W(\BB)
      \ra= 0,  \label{eq:var1special}
      \\[0.1cm]
      \la \div(\vv),q \ra &=0, \label{eq:var2special}
      \\[0.1cm]
      \la \dt\BB,\kappa(\phi)\CC \ra & - \mathbf{c}(\kappa(\phi)\vv;\CC,\BB) - \la \div(\kappa(\phi)\vv),\BB:\CC \ra - 2\la \nabla\vv,\kappa(\phi)\CC\BB \ra \label{eq:var3special} \notag
      \\
      &+ \la \beta(\phi)\kappa(\phi)\BB\partial_\BB \tilde W(\BB),\kappa(\phi)\CC \ra + \varepsilon\la \nabla(\kappa(\phi)\BB\partial_\BB \tilde W(\BB)),\nabla(\kappa(\phi)(\BB\CC+\CC\BB)) \ra=0, 
      \\[0.1cm]
      \la \dt\phi,\psi \ra &- \mathbf{c}(\vv;\psi,\phi) + \la m(\phi)\nabla\mu,\nabla\psi \ra = 0, \label{eq:var4special}
      \\[0.1cm] 
      \la \mu,\xi \ra &- \gamma\la \nabla\phi,\nabla\xi \ra - \la \Psi'(\phi) + \kappa'(\phi)\tilde W(\BB),\xi \ra = 0 \label{eq:var5special}
    \end{align}
\end{subequations}
for almost every $t\in(0,T)$ and all 
test functions
\begin{align*}
    (\ww,q,\CC,\psi,\xi)
    \in
    \mathcal X
    \times L^2_0(\Omega)
    \times H^1(\Omega)^{d\times d}_{\mathrm{sym}}
    \times H^1(\Omega)
    \times H^1(\Omega).
\end{align*}
\end{lemma}

\begin{proof}
 We start with the general system \eqref{eq:AGG} and take the $L^2$ inner product with the test functions $\ww,q,\CC,\psi,\xi$. Using integration by parts, the boundary conditions yield the variational system
  \begin{subequations}
    \begin{align}
      \la \dt(\rho\vv),\ww\ra &+ \langle \div(\vv\otimes(\rho\vv+\mathbf{J})),\ww\ra + \la \nu(\phi)\mathbb{D}\vv,\mathbb{D}\ww \ra - \la p,\div(\ww) \ra \notag
      \\*
      &
      + \la\div( \gamma\nabla\phi\otimes\nabla\phi),\ww\ra +2 \la \partial_\BB W(\phi,\BB)\BB,\nabla\ww \ra = 0
      \label{eq:ref1}
      \\[0.1cm]
      \la \div(\vv),q \ra &=0,\label{eq:ref2}
      \\[0.1cm]
      \la \dt\BB,\CC \ra & + \mathbf{c}(\vv;\BB,\CC) - 2\la \nabla\vv\BB,\CC \ra + \la \beta(\phi)\BB\partial_\BB W(\phi,\BB),\CC \ra\notag
      \\
      & + \varepsilon\la \nabla(\BB\partial_\BB W(\phi,\BB)),\nabla(\BB\CC + \CC\BB) \ra=0, \label{eq:ref3}
      \\[0.1cm]
      \la \dt\phi,\psi \ra &- \mathbf{c}(\vv;\psi,\phi) + \la m(\phi)\nabla\mu,\nabla\psi \ra = 0, \label{eq:ref4}
      \\[0.1cm] 
      \la \mu,\xi \ra &- \gamma\la \nabla\phi,\nabla\xi \ra - \la \Psi'(\phi) +  \partial_\phi W(\phi,\BB),\xi \ra = 0. \label{eq:ref5}
    \end{align}
\end{subequations}
We insert $\psi=\tfrac{1}{2}\rho'(\phi)\vv\cdot\ww$ in \eqref{eq:ref4} and subtract the result from \eqref{eq:ref1} to obtain 
\begin{align}
\la \rho\dt\vv &+ \tfrac{1}{2}\vv\dt\rho, \ww\ra + \mathbf{c}_\mathrm{skw}(\rho\vv+\mathbf{J};\vv,\ww) + \la \nu(\phi)\mathbb{D}\vv,\mathbb{D}\ww\ra \notag\\
      &- \la p,\div(\ww) \ra + \la \gamma\div(\nabla\phi\otimes\nabla\phi),\ww\ra +2 \la \partial_\BB W(\phi,\BB)\BB,\nabla\ww \ra= 0\label{eq:ref1p}   
\end{align}
We use \eqref{eq:pairing_O1} to deduce that $ 2\la \nabla\vv\BB,\CC \ra = 2\la \nabla\vv,\CC\BB \ra.$
Next we expand the Korteweg stress tensor $\gamma\nabla\phi\otimes\nabla\phi$ and find
\begin{align}
     \la \gamma\div(\nabla\phi\otimes\nabla\phi),\ww\ra 
     =& \la \gamma\Delta\phi\nabla\phi,\ww \ra + \frac{\gamma}{2}\la \nabla \snorm{\nabla\phi}^2,\ww \ra  \notag 
     \\
     =& -\la \mu\nabla\phi,\ww \ra + \la \frac{\gamma}{2}\nabla \snorm{\nabla\phi}^2 + \Psi'(\phi)\nabla\phi + \partial_\phi W(\phi,\BB)\nabla\phi,\ww \ra \notag
     \\
     =& \la \phi\nabla\mu,\ww \ra - \la (\ww\cdot\nabla)\BB,\partial_\BB W(\phi,\BB)\ra \notag
     \\
     & + \la \nabla \left[\frac{\gamma}{2}\snorm{\nabla\phi}^2 + \Psi(\phi) + W(\phi,\BB) - \phi\mu \right],\ww \ra. \label{eq:korteweg}
\end{align}
Redefining the pressure as $\pi = p + e(\phi,\BB) - \phi\mu$ and combination of \eqref{eq:ref1p} with  \eqref{eq:korteweg} yields \eqref{eq:var1} and hence the variational system \eqref{eq:var1}--\eqref{eq:var5}.

Let us consider the separable case, i.e. the elastic energy given as $W(\phi,\BB)=\kappa(\phi)\tilde W(\BB)$. We proceed as in the general case, except that the test function for the $\BB$ equation is $\kappa(\phi)\CC$, which is only meaningful if $\kappa\neq 0$. This yields
 \begin{subequations}
    \begin{align}
      \la \rho\dt\vv &+ \tfrac{1}{2}\vv\dt\rho, \ww\ra + \mathbf{c}_\mathrm{skw}(\rho\vv+\mathbf{J};\vv,\ww) + \la \nu(\phi)\mathbb{D}\vv,\mathbb{D}\ww \ra - \la \pi,\div(\ww) \ra\notag 
      \\
      & + \la \phi\nabla\mu,\ww \ra +2 \la \kappa(\phi)\partial_\BB \tilde W(\BB)\BB,\nabla\ww \ra 
      - \mathbf{c}(\kappa(\phi)\ww;\BB,\partial_\BB \tilde W(\BB))  = 0\label{eq:ref1special}
      \\[0.1cm]
      \la \div(\vv),q \ra &=0,\label{eq:ref2special}
      \\[0.1cm]
      \la \dt\BB,\kappa(\phi)\CC \ra & + \mathbf{c}(\vv;\BB,\kappa(\phi)\CC) - 2\la \nabla\vv\BB,\kappa(\phi)\CC \ra + \la \beta(\phi)\BB \kappa(\phi)\partial_\BB \tilde W(\BB),\kappa(\phi)\CC \ra 
      \notag
      \\*
      &+ \varepsilon\la \nabla(\kappa(\phi)\BB\partial_\BB \tilde W(\BB)),\nabla(\kappa(\phi)(\BB\CC + \CC\BB)) \ra=0, \label{eq:ref3special}
      \\[0.1cm]
      \la \dt\phi,\psi \ra &- \mathbf{c}(\vv;\psi,\phi) + \la m(\phi)\nabla\mu,\nabla\psi \ra = 0, \label{eq:ref4special}
      \\[0.1cm] 
      \la \mu,\xi \ra &- \gamma\la \nabla\phi,\nabla\xi \ra - \la \Psi'(\phi) +  \kappa'(\phi)\tilde W(\BB),\xi \ra = 0. \label{eq:ref5special}
    \end{align}
\end{subequations}

Note that we have already rewritten \eqref{eq:ref1special} as in the general case. Next, we consider the following identity using integration by parts and \eqref{eq:chain_entropy} to find
\begin{align*}
     \mathbf{c}(\vv;\BB,\kappa(\phi)\CC) &= - \la (\kappa(\phi)\vv \cdot\nabla)\CC,\BB \ra - \la \div(\kappa(\phi)\vv),\BB:\CC \ra,
\end{align*}
and
\begin{align*}
    \mathbf{c}(\kappa(\phi)\ww;\BB,\partial_\BB \tilde W(\BB)) 
    &= 
    \la \kappa(\phi) \ww , \nabla \tilde W(\BB) \ra
    = - \la \div(\kappa(\phi) \ww) , \tilde W(\BB) \ra
\end{align*}
Using this together with \eqref{eq:ref1special}--\eqref{eq:ref5special} yields the result.

\end{proof}

\begin{lemma}
Every sufficiently regular admissible solution of the variational system \eqref{eq:var1}--\eqref{eq:var5} or the variational system \eqref{eq:var1special}--\eqref{eq:var5special}, respectively, satisfies conservation of mass and the energy-dissipation law
\begin{align}
   \ddt \la \phi,1 \ra = 0, \qquad  \ddt E(\vv,\BB,\phi) 
    &+ \mathcal{D}^i_\phi(\vv,\mu,\BB) = 0, \qquad i\in\{1,2\},
\end{align}
with non-negative dissipation terms
\begin{align*}
    \mathcal{D}^1_\phi(\vv,\mu,\BB)
    &=  \la \nu(\phi) \mathbb{D}\vv , \mathbb{D}\vv \ra
    + \la m(\phi)\nabla\mu, \nabla\mu \ra
    + \la \beta(\phi)\BB\partial_\BB W(\phi,\BB), \partial_\BB W(\phi,\BB) \ra
     + 2\varepsilon \| \nabla (\BB\partial_\BB W(\phi,\BB)) \|_0^2 ,
    \\[0.1cm]
    \mathcal{D}^2_\phi(\vv,\mu,\BB) 
    &= \la  \nu(\phi)\mathbb{D}\vv, \mathbb{D}\vv \ra
    + \la m(\phi)\nabla\mu , \nabla\mu \ra
    + \la \beta(\phi)\kappa(\phi)^2\BB\partial_\BB \tilde W(\BB), \partial_\BB \tilde W(\BB) \ra
     + 2\varepsilon \| \nabla(\kappa(\phi)\BB\partial_\BB \tilde W(\BB))  \|_0^2 . 
\end{align*}
Moreover, these identities are obtained using only test functions $\ww=\vv$, $q=\pi$, $\CC=\partial_\BB W(\phi,\BB)$, $\psi\in \{\mu,1\}$, $\xi = \dt\phi$ for the general case and $\ww=\vv$, $q=\pi$, $\CC=\partial_\BB \tilde W(\BB)$, $\psi\in \{\mu,1\}$, $\xi =\dt\phi$ for the separable case. 
\end{lemma}

\begin{proof}
Computing the time derivative of the energy, we find
\begin{align*}
\ddt E(\vv,\BB,\phi) =& \la \rho\dt\vv,\vv \ra + \frac{1}{2}\la \vv\dt\rho,\vv \ra + \la \dt\BB,\partial_\BB W(\phi,\BB) \ra 
+ \la \dt\phi,\partial_\phi W(\phi,\BB) + \Psi'(\phi) \ra + \gamma\la \nabla\dt\phi,\nabla\phi \ra.
\end{align*}
Inserting as test function $\xi=\dt\phi$ we obtain
\begin{align*}
	\ddt E(\vv,\BB,\phi) = \la \rho\dt\vv,\vv \ra + \frac{1}{2}\la \vv\dt\rho,\vv \ra + \la \dt\BB,\partial_\BB W(\phi,\BB) \ra + \la \dt\phi,\mu\ra.
\end{align*}
Inserting $\ww=\vv$, $\CC=\partial_{\BB}W(\phi,\BB), \psi=\mu$ yields
\begin{align*}
	\ddt E(\vv,\BB,\phi) =& - \mathbf{c}_\mathrm{skw}(\rho\vv+\mathbf{J};\vv,\vv) - \la \nu(\phi)\mathbb{D}\vv,\mathbb{D}\vv \ra + \la \pi,\div(\vv) \ra- \la \phi\nabla\mu,\vv \ra -2 \la \partial_\BB W(\phi,\BB)\BB,\nabla\vv \ra
	\\
	& + \mathbf{c}(\vv;\BB,\partial_\BB W(\phi,\BB))
	  -\mathbf{c}(\vv;\BB,\partial_{\BB}W(\phi,\BB)) + 2\la \nabla\vv,\partial_{\BB}W(\phi,\BB)\BB \ra 
    \\
    &- \la \beta(\phi)\BB\partial_\BB W(\phi,\BB),\partial_{\BB}W(\phi,\BB) \ra 
	- \varepsilon\la \nabla(\BB\partial_\BB W(\phi,\BB)),\nabla(\BB\partial_{\BB}W(\phi,\BB) + \partial_{\BB}W(\phi,\BB)\BB) \ra
	\\
	& + \mathbf{c}(\vv;\mu,\phi) - \la m(\phi)\nabla\mu,\nabla\mu \ra.
\end{align*}
After obvious cancellations, using the skew symmetry of $\mathbf{c}_\mathrm{skw}$ we find
\begin{align*}
	\ddt E(\vv,\BB,\phi) =& - \la \nu(\phi)\mathbb{D}\vv,\mathbb{D}\vv \ra + \la \pi,\div(\vv) \ra  - \la m(\phi)\nabla\mu,\nabla\mu \ra
	- \la \beta(\phi)\BB\partial_\BB W(\phi,\BB),\partial_{\BB}W(\phi,\BB) \ra 
	\\
	&- \varepsilon\la \nabla(\BB\partial_\BB W(\phi,\BB)),\nabla(\BB\partial_{\BB}W(\phi,\BB) + \partial_{\BB}W(\phi,\BB)\BB) \ra.
\end{align*}
Hence, the results follow for $q=\pi$. To simplify the stress diffusion, we use the fact that $\BB$ and $\partial_\BB W(\phi,\BB)$ commute. The other case follows similarly, except for the transport-term contributions involving the left Cauchy--Green tensor $\BB$. We find:
\begin{align*}
	\ddt E(\vv,\BB,\phi) =& - \la \nu(\phi)\mathbb{D}\vv,\mathbb{D}\vv \ra  - \la m(\phi)\nabla\mu,\nabla\mu \ra
	- \la \beta(\phi)\kappa(\phi)\BB\partial_\BB \tilde W(\BB),\kappa(\phi)\partial_{\BB}\tilde W(\BB) \ra 
	\\
	&- \varepsilon\la \nabla(\kappa(\phi)\BB\partial_\BB \tilde W(\BB)),\nabla(\kappa(\phi)\BB\partial_{\BB}\tilde W(\BB) + \kappa(\phi)\partial_{\BB}\tilde W(\BB)\BB) \ra 
	\\
    & -\la \div(\kappa(\phi)\vv), \tilde W(\BB) \ra 
    + \mathbf{c}(\kappa(\phi)\vv; \partial_{\BB} \tilde W(\BB),\BB)
    + \la \div(\kappa(\phi) \vv), \BB : \partial_{\BB} \tilde W(\BB) \ra .
\end{align*}

The last line vanishes using integration by parts and the chain rule \eqref{eq:chain_entropy} in entropy variables, where $\tilde W^{\sharp}(\BB) = \BB:\partial_\BB \tilde W(\BB) - \tilde W(\BB)$ due to \eqref{eq:energy_dual}.
\end{proof}

\begin{remark}
For separable elastic energies of the form $W(\phi,\BB) = \kappa(\phi) \tilde{W}(\BB)$, an alternative choice of stress diffusion is $\mathcal{F}(\phi,\BB) =-\frac{\varepsilon}{\kappa(\phi)}\Delta\BB$, as discussed in Section~\ref{subsec:stressdiff}. Assuming $\kappa(\phi)>0$ and suitable boundary conditions, this leads to the simpler variational term $\varepsilon\la\nabla\BB, \nabla\CC\ra$. This alternative may be advantageous for numerical implementation, while retaining the required energy-dissipation property with the associated dissipation term 
$$\varepsilon\la \nabla\BB, \nabla \partial_{\BB} \tilde{W}(\BB) \ra 
= \varepsilon \la \nabla\BB, \partial_{\BB}^2 \tilde{W}(\BB) \nabla\BB \ra = \varepsilon \| (\partial_{\BB}^2 \tilde{W}(\BB))^{1/2} \nabla \BB \|_0^2 \geq 0.$$
\end{remark}

\begin{remark}
Inspection of the energy dissipation laws shows that energy dissipation requires, in general, positive (semi)-definiteness as the following transformation uses the square root of $\BB$, i.e.
\begin{equation*}
    \beta(\phi)\BB\partial_\BB W(\phi,\BB):\partial_\BB W(\phi,\BB) = \beta(\phi)\snorm{\BB^{1/2}\partial_\BB W(\phi,\BB)}^2 .
\end{equation*}
\end{remark}

\section{Time discretisation}\label{sec:time}
Next, we propose a time discretisation that preserves the energy-dissipation structure.
We partition the time interval $[0,T]$ into time levels 
$$\Itau:=\{t^0=0,t^1, \ldots, t^{n_T}=T \},$$ 
with time-step sizes $\tau_n := t^{n+1} - t^n > 0$.
For simplicity, we consider a uniform time step $\tau:= \tau_n >0$ throughout this section. However, all subsequent schemes and energy-dissipation results extend to variable time-step sizes $\tau_n=t^{n+1}-t^n>0$ without changing the underlying arguments.

On every time slab $I_n=(t^n,t^{n+1})$ we can identify the new time-step by $g^{n+1}$, the old by $g^n$ and an arbitrary approximation of $g(t^*)$ by $g^*$ with $t^*\in \bar I_n$. Furthermore, we introduce the notation
\begin{align*}
    \hat\vv^{n} &:= \vv^n-\tau\frac{\phi^*}{\rho_{\min}}\nabla\mu^{n+1}, \qquad 
    \phi_\tau(t):= \frac{\phi^{n+1}-\phi^n}{\tau}(t-t^{n+1}) + \phi^{n+1} ,
    \\
    \Psi'(\phi^{n+1},\phi^n) &:= \frac{1}{\tau}\int_{t^n}^{t^{n+1}} \Psi'(\phi_\tau(s)) \, \mathrm{d}s, 
    \qquad 
    \kappa'(\phi^{n+1},\phi^n) := \frac{1}{\tau}\int_{t^n}^{t^{n+1}} \kappa'(\phi_\tau(s))\, \mathrm{d}s,
    \\
    \partial_\phi W(\phi^{n+1},\phi^n,\BB^n) 
    &:= \frac{1}{\tau}\int_{t^n}^{t^{n+1}} \partial_\phi W(\phi_\tau(s),\BB^n) \, \mathrm{d}s.
\end{align*}

The advantage of the above time approximations is given in the following lemma.
\begin{lemma}\label{lem:exacttime}
    Given two consecutive time levels $(\phi^{n+1},\BB^{n+1})$ and $(\phi^n,\BB^n)$ then the following holds
    \begin{align*}
        \la \Psi(\phi^{n+1}) + W(\phi^{n+1},\BB^n) &- \Psi(\phi^{n}) - W(\phi^{n},\BB^n),1 \ra 
        = \la \Psi'(\phi^{n+1},\phi^n) + \partial_\phi W(\phi^{n+1},\phi^n,\BB^n), \phi^{n+1}-\phi^n\ra .
    \end{align*}
\end{lemma}
\begin{proof}
 Using the fundamental theorem of calculus, the chain rule and recalling that $\partial_s \phi_\tau= \frac{\phi^{n+1}-\phi^n}{\tau}$ is piecewise constant on $(t^n,t^{n+1})$, we find
 \begin{align*}
  \la \Psi(\phi^{n+1})& + W(\phi^{n+1},\BB^n) - \Psi(\phi^{n}) - W(\phi^{n},\BB^n),1 \ra
  \\
  &= \int_{t^n}^{t^{n+1}} \la \partial_s \Psi(\phi_\tau(s)) + \partial_sW(\phi_\tau(s),\BB^n),1\ra \, \mathrm{d}s
  \\
  &=  \la  \int_{t^n}^{t^{n+1}}  \partial_\phi\Psi(\phi_\tau(s)) + \partial_\phi W(\phi_\tau(s),\BB^n) \, \mathrm{d}s,\frac{\phi^{n+1}-\phi^n}{\tau}\ra 
  \\
  &= \la \Psi'(\phi^{n+1},\phi^n) + \partial_\phi W(\phi^{n+1},\phi^n,\BB^n), \phi^{n+1}-\phi^n\ra .
 \end{align*}
\end{proof}

Since we do not expect the phase-field to remain in its desired interval $\phi\in[-1,1]$, we regularise the density and the viscosity as follows.

\begin{assumption}\label{Assumptions2}
~
\begin{enumerate}[label=\textup{(A\arabic*)}, ref=A\arabic*, leftmargin=1.2cm,resume=assA]
\item We define continuous, uniformly positive
extensions $\widetilde\rho,\widetilde\nu
\colon\, \RR\to\RR_{>0}$ such that
\begin{align*}
    (\widetilde\rho(\phi),\widetilde\nu(\phi))
    =
    \begin{cases}
    (\rho_{-1},\nu_{-1}), & \phi<-1,\\
    (\rho(\phi),\nu(\phi)), & \phi\in[-1,1],\\
    (\rho_1,\nu_1), & \phi>1.
    \end{cases}
\end{align*}
In particular, with $\rho_{\min}:=\min\{\rho_1,\rho_{-1}\}>0$, we have $\widetilde\rho(\phi)\geq\rho_{\min}$ for all $\phi\in\RR$.
\end{enumerate}
\end{assumption}

This allows us to deduce the following time-discrete approximations of systems \eqref{eq:var1}--\eqref{eq:var5} and \eqref{eq:var1special}--\eqref{eq:var5special}, respectively.

\begin{problem}\label{prob:td}
Given admissible data $(\vv^n,\BB^n,\phi^n) \in L^2_{\mathrm{div}}(\Omega)^d \times H^1(\Omega)^{d\times d}_{\mathrm{sym}} \times H^1(\Omega)$
and a time-step size $\tau>0$, we seek a function tuple 
 \[
    (\vv^{n+1},\pi^{n+1},\BB^{n+1},
     \phi^{n+1},\mu^{n+1})
    \in
    \mathcal X
    \times L^2_0(\Omega)
    \times H^1(\Omega)^{d\times d}_{\mathrm{sym}}
    \times H^1(\Omega)
    \times H^1(\Omega),
\]
with $\BB^{n+1}(x)\in\mathcal U$ for almost every $x\in\Omega$, such that the following variational identities hold:
\begin{subequations}
    \begin{align}
      \frac{1}{\tau}&\la \widetilde\rho^n(\vv^{n+1}-\vv^n) + \tfrac{1}{2}\vv^{n+1}(\widetilde\rho^{n+1}-\widetilde\rho^n), \ww\ra + \mathbf{c}_\mathrm{skw}(\rho^*\vv^*+\mathbf{J}^*;\vv^{n+1},\ww)  + \la \widetilde\nu(\phi^*)\mathbb{D}\vv^{n+1},\mathbb{D}\ww \ra \notag
      \\
      & - \la \pi^{n+1},\div(\ww) \ra + \mathbf{c}(\ww;\mu^{n+1},\phi^*) 
      +2 \la \partial_\BB W(\phi^{n+1},\BB^{n+1})\BB^*,\nabla\ww \ra - \mathbf{c}(\ww;\BB^*,\partial_\BB W(\phi^{n+1},\BB^{n+1})) = 0,\label{eq:td1} 
      \\[0.1cm]
      &\la \div(\vv^{n+1}),q \ra =0 \label{eq:td2},
      \\[0.1cm] \nonumber
      \frac{1}{\tau}&\la \BB^{n+1}-\BB^n,\CC \ra  + \mathbf{c}(\vv^{n+1};\BB^*,\CC) + \la \beta(\phi^*)\BB^{n+1}\partial_\BB W(\phi^{n+1},\BB^{n+1}),\CC \ra 
      \\  
      &\quad  
      - 2\la \nabla\vv^{n+1},\CC\BB^{*} \ra
       + \varepsilon\la \nabla(\BB^{n+1}\partial_\BB W(\phi^{n+1},\BB^{n+1})),\nabla(\BB^{n+1}\CC + \CC\BB^{n+1}) \ra =0, \label{eq:td3}
      \\[0.1cm]
      \frac{1}{\tau}&\la \phi^{n+1}-\phi^n,\psi \ra - \mathbf{c}(\hat\vv^n;\psi,\phi^*) + \la m(\phi^*)\nabla\mu^{n+1},\nabla\psi \ra = 0, \label{eq:td4}
      \\[0.1cm] 
      &\la \mu^{n+1},\xi \ra - \gamma\la \nabla\phi^{n+1},\nabla\xi \ra - \la \Psi'(\phi^{n+1},\phi^n) + \partial_\phi W(\phi^{n+1},\phi^n,\BB^n),\xi \ra = 0, \label{eq:td5}
    \end{align}
\end{subequations}
for all test functions $(\ww,q,\CC,\psi,\xi)\in \mathcal X \times L^2_0(\Omega) \times H^1(\Omega)^{d\times d}_{\mathrm{sym}} \times H^1(\Omega) \times H^1(\Omega)$.
\end{problem}

\begin{problem}\label{prob:tdspecial}
Let $W(\phi,\BB)=\kappa(\phi)\tilde W(\BB)$. Given admissible data $(\vv^n,\BB^n,\phi^n) \in L^2_{\mathrm{div}}(\Omega)^d \times H^1(\Omega)^{d\times d}_{\mathrm{sym}} \times H^1(\Omega)$
and a time-step size $\tau>0$, we seek a function tuple
\[
    (\vv^{n+1},\pi^{n+1},\BB^{n+1},
     \phi^{n+1},\mu^{n+1})
    \in
    \mathcal X
    \times L^2_0(\Omega)
    \times H^1(\Omega)^{d\times d}_{\mathrm{sym}}
    \times H^1(\Omega)
    \times H^1(\Omega),
\]
with $\BB^{n+1}(x)\in\mathcal U$ for almost every $x\in\Omega$, such that the following variational identities hold:
\begin{subequations}
    \begin{align}
      \frac{1}{\tau}&\la \widetilde\rho^n(\vv^{n+1}-\vv^n) + \tfrac{1}{2}\vv^{n+1}(\widetilde\rho^{n+1}-\widetilde\rho^n), \ww\ra + \mathbf{c}_\mathrm{skw}(\rho^*\vv^*+\mathbf{J}^*;\vv^{n+1},\ww) + \la \widetilde\nu(\phi^*)\mathbb{D}\vv^{n+1}, \mathbb{D}\ww \ra - \la \pi^{n+1},\div(\ww) \ra  
      \notag
      \\*
      & 
      + \mathbf{c}(\ww;\mu^{n+1},\phi^*) +2 \la \kappa(\phi^{n+1})\partial_\BB \tilde W(\BB^{n+1})\BB^*,\nabla\ww \ra 
      + \la \div(\kappa(\phi^{n+1})\ww),
      \tilde W(\BB^{n+1}) \ra = 0, 
      \label{eq:tds1}
      \\[0.1cm]
      &\la \div(\vv^{n+1}),q \ra =0, \label{eq:tds2}
      \\[0.1cm]
      \frac{1}{\tau}&\la \BB^{n+1}-\BB^n,\kappa(\phi^{n+1})\CC \ra - \mathbf{c}(\kappa(\phi^{n+1})\vv^{n+1};\CC,\BB^{n+1}) - \la \div(\kappa(\phi^{n+1})\vv^{n+1}), \BB^{n+1}:\CC \ra 
      \notag
      \\
      &- 2\la \nabla\vv^{n+1},\kappa(\phi^{n+1})\CC\BB^{*} \ra + \la \beta(\phi^*)\kappa(\phi^{n+1})\BB^{n+1}\partial_\BB \tilde W(\BB^{n+1}),\kappa(\phi^{n+1})\CC \ra 
      \notag
      \\
       & + \varepsilon\la \nabla(\kappa(\phi^{n+1})\BB^{n+1}\partial_\BB \tilde W(\BB^{n+1})),\nabla(\kappa(\phi^{n+1})(\BB^{n+1}\CC + \CC\BB^{n+1})) \ra=0, \label{eq:tds3}
      \\[0.1cm]
      \frac{1}{\tau}&\la \phi^{n+1}-\phi^n,\psi \ra - \mathbf{c}(\hat\vv^n;\psi,\phi^*) + \la m(\phi^*)\nabla\mu^{n+1},\nabla\psi \ra = 0, \label{eq:tds4}
      \\[0.1cm] 
      &\la \mu^{n+1},\xi \ra - \gamma\la \nabla\phi^{n+1},\nabla\xi \ra - \la \Psi'(\phi^{n+1},\phi^n) + \kappa'(\phi^{n+1},\phi^n)\tilde W(\BB^n),\xi \ra = 0, \label{eq:tds5}
    \end{align}
\end{subequations}
for all test functions $(\ww,q,\CC,\psi,\xi)\in \mathcal X \times L^2_0(\Omega) \times H^1(\Omega)^{d\times d}_{\mathrm{sym}} \times H^1(\Omega) \times H^1(\Omega)$.
\end{problem}

\begin{remark}\label{remark:time-discrete-decoupled}
Both time-discrete schemes, as well as their fully discrete counterparts introduced below, admit a segregated solution strategy if $\phi^*$ is determined from known data, e.g., $\phi^*=\phi^n$. More precisely, the phase-field subsystem for $(\phi^{n+1},\mu^{n+1})$ can be solved first, since it then depends only on quantities from the previous time step. Subsequently, the subsystem for $(\vv^{n+1},\pi^{n+1},\BB^{n+1})$ can be solved using the already computed phase-field variables. This holds for both $\mathbf J^*=\mathbf J^n$ and $\mathbf J^*=\mathbf J^{n+1}$, where the former requires an initial chemical potential $\mu^0$ to determine $\mathbf J^0$.
\end{remark}

\begin{lemma}\label{lem:tds_struc}
Let $i\in\{1,2\}$ and let $(\vv^{n+1},\pi^{n+1},\BB^{n+1},\phi^{n+1},\mu^{n+1})$ be a sufficiently regular admissible solution of Problem \ref{prob:td} $(i=1)$ or Problem \ref{prob:tdspecial} $(i=2)$, respectively.
Then phase mass is conserved, and the following energy-dissipation inequality holds:
\begin{equation}
    \la \phi^{n+1}-\phi^n,1 \ra=0,
    \qquad
    \widetilde E^{n+1}-\widetilde E^n
    +\tau\mathcal D_{\phi^*}^i
        (\vv^{n+1},\mu^{n+1},\BB^{n+1})
    +\mathcal D_{\mathrm{num}}^i
    \leq 0.
\end{equation}
Here, $\widetilde E^k :=\widetilde E(\vv^k,\BB^k,\phi^k)$, where the modified energy is defined by
\begin{align*}
    \widetilde E(\vv,\BB,\phi)
    :=\int_\Omega
    \left(
        \frac{\widetilde\rho(\phi)}{2}\snorm{\vv}^2
        +W(\phi,\BB)
        +\frac{\gamma}{2}\snorm{\nabla\phi}^2
        +\Psi(\phi)
    \right)\,\mathrm dx.
\end{align*}
The non-negative physical dissipation terms are
\begin{align*}
    \mathcal{D}_{\phi^*}^1(\vv^{n+1},\mu^{n+1},\BB^{n+1}) &:= \la \widetilde\nu(\phi^*)\mathbb{D}\vv^{n+1},\mathbb{D}\vv^{n+1}\ra + \la m(\phi^*)\nabla\mu^{n+1},\nabla\mu^{n+1}\ra 
    \\
    &+ \la \beta(\phi^*)\BB^{n+1}\partial_\BB W(\phi^{n+1},\BB^{n+1}),\partial_\BB W(\phi^{n+1},\BB^{n+1})\ra 
    + 2\varepsilon\norm{\nabla[\BB^{n+1}\partial_\BB W(\phi^{n+1},\BB^{n+1})]}_0^2,
    \\[0.1cm]
    \mathcal{D}_{\phi^*}^2(\vv^{n+1},\mu^{n+1},\BB^{n+1}) &:= \la \widetilde\nu(\phi^*)\mathbb{D}\vv^{n+1},\mathbb{D}\vv^{n+1}\ra + \la m(\phi^*)\nabla\mu^{n+1},\nabla\mu^{n+1}\ra 
    \\
    &+ \la \beta(\phi^*)\kappa(\phi^{n+1})^2\BB^{n+1}\partial_\BB\tilde W(\BB^{n+1}),\partial_\BB \tilde W(\BB^{n+1})\ra 
    + 2\varepsilon\norm{\nabla [\kappa(\phi^{n+1})\BB^{n+1}\partial_\BB \tilde W(\BB^{n+1})]}_0^2\,.
\end{align*}
The non-negative numerical dissipation $\mathcal D_{\mathrm{num}}^i$ is defined in \eqref{eq:tdnumdiff1}.
\end{lemma}

\begin{proof}
The test $\psi=1$ in the phase-field equations \eqref{eq:td4} and \eqref{eq:tds4} yields mass conservation. We now prove the energy estimate.

For brevity, write $\overline{\vv}:=\vv^{n+1}-\vv^n$, $\overline{\BB}:=\BB^{n+1}-\BB^n$, and $\overline{\phi}:=\phi^{n+1}-\phi^n$.
We first define the convexity remainders
\begin{align*}
    \mathcal R^1 :=& \big\langle
    W(\phi^{n+1},\BB^n)
    -W(\phi^{n+1},\BB^{n+1})
    +\partial_\BB W(\phi^{n+1},\BB^{n+1}):\overline{\BB},
    1\big\rangle,
    \\
    \mathcal R^2 :=& \big\langle
    \kappa(\phi^{n+1})
    \big[
    \tilde W(\BB^n)-\tilde W(\BB^{n+1})
    +\partial_\BB\tilde W(\BB^{n+1}):\overline{\BB}
    \big],1\big\rangle.
\end{align*}
By convexity of the elastic energies, both remainders are non-negative. In particular, the corresponding Taylor remainders can be written as integrals of the second derivatives along the segments between $\BB^n$ and $\BB^{n+1}$, which remain in $\mathcal U$ by convexity.

Using the kinetic energy identity, Lemma~\ref{lem:exacttime}, and $\xi=\overline{\phi}$ in \eqref{eq:td5}, we obtain for the first scheme
\begin{align*}
    \widetilde E^{n+1}-\widetilde E^n
    =& \big\langle
    \widetilde\rho^n\overline{\vv}
    +\tfrac12\vv^{n+1}
    (\widetilde\rho^{n+1}-\widetilde\rho^n),
    \vv^{n+1}\big\rangle
    +\big\langle
    \overline{\BB},
    \partial_\BB W(\phi^{n+1},\BB^{n+1})
    \big\rangle
    +\big\langle\mu^{n+1},\overline{\phi}\big\rangle
    \\
    &-\mathcal R^1
    -\frac12\big\langle
    \widetilde\rho^n\overline{\vv},\overline{\vv}
    \big\rangle
    -\frac\gamma2\|\nabla\overline{\phi}\|_0^2.
\end{align*}
For the separable scheme, the same identity follows from $\xi=\overline{\phi}$ in \eqref{eq:tds5}, with $\mathcal R^1$ replaced by $\mathcal R^2$ and the elastic term replaced by
\begin{align*}
    \big\langle \kappa(\phi^{n+1})\overline{\BB},
    \partial_\BB\tilde W(\BB^{n+1}) \big\rangle.
\end{align*}

For the first scheme, we choose the test functions
\begin{align*}
    \ww=\tau\vv^{n+1}, \qquad
    q=\tau\pi^{n+1}, \qquad
    \CC=\tau\partial_\BB W(\phi^{n+1},\BB^{n+1}),
    \qquad
    \psi=\tau\mu^{n+1},
\end{align*}
and insert them into \eqref{eq:td1}--\eqref{eq:td4}. The elastic transport and stretching terms cancel, while the pressure and skew-symmetric convection terms vanish. The remaining terms give the corresponding dissipation.

For the separable scheme, we use the same tests, except for
\begin{align*}
    \CC=\tau\partial_\BB\tilde W(\BB^{n+1}).
\end{align*}
Here we note that, as in the first scheme, the elastic terms cancel. In particular, the elastic transport terms reduce, using \eqref{eq:energy_dual} and the chain rule \eqref{eq:chain_entropy}, to
\begin{align*}
    &-\big\langle
    \div(\kappa(\phi^{n+1})\vv^{n+1}),
    \tilde W^\sharp(\BB^{n+1})
    \big\rangle
    -\big\langle
    \kappa(\phi^{n+1})\vv^{n+1},
    \nabla\tilde W^\sharp(\BB^{n+1})
    \big\rangle
    =0,
\end{align*}
where the equality follows by integration by parts over $\Omega$.

Combining the tested equations with the energy increment therefore gives, for $i=1,2$,
\begin{align*}
    &\widetilde E^{n+1}-\widetilde E^n
    +\tau\mathcal D_{\phi^*}^i
    +\mathcal R^i
    +\frac12\big\langle
    \widetilde\rho^n\overline{\vv},\overline{\vv}
    \big\rangle
    +\frac\gamma2\|\nabla\overline{\phi}\|_0^2
    +\frac{\tau^2}{\rho_{\min}}
    \|\phi^*\nabla\mu^{n+1}\|_0^2
    =-\tau\big\langle
    \overline{\vv},\phi^*\nabla\mu^{n+1}
    \big\rangle.
\end{align*}
Here the dissipation terms are evaluated at the arguments in the corresponding energy law.
By the lower density bound in Assumption~\ref{Assumptions2} and Young's inequality,
\begin{align*}
    &\big|
    \tau\big\langle
    \overline{\vv},\phi^*\nabla\mu^{n+1}
    \big\rangle \big|
    \leq
    \frac38\big\langle
    \widetilde\rho^n\overline{\vv},\overline{\vv}
    \big\rangle
    +\frac{2\tau^2}{3\rho_{\min}}
    \|\phi^*\nabla\mu^{n+1}\|_0^2.
\end{align*}
Thus, the energy inequality follows with
\begin{align}
    \mathcal D_{\mathrm{num}}^i :=&
    \mathcal R^i
    +\frac\gamma2\|\nabla\overline{\phi}\|_0^2
    +\frac18\big\langle
    \widetilde\rho^n\overline{\vv},\overline{\vv}
    \big\rangle
    +\frac{\tau^2}{3\rho_{\min}}
    \|\phi^*\nabla\mu^{n+1}\|_0^2
    \geq0,
    \label{eq:tdnumdiff1}
\end{align}
\end{proof}

\section{Full discretisation}\label{sec:Full}

To obtain a fully discrete scheme, we use finite elements in space for the time-discrete problems, i.e., Problem~\ref{prob:td} and Problem~\ref{prob:tdspecial}.
\subsection{Finite elements}
For spatial discretisation, we require that $\Th$ is a geometrically conforming partition of $\Omega$ into simplices where $h$ is the maximal diameter of all elements in $\Th$. 
\begin{align*}
  \Vh &:= \{v\in C(\overline\Omega)\cap H^1(\Omega) \ : \ v\vert_{K}\in P^1(K) \ \forall K\in\Th\}, 
  \\
  \Qh &:= \Vh \cap L^2_0(\Omega),
  \\
  \Mh &:= \{\CC\in C(\overline\Omega,\mathbb{R}^{d \times d}_{\operatorname{sym}}) \cap H^1(\Omega)^{d\times d}_{\operatorname{sym}} \ : \ \CC_{ij}\in \Vh \ \forall\, i,j\in\{1,\ldots,d\} \},
  \\
  \Xh &:= \{\mathbf{w}\in C(\overline\Omega,\mathbb{R}^d)\cap \mathcal X \ : \ \ww\vert_{K}\in P^2(K)^d \ \forall K\in\Th\} .
\end{align*}

In the case of periodic boundary conditions, we assume the triangulation and the finite element spaces to be compatible with periodicity. 
In the no-slip case in Assumption~\ref{ass:boundary}, the inclusion $\Xh\subset\mathcal X$ imposes a zero trace on $\partial\Omega$.

We introduce the standard nodal interpolation operator
\begin{align*}
  \mathcal{I}_h:  C(\overline\Omega)\to\Vh , \quad (\mathcal{I}_hv)(x_i) = v(x_i) ,
\end{align*}
which is extended component-wise to vector-valued and matrix-valued continuous functions. In particular, it maps symmetric matrix-valued functions into $\Mh$. Furthermore, for continuous functions $a,b \colon\, \overline\Omega\to\mathbb{R}$ we introduce the mass-lumped inner product 
\begin{align*}
    \la a,b\ra_h:=\la\mathcal{I}_h(ab),1\ra
    =\sum_{z\in\mathcal{N}_h}\omega_z a(z)b(z),
    \qquad \omega_z:=\int_\Omega\chi_z\,\mathrm{d}x>0,
\end{align*}
where $\mathcal{N}_h$ is the set of nodes and $\chi_z$ is the scalar nodal basis function, with periodic nodes identified when appropriate. For vector-valued and matrix-valued arguments, replace the product $ab$ with the Euclidean or Frobenius inner product, respectively. All products not marked with the subscript $h$ denote exact integrals.

In the following, a tensor field $\BB_h\in\Mh$ is called admissible if $\BB_h(z)\in\mathcal U$ at every node $z\in\mathcal N_h$.
Since $\mathcal U\subset\mathbb R^{d\times d}_{\mathrm{sym}}$ is convex and the local $P^1$ basis functions are non-negative and sum to one, nodal admissibility implies $\BB_h(\cdot)\in\mathcal U$ throughout every element. This also ensures that any additional constitutive constraints encoded in $\mathcal U$, such as $\operatorname{tr}(\BB_h)<b_\infty$ for the FENE-P energy, are satisfied, since positive definiteness alone is insufficient (see Section~\ref{sec:elastic-energies}).

\subsection{Approximation of the convection term}
Our objective is to construct a discrete analogue of the identity
\begin{align*}
    \la \vv, \nabla \tilde W^{\sharp}(\BB) \ra 
    &= \la (\vv\cdot\nabla) \partial_{\BB} \tilde W(\BB), \BB \ra,
\end{align*}
which formally follows from the continuous chain rule \eqref{eq:chain_entropy}. Here, $\tilde W^{\sharp}(\BB)$ denotes the Legendre transform of $\tilde W(\BB)$ expressed in the primal variable $\BB$ (see \eqref{eq:energy_dual} for its precise definition). Because $\partial_{\BB} \tilde W(\BB_h)$ does not generally belong to the discrete space $\Mh$, deriving discrete energy estimates necessitates approximating $\partial_{\BB} \tilde W(\BB_h)$ via projection or interpolation. However, substituting an exact derivative with such an approximation generally invalidates the standard chain rule. To circumvent this, we propose a generalisation of the approach introduced in \cite{barrett_boyaval_2009} and subsequently extended in \cite{GT_2023_DCDS, trautwein_thesis_2024, barrett_2018_fene-p}.

The general concept is to perform an integration by parts over the domain $\Omega$, followed by an approximation of the convective term:
\begin{align*}
    \mathbf{c}(\vv;\BB,\CC) 
    = \la (\vv \cdot\nabla) \BB , \CC \ra
    = - \la \BB, (\vv\cdot\nabla) \CC \ra
      -\la\div(\vv),\BB:\CC\ra,
\end{align*}
provided the boundary term vanishes. For a divergence-free continuous velocity the last term is zero. A Taylor--Hood velocity is only weakly divergence-free, so this cancellation cannot in general be used for finite element products $\BB_h:\CC_h$ with $\BB_h,\CC_h \in \Mh$. Instead, we approximate the integrated transport term by
\begin{align*}
    - \la \BB, (\vv\cdot\nabla) \CC \ra
    \approx - \sum_{i,j=1}^d \la (\vv_h)_i \, \mathbf\Lambda_{i,j}(\BB_h) , \partial_{x_j} \CC_h \ra,
\end{align*}
where $\mathbf\Lambda_{i,j}(\BB_h) \approx \delta_{i,j}\, \BB_h$ for all $i,j\in\{1,\ldots,d\}$, with $\delta_{i,j}$ denoting the Kronecker delta. We defer a rigorous mathematical statement of this approximation property to \eqref{eq:diskrete_kettenregel_error}.

For a given admissible discrete tensor field $\BB_h \in \Mh \cap \operatorname{dom}(\tilde{W})$, the quantity $\mathbf\Lambda_{i,j}(\BB_h)$ is defined to be piecewise constant on each element, that is, 
\begin{align*}
    \mathbf\Lambda_{i,j}(\BB_h) \in \left\{\CC \in [L^\infty(\Omega)]^{d\times d}_{\operatorname{sym}} \;\middle|\; \CC|_K \in P^0(K)^{d\times d}_{\operatorname{sym}} \ \forall\, K\in \Th\right\}.
\end{align*}
It is explicitly constructed to ensure that a discrete analogue of \eqref{eq:chain_entropy} holds:
\begin{align}
    \label{eq:diskrete_kettenregel}
    \sum_{j=1}^d \mathbf\Lambda_{i,j}(\BB_h) : \partial_{x_j} \mathcal{I}_h \partial_{\BB} \tilde W(\BB_h) = \partial_{x_i} \mathcal{I}_h \tilde W^{\sharp}(\BB_h),
\end{align}
where $\tilde W^{\sharp}$ is the Legendre transform of $\tilde{W}$ defined in the sense of \eqref{eq:energy_dual}.

We now formulate the precise definition of $\mathbf\Lambda_{i,j}(\BB_h)$ for $i,j\in\{1,\ldots,d\}$ and admissible $\BB_h\in\Mh$. Let $\hat{K} \subset \RR^d$ be the standard open reference simplex with vertices $\hat{\mathbf{p}}_0, \ldots, \hat{\mathbf{p}}_d$, where $\hat{\mathbf{p}}_0$ is the origin and $\hat{\mathbf{p}}_i$ is the $i$-th standard basis vector in $\mathbb{R}^d$. For an arbitrary non-degenerate simplex $K\in\Th$ with vertices $\mathbf{p}_0^K, \ldots, \mathbf{p}_d^K$, we consider the affine transformation $\boldsymbol\Phi_K\colon \hat{K}\to K$ satisfying $\boldsymbol\Phi_K(\hat{\mathbf{p}}_i) = \mathbf{p}_i^K$ for $i\in\{0,\ldots,d\}$. Following \cite{barrett_boyaval_2009}, we introduce the pullback notation 
\begin{align*}
    \hat\BB(\hat{\mathbf{x}}) \coloneqq \BB(\boldsymbol\Phi_K(\hat{\mathbf{x}})),
    \quad\quad 
    (\hat{\mathcal{I}_h} \hat\BB)(\hat{\mathbf{x}}) \coloneqq (\mathcal{I}_h \BB)(\boldsymbol\Phi_K(\hat{\mathbf{x}})),
    \quad\quad \forall \,  \hat{\mathbf{x}}\in\hat K, \, \BB\in C(\overline K; \RR^{d\times d}_{\operatorname{sym}}).
\end{align*}
Furthermore, we denote the local nodal values by $\BB_j^K \coloneqq \BB_h(\mathbf{p}_j^K)$ for $j\in\{0,\ldots,d\}$.

On the reference element $\hat K$, we define the quantities $\hat{\mathbf\Lambda}_i(\hat\BB_h)$ for $i\in\{1,\ldots,d\}$ as
\begin{align*}
    \hat{\mathbf\Lambda}_i(\hat\BB_h) 
   & \coloneqq 
    \begin{cases}
    \BB_i^K & \text{if } \BB_i^K = \BB_0^K,
    \\[4pt]
    \BB_i^K + \lambda_i(\hat\BB_h) \big( \BB_0^K - \BB_i^K \big)
    & \text{if } \BB_i^K \neq \BB_0^K,
    \end{cases}
\end{align*}
where the nonlinear weight $\lambda_i(\hat\BB_h)$ is defined by
\begin{align}
    \lambda_i(\hat\BB_h) 
    &\coloneqq
    \frac{ \BB_i^K : \left[ \partial_{\BB} \tilde W(\BB_i^K) - \partial_{\BB} \tilde W(\BB_0^K) \right] - \tilde W^{\sharp}(\BB_i^K) + \tilde W^{\sharp}(\BB_0^K)} 
    { \left[ \partial_{\BB} \tilde W(\BB_i^K) - \partial_{\BB} \tilde W(\BB_0^K) \right] : \left[\BB_i^K - \BB_0^K \right] }
    \nonumber 
    \\
    &= 
    \frac{ \tilde W(\BB_i^K) - \tilde W(\BB_0^K) - \partial_{\BB} \tilde W(\BB_0^K) : (\BB_i^K - \BB_0^K) } 
    { \left[ \partial_{\BB} \tilde W(\BB_i^K) - \partial_{\BB} \tilde W(\BB_0^K) \right] : \left[\BB_i^K - \BB_0^K \right] }\,,
\end{align}
where we used \eqref{eq:energy_dual} for the reformulation.

Using these reference element definitions, the global tensor components ${\mathbf\Lambda}_{i,j}(\BB_h)$ on an arbitrary physical element $K\in\Th$ are defined for $i,j\in\{1,\ldots,d\}$ as
\begin{align}
    {\mathbf\Lambda}_{i,j}(\BB_h) |_{K}
	&\coloneqq
	\sum_{m=1}^d [(D\boldsymbol\Phi_K)^{-\top}]_{i,m} \, \hat{\mathbf\Lambda}_{m}(\hat\BB_h) \, [(D\boldsymbol\Phi_K)^{\top}]_{m,j} \, \in\RR^{d\times d}_{\operatorname{sym}},
\end{align}
where $(D\boldsymbol\Phi_K)^{-\top}$ denotes the inverse transpose of the Jacobian matrix.

For distinct nodal values, strict convexity gives
\begin{align*}
    0 &<\tilde W(\BB_i^K)-\tilde W(\BB_0^K)
    -\partial_\BB\tilde W(\BB_0^K):(\BB_i^K-\BB_0^K)
    < [\partial_\BB\tilde W(\BB_i^K)-\partial_\BB\tilde W(\BB_0^K)]
    :(\BB_i^K-\BB_0^K).
\end{align*}
Thus the denominator is positive and $0<\lambda_i(\hat\BB_h)<1$. In this case $\hat{\mathbf\Lambda}_i$ is a strict convex combination of the two nodal values and for coincident values it equals their common value. The weight is continuous away from coincident nodal values, but need not admit a continuous extension there under strict convexity alone. Nevertheless,
\begin{align*}
  |\hat{\mathbf\Lambda}_i-\BB_i^K|
  \leq |\BB_0^K-\BB_i^K|
\end{align*}
proves that $\hat{\mathbf\Lambda}_i$, and hence each ${\mathbf\Lambda}_{i,j}|_K$, depends continuously on admissible nodal data. In addition, the transformed components remain symmetric.

We now proceed to verify the discrete chain rule \eqref{eq:diskrete_kettenregel}. 
For any point $\mathbf{\hat x} \in \hat K$, coordinate index $i\in\{1,\ldots,d\}$, and discrete function $q_h$ belonging to either $\Vh$ or $\Mh$, the spatial derivatives on the reference element $\hat{K}$ evaluate exactly to nodal differences. Specifically, we have $\partial_{\hat x_i} \hat q_h (\mathbf{\hat x}) = \hat q_h(\hat{\mathbf{p}}_i) - \hat q_h(\hat{\mathbf{p}}_0) = q_h(\mathbf{p}_i^K) - q_h(\mathbf{p}_0^K)$.
Consequently, it follows directly from the construction of $\hat{\mathbf\Lambda}_i(\hat\BB_h)$ and the properties of the nonlinear weight $\lambda_i(\hat\BB_h)$ that
\begin{align*}
    \hat{\mathbf\Lambda}_i(\hat\BB_h)  : 
    \partial_{\hat x_i} \hat{\mathcal{I}}_h  \partial_{\BB} \tilde W(\hat\BB_h)
    = \partial_{\hat x_i} \hat{\mathcal{I}}_h  
    \tilde W^{\sharp}(\hat \BB_h),
\end{align*}
for all $i\in\{1,\ldots,d\}$.
Using this identity, we can establish the global relationship on any element $K\in\Th$. For any $i\in\{1,\ldots,d\}$, applying the transformation rules yields
\begin{align*}
    &\sum\limits_{j=1}^d 
    \mathbf\Lambda_{i,j} (\BB_h) : \partial_{x_j} \mathcal{I}_h  \partial_{\BB} \tilde W(\BB_h)
    \\
    &=
    \sum\limits_{j,m=1}^d \Big( [(D\boldsymbol\Phi_K)^{-\top}]_{i,m} \,
    \hat{\mathbf\Lambda}_{m}(\hat\BB_h) \, [(D\boldsymbol\Phi_K)^\top]_{m,j} \Big)
    : \Big( \sum\limits_{k=1}^d [(D\boldsymbol\Phi_K)^{-\top}]_{j,k} \, \partial_{\hat x_k} \hat{\mathcal{I}}_h \partial_{\BB} \tilde W(\hat \BB_h) \Big)
    \\
    &= \sum\limits_{m=1}^d 
    [(D\boldsymbol\Phi_K)^{-\top}]_{i,m} \,
    \hat{\mathbf\Lambda}_{m}(\hat\BB_h) \, 
    : \partial_{\hat x_m} \hat{\mathcal{I}}_h \partial_{\BB} \tilde W(\hat \BB_h)
    \\
    &= \sum\limits_{m=1}^d 
    [(D\boldsymbol\Phi_K)^{-\top}]_{i,m} \, 
    \partial_{\hat x_m} \hat{\mathcal{I}}_h
    \tilde W^{\sharp}(\hat \BB_h) 
    = \partial_{x_i} \mathcal{I}_h \tilde W^{\sharp}
    (\BB_h)  \, .
\end{align*}
In the above derivation, we utilised the transformation of the gradient operator,
\begin{align*}
    \partial_{x_i} q_h(\boldsymbol\Phi_K(\mathbf{\hat x})) = \sum_{m=1}^d [(D\boldsymbol\Phi_K)^{-\top}]_{i,m} \, \partial_{\hat x_m} \hat q_h(\mathbf{\hat x}),
\end{align*}
which holds for any $\mathbf{\hat x}\in \hat K$, $i\in\{1,\ldots,d\}$, and appropriate discrete function $q_h$. We also applied the matrix identity
\begin{align*}
    \sum_{j=1}^d [(D\boldsymbol\Phi_K)^{\top}]_{m,j} [(D\boldsymbol\Phi_K)^{-\top}]_{j,k} = \delta_{m,k} \,,
\end{align*}
where $\delta_{m,k}$ denotes the Kronecker delta for any $m,k\in\{1,\ldots,d\}$.

Assuming that the family of triangulations is shape-regular, the property $\lambda_i(\hat{\BB}_h) \in (0,1)$ for distinct nodal values, together with the definition at coincident values, directly implies the uniform stability bound
\begin{align}
    \max_{i,j\in\{1,\ldots,d\}} \|\mathbf\Lambda_{i,j}(\BB_h)\|_{L^\infty(K)}
    \leq C \|\BB_h\|_{L^\infty(K)},
\end{align}
for any element $K\in\Th$. This estimate is a consequence of the standard geometric property of shape-regular meshes
\begin{align*}
    |(D\boldsymbol\Phi_K)^\top| \, |(D\boldsymbol\Phi_K)^{-\top}| \leq C,
\end{align*}
which ensures that the condition number of the transformation Jacobian is uniformly bounded.

For the approximation bound, we regard each constant $\hat{\mathbf\Lambda}_m$ also as a constant on $K$. Both $\hat{\mathbf\Lambda}_m$ and $\BB_h(x)$ lie in the convex hull of the nodal values. Their difference is therefore bounded by the diameter of that hull. Since $\nabla\BB_h$ is constant on $K$ and $|\mathbf{p}_\ell^K-\mathbf{p}_m^K|\leq h_K$, the same geometric bound gives
\begin{align}
     \nonumber
    \| \mathbf\Lambda_{i,j}(\BB_h) - \delta_{i,j}\, \BB_h \|_{L^p(K)}
    &\leq C \sum_{m=1}^d \| \hat{\mathbf\Lambda}_{m}(\hat{\BB}_h) - \BB_h\|_{L^p(K)}
    \\
    \nonumber
    &\leq C |K|^{1/p} \max_{\ell,m\in\{0,\ldots,d\}} | \BB_h(\mathbf{p}_\ell^K) - \BB_h(\mathbf{p}_m^K) |
    \\
    &\leq C h_K \|\nabla \BB_h\|_{L^p(K)}. \label{eq:diskrete_kettenregel_error}
\end{align}
This bound holds for all $i,j\in\{1,\ldots,d\}$, any element $K\in\Th$, and any exponent $p\in[1,\infty]$, where we adopt the convention that $1/p=0$ when $p=\infty$.

\subsection{Discretisations}

We now introduce two fully discrete counterparts of Problems~\ref{prob:td} and \ref{prob:tdspecial}. 
Problem~\ref{prob:fully2} uses the separable energy $W(\phi,\BB)=\kappa(\phi)\tilde W(\BB)$ and its strict convexity and positivity assumptions from Assumption~\ref{Assumptions}. The time averages of the non-linear derivatives are those in Section~\ref{sec:time}, evaluated pointwise and thus also at the quadrature nodes. 
We use the coefficient notation
\begin{align*}
    \widetilde\rho_h^k:=\widetilde\rho(\phi_h^k),\qquad
  \rho_h^*:=\rho(\phi_h^*),\quad
  \hat\vv_h^n:=\vv_h^n-\frac{\tau}{\rho_{\min}}\phi_h^*\nabla\mu_h^{n+1}, \quad \mathbf J_h^k=-a_\rho m(\phi_h^k)\nabla\mu_h^k,
  \qquad a_\rho:=\frac{\rho_1-\rho_{-1}}{2},
\end{align*}
Moreover, starred quantities have the meaning specified in Section~\ref{sec:time}. Each occurrence of the same starred quantity uses the same evaluation. In particular, the same $\BB_h^*$ must be used in the paired momentum and stretching terms.

As in Remark~\ref{remark:time-discrete-decoupled}, the two subsystems can be solved sequentially if $\phi_h^*$ and the phase-field coefficients are determined in advance from known data. Once $(\phi_h^{n+1},\mu_h^{n+1})$ has been computed, both $\mathbf J_h^{n}$ and $\mathbf J_h^{n+1}$ are available for the momentum equation. The energy estimate below also holds if the starred quantities are chosen in a coupled way, although in this case the two subsystems may no longer be solved separately.

\begin{problem}\label{prob:fully1}
 Given $(\vv^n_h,\BB^n_h,\phi^n_h)\in \Xh\times\Mh\times\Vh$ with admissible $\BB_h^n$, we seek functions $(\vv^{n+1}_h,\pi^{n+1}_h,\BB^{n+1}_h,\phi^{n+1}_h,\mu^{n+1}_h)\in \Xh\times\Qh\times\Mh\times\Vh\times\Vh$ such that the variational system
\begin{subequations}
\begin{align}
    \frac{1}{\tau}&\la \widetilde\rho_h^n(\vv_h^{n+1}-\vv_h^n) + \tfrac{1}{2} \vv_h^{n+1}(\widetilde\rho_h^{n+1}-\widetilde\rho_h^n), \ww_h\ra + \mathbf{c}_\mathrm{skw}(\rho_h^*\vv_h^*+\mathbf{J}_h^*;\vv_h^{n+1},\ww_h) \notag 
    \\
    &+ \la \widetilde\nu(\phi_h^*)\mathbb{D}\vv_h^{n+1},\mathbb{D}\ww_h \ra- \la \pi_h^{n+1},\div(\ww_h) \ra  + \mathbf{c}(\ww_h;\mu^{n+1}_h,\phi^*_h)
    \notag
    \\
    &+2 \la \mathcal{I}_h[\partial_\BB W(\phi_h^{n+1},\BB_h^{n+1})\BB_h^*],\nabla\ww_h \ra - \mathbf{c}(\ww_h;\BB_h^*,\mathcal{I}_h[\partial_\BB W(\phi_h^{n+1},\BB_h^{n+1})]) = 0, \label{eq:fdA1}
    \\[0.1cm]
    &\la \div(\vv_h^{n+1}),q_h \ra =0, \label{eq:fdA2}
    \\[0.1cm]
    \frac{1}{\tau}&\la \BB_h^{n+1}-\BB_h^n,\CC_h \ra_h  + \mathbf{c}(\vv_h^{n+1};\BB_h^*,\CC_h) -2\la \mathcal{I}_h[\CC_h\BB_h^{*}],\nabla\vv_h^{n+1} \ra 
    + \la \beta(\phi^*_h)\BB_h^{n+1}\partial_\BB W(\phi_h^{n+1},\BB_h^{n+1}),\CC_h \ra_h 
    \notag
    \\
    & + \varepsilon\la \nabla \mathcal{I}_h[\BB_h^{n+1}\partial_\BB W(\phi_h^{n+1},\BB_h^{n+1})],\nabla\mathcal{I}_h[\BB_h^{n+1}\CC_h + \CC_h\BB_h^{n+1}] \ra=0,  \label{eq:fdA3}
    \\[0.1cm]
    \frac{1}{\tau}&\la \phi_h^{n+1}-\phi_h^n,\psi_h \ra - \mathbf{c}(\hat\vv_h^n;\psi_h,\phi^*_h) + \la m(\phi^*_h)\nabla\mu_h^{n+1},\nabla\psi_h \ra = 0, \label{eq:fdA4}
    \\[0.1cm] 
    &\la \mu_h^{n+1},\xi_h \ra - \gamma\la \nabla\phi_h^{n+1},\nabla\xi_h \ra - \la \Psi'(\phi^{n+1}_h,\phi^n_h) + \partial_\phi W(\phi^{n+1}_h,\phi^n_h,\BB^n_h),\xi_h \ra_h = 0.   \label{eq:fdA5}
\end{align}
\end{subequations}
holds for any $(\ww_h,q_h,\CC_h,\psi_h,\xi_h)\in \Xh\times\Qh\times\Mh\times\Vh\times\Vh.$
\end{problem}

\begin{problem}\label{prob:fully2}
Given $(\vv^n_h,\BB^n_h,\phi^n_h)\in \Xh\times\Mh\times\Vh$ with admissible $\BB_h^n$, we seek functions $(\vv^{n+1}_h,\pi^{n+1}_h,\BB^{n+1}_h,\phi^{n+1}_h,\mu^{n+1}_h)\in \Xh\times\Qh\times\Mh\times\Vh\times\Vh$ such that the variational system
\begin{subequations}
\begin{align}
    \frac{1}{\tau}&\la \widetilde\rho_h^n(\vv_h^{n+1}-\vv_h^n) + \tfrac{1}{2}\vv_h^{n+1}(\widetilde\rho_h^{n+1}-\widetilde\rho_h^n), \ww_h\ra + \mathbf{c}_\mathrm{skw}(\rho_h^*\vv_h^*+\mathbf{J}_h^*;\vv_h^{n+1},\ww_h) \notag 
    \\
    &+ \la \widetilde\nu(\phi_h^*)\mathbb{D}\vv_h^{n+1},\mathbb{D}\ww_h \ra- \la \pi_h^{n+1},\div(\ww_h) \ra  + \mathbf{c}(\ww_h;\mu^{n+1}_h,\phi^*_h)
    \notag
    \\
    &+2 \la \kappa(\phi_h^{n+1}) \mathcal{I}_h[\partial_\BB \tilde W(\BB_h^{n+1})\BB_h^*],\nabla\ww_h \ra + \la \div(\kappa(\phi_h^{n+1})\ww_h),
    \mathcal{I}_h[ \tilde W(\BB_h^{n+1})  
    ] \ra = 0,  \label{eq:fdB1}
    \\[0.1cm]
    &\la \div(\vv_h^{n+1}),q_h \ra =0, \label{eq:fdB2}
    \\[0.1cm]
    \frac{1}{\tau}&\la \BB_h^{n+1}-\BB_h^n,\kappa(\phi_h^{n+1})\CC_h \ra_h  - \mathbf{c}_{\mathrm{cr}}(\kappa(\phi_h^{n+1})\vv_h^{n+1}; \CC_h,\BB_h^{n+1}) - \la \div(\kappa(\phi_h^{n+1})\vv_h^{n+1}),
    \mathcal{I}_h[\BB_h^{n+1}:\CC_h]  \ra \notag
    \\
    &-2\la \kappa(\phi_h^{n+1})\mathcal{I}_h[\CC_h\BB_h^{*}],\nabla\vv_h^{n+1} \ra + \la \beta(\phi^*_h)\kappa(\phi_h^{n+1})\BB_h^{n+1}\partial_\BB \tilde W(\BB_h^{n+1}),\kappa(\phi_h^{n+1})\CC_h \ra_h 
    \notag
    \\
    & + \varepsilon\la \nabla \mathcal{I}_h[\kappa(\phi_h^{n+1})\BB_h^{n+1}\partial_\BB \tilde W(\BB_h^{n+1})],\nabla\mathcal{I}_h[\kappa(\phi_h^{n+1})(\BB_h^{n+1}\CC_h + \CC_h\BB_h^{n+1})] \ra=0,  \label{eq:fdB3}
    \\[0.1cm]
    \frac{1}{\tau}&\la \phi_h^{n+1}-\phi_h^n,\psi_h \ra - \mathbf{c}(\hat\vv_h^n;\psi_h,\phi^*_h) + \la m(\phi^*_h)\nabla\mu_h^{n+1},\nabla\psi_h \ra = 0, \label{eq:fdB4}
    \\[0.1cm] 
    &\la \mu_h^{n+1},\xi_h \ra - \gamma\la \nabla\phi_h^{n+1},\nabla\xi_h \ra - \la \Psi'(\phi^{n+1}_h,\phi^n_h) + \kappa'(\phi_h^{n+1},\phi_h^n)\tilde W(\BB^n_h),\xi_h \ra_h = 0, \label{eq:fdB5}
 \end{align}
\end{subequations}
 holds for any $(\ww_h,q_h,\CC_h,\psi_h,\xi_h)\in \Xh\times\Qh\times\Mh\times\Vh\times\Vh.$
\end{problem}

Here, we introduced the notation
\begin{align}
    \mathbf{c}_{\mathrm{cr}}(\ww; \CC_h,\BB_h) 
   = \sum_{i,j=1}^d \la \ww_i \, \mathbf\Lambda_{i,j}(\BB_h) , \partial_{x_j} \CC_h \ra \, ,
\end{align}
for $\ww \in L^2(\Omega)^d$, $\CC_h \in \Mh$, and admissible $\BB_h \in \Mh$.

\begin{remark}
In Problems~\ref{prob:fully1} and \ref{prob:fully2}, we employ nodal interpolation and mass-lumped inner products in selected terms. These modifications are essential for establishing the discrete energy-dissipation laws. In particular, they let us test the viscoelastic equations with nodal interpolants of non-linear functions and exploit the corresponding discrete identities in the energy estimates.
\end{remark}

\subsection{Structure-preserving property}

\begin{theorem} \label{thm:fe_energy}
Let the assumptions of Sections~\ref{sec:Not} and \ref{sec:time} hold.
Every solution of Problem \ref{prob:fully1} $(i=1)$ or Problem \ref{prob:fully2} $(i=2)$ with $\BB_h^n(z),\BB_h^{n+1}(z)\in\mathcal U$ at every node $z \in \mathcal{N}_h$, using the same starred quantities in the paired terms, satisfies conservation of mass and the discrete energy dissipation inequality 
\begin{align}
    \label{eq:fe_mass_law}
    \la \phi_h^{n+1}-\phi_h^n,1 \ra &= 0,
    \\
    \label{eq:fe_energy_law}
    \widetilde E_h(\vv_h^{n+1},\BB_h^{n+1},\phi_h^{n+1})-\widetilde E_h(\vv_h^{n},\BB_h^{n},\phi_h^{n}) 
    &\leq -\tau \mathcal{D}_{\phi_h^*}^i(\vv_h^{n+1},\mu_h^{n+1},\BB_h^{n+1}) - \mathcal{D}_{\mathrm{num}}^i
 \end{align}
 with numerical dissipation $\mathcal{D}_{\mathrm{num}}^i$ given by \eqref{eq:fdnumdiff1}, where the fully discrete energy and discrete dissipation given by
 \begin{align*}
  \widetilde E_h(\vv,\BB,\phi)&:= \int_\Omega \Big( \frac{\widetilde\rho(\phi)}{2}\snorm{\vv}^2 + \mathcal{I}_h[W(\phi,\BB)+\Psi(\phi)] + \frac{\gamma}{2}\snorm{\nabla\phi}^2 \Big) \mathrm{d}x, 
  \\[0.1cm]
  \mathcal{D}_{\phi_h^*}^1(\vv_h^{n+1},\mu_h^{n+1},\BB_h^{n+1}) &:= \la \widetilde\nu(\phi_h^*)\mathbb{D}\vv_h^{n+1},\mathbb{D}\vv_h^{n+1}\ra + \la m(\phi_h^*)\nabla\mu_h^{n+1},\nabla\mu_h^{n+1}\ra 
  \\
  &+ \la \beta(\phi_h^*)\BB_h^{n+1}\partial_\BB W(\phi_h^{n+1},\BB_h^{n+1}),\partial_\BB W(\phi_h^{n+1},\BB_h^{n+1})\ra_h 
  + 2\varepsilon\norm{\nabla \mathcal{I}_h[\BB_h^{n+1}\partial_\BB W(\phi_h^{n+1},\BB_h^{n+1})]}_0^2,
  \\[0.1cm]
  \mathcal{D}_{\phi_h^*}^2(\vv_h^{n+1},\mu_h^{n+1},\BB_h^{n+1}) &:= \la \widetilde\nu(\phi_h^*)\mathbb{D}\vv_h^{n+1},\mathbb{D}\vv_h^{n+1}\ra + \la m(\phi_h^*)\nabla\mu_h^{n+1},\nabla\mu_h^{n+1}\ra 
  \\
  &+ \la \beta(\phi_h^*)\kappa(\phi_h^{n+1})^2\BB_h^{n+1}\partial_\BB \tilde W(\BB_h^{n+1}),\partial_\BB \tilde W(\BB_h^{n+1})\ra_h 
  + 2\varepsilon\norm{\nabla \mathcal{I}_h[\kappa(\phi_h^{n+1})\BB_h^{n+1}\partial_\BB \tilde W(\BB_h^{n+1})]}_0^2.
 \end{align*}
\end{theorem}

\begin{proof}
The test $\psi_h=1$ in \eqref{eq:fdA4} or \eqref{eq:fdB4} gives conservation of mass. 
We now prove the energy estimate, following the arguments of the time-discrete case.

For brevity, write $\overline{\vv}_h:=\vv_h^{n+1}-\vv_h^n$, $\overline{\BB}_h:=\BB_h^{n+1}-\BB_h^n$, and $\overline{\phi}_h:=\phi_h^{n+1}-\phi_h^n$.
We first define the convexity remainders
\begin{align*}
    \mathcal R_h^1 :=& \big\langle
    W(\phi_h^{n+1},\BB_h^n)
    -W(\phi_h^{n+1},\BB_h^{n+1})
    +\partial_\BB W(\phi_h^{n+1},\BB_h^{n+1}):\overline{\BB}_h,
    1\big\rangle_h,
    \\
    \mathcal R_h^2 :=& \big\langle
    \kappa(\phi_h^{n+1})
    \big[
    \tilde W(\BB_h^n)-\tilde W(\BB_h^{n+1})
    +\partial_\BB\tilde W(\BB_h^{n+1}):\overline{\BB}_h
    \big],1\big\rangle_h.
\end{align*}
By convexity of the elastic energies and positivity of the nodal quadrature weights, both remainders are non-negative. In particular, the corresponding Taylor remainders can be written as integrals of the second derivatives along the segments between $\BB_h^n$ and $\BB_h^{n+1}$ at each node, and these segments remain in $\mathcal U$ by convexity.

Using the kinetic energy identity, Lemma~\ref{lem:exacttime}, and $\xi_h=\overline{\phi}_h$ in \eqref{eq:fdA5}, we obtain for the first scheme
\begin{align*}
    \widetilde E_h^{n+1}-\widetilde E_h^n
    =& \big\langle
    \widetilde\rho_h^n\overline{\vv}_h
    +\tfrac12\vv_h^{n+1}
    (\widetilde\rho_h^{n+1}-\widetilde\rho_h^n),
    \vv_h^{n+1}\big\rangle
    +\big\langle
    \overline{\BB}_h,
    \partial_\BB W(\phi_h^{n+1},\BB_h^{n+1})
    \big\rangle_h
    +\big\langle\mu_h^{n+1},\overline{\phi}_h\big\rangle
    \\
    &-\mathcal R_h^1
    -\frac12\big\langle
    \widetilde\rho_h^n\overline{\vv}_h,\overline{\vv}_h
    \big\rangle
    -\frac\gamma2\|\nabla\overline{\phi}_h\|_0^2.
\end{align*}
For the separable scheme, the identity follows from \eqref{eq:fdB5}, with $\mathcal R_h^1$ replaced by $\mathcal R_h^2$ and the elastic term replaced by
\begin{align*}
    \big\langle \kappa(\phi_h^{n+1})\overline{\BB}_h,
    \partial_\BB\tilde W(\BB_h^{n+1}) \big\rangle_h.
\end{align*}

For Problem~\ref{prob:fully1}, we choose the admissible test functions
\begin{align*}
    \ww_h = \tau\vv_h^{n+1}, \qquad
    q_h=\tau\pi_h^{n+1}, \qquad
    \CC_h = \tau\mathcal I_h
    [\partial_\BB W(\phi_h^{n+1},\BB_h^{n+1})],
    \qquad
    \psi_h= \tau \mu_h^{n+1},
\end{align*}
and insert them into \eqref{eq:fdA1}--\eqref{eq:fdA4}. Then, we proceed as in the time-discrete proof.
For Problem~\ref{prob:fully2}, we use the same tests,
except for
\begin{align*}
    \CC_h = \tau\mathcal I_h [\partial_\BB\tilde W(\BB_h^{n+1})].
\end{align*}
Here we note that, as in the time-discrete proof, the elastic transport terms 
reduce, using \eqref{eq:energy_dual} and the discrete chain rule \eqref{eq:diskrete_kettenregel}, to
\begin{align*}
    &-\big\langle
    \div(\kappa(\phi_h^{n+1})\vv_h^{n+1}),
    \mathcal I_h\tilde W^\sharp(\BB_h^{n+1})
    \big \rangle
    -\big\langle
    \kappa(\phi_h^{n+1})\vv_h^{n+1},
    \nabla\mathcal I_h\tilde W^\sharp(\BB_h^{n+1}) \big\rangle
    =0,
\end{align*}
where the equality follows by integration by parts over $\Omega$.

Combining the tested equations with the energy increment therefore gives, for $i=1,2$,
\begin{align*}
    &\widetilde E_h^{n+1}-\widetilde E_h^n
    +\tau\mathcal D_{\phi_h^*}^i
    +\mathcal R_h^i
    +\frac12\big\langle
    \widetilde\rho_h^n\overline{\vv}_h,\overline{\vv}_h
    \big\rangle
    +\frac\gamma2 \|\nabla\overline{\phi}_h\|_0^2
    +\frac{\tau^2}{\rho_{\min}} \|\phi_h^*\nabla\mu_h^{n+1}\|_0^2
    =-\tau\big\langle \overline{\vv}_h, \phi_h^*\nabla\mu_h^{n+1} \big\rangle.
\end{align*}
Here the dissipation terms are evaluated at the arguments in \eqref{eq:fe_energy_law}.
By the lower density bound in Assumption~\ref{Assumptions2} and Young's inequality,
\begin{align*}
    &\big| \tau\big\langle
    \overline{\vv}_h,\phi_h^*\nabla\mu_h^{n+1} \big\rangle \big|
    \leq
    \frac38 \big\langle \widetilde\rho_h^n\overline{\vv}_h, \overline{\vv}_h
    \big\rangle
    +\frac{2\tau^2}{3\rho_{\min}} \|\phi_h^*\nabla\mu_h^{n+1}\|_0^2.
\end{align*}
Thus, \eqref{eq:fe_energy_law} follows with
\begin{align}
    \mathcal D_{\mathrm{num}}^i :=& \mathcal R_h^i
    +\frac\gamma2\|\nabla\overline{\phi}_h\|_0^2
    +\frac18\big\langle
    \widetilde\rho_h^n\overline{\vv}_h,\overline{\vv}_h
    \big\rangle
    +\frac{\tau^2}{3\rho_{\min}}
    \|\phi_h^*\nabla\mu_h^{n+1}\|_0^2
    \geq 0,
    \label{eq:fdnumdiff1}
\end{align}
This proves the theorem.
\end{proof}

\begin{remark}\label{rem:fully-discrete}
\begin{enumerate}
\item The energy argument also applies to other conforming velocity-pressure pairs if the scalar and tensor spaces and the interpolation identities used above are retained. Inf-sup stability is a separate issue from this conditional energy estimate. A pressure-stabilised variant requires a compatible modification of the continuity equation: if $\la\div(\vv_h^{n+1}),q_h\ra=-s_h(\pi_h^{n+1},q_h)$ with symmetric positive semidefinite $s_h$, the balance contains the additional non-negative term $\tau s_h(\pi_h^{n+1},\pi_h^{n+1})$.

\item Choosing $\BB^*=\BB^n$ need not simplify the nonlinear system compared with $\BB^*=\BB^{n+1}$. For the typical energies used in the literature (cf.~Section~\ref{sec:elastic-energies}), the term $\partial_\BB W(\phi^{n+1},\BB^{n+1})\BB^{n+1}$ is often much better behaved than $\partial_\BB W(\phi^{n+1},\BB^{n+1})\BB^{n}$ as the inverse matrices stemming from the logarithmic component cancel.

\item The statement about conservation of mass concerns $\la\phi_h,1\ra$, and consequently also $\la\rho(\phi_h),1\ra$ for the affine physical density $\rho(\phi_h) = \frac{\rho_1 - \rho_{-1}}{2} \phi_h + \frac{\rho_1 + \rho_{-1}}{2}$. It does not imply conservation of $\la\widetilde\rho(\phi_h),1\ra$ for the modified density with cut-offs.

\item The theorem is conditional on the existence of an admissible discrete solution. It does not establish existence, preservation of $\mathcal U$, or convergence to a weak solution. These questions are left for future work.
\end{enumerate}
\end{remark}

\subsection{Numerical algorithms}

The following algorithms, i.e., Algorithms~\ref{alg:fully1} and~\ref{alg:fully2}, summarise the segregated solution strategy for choices of the starred quantities that satisfy the dependency conditions stated above. At each time step, we first solve the nonlinear phase-field subsystem, followed by the coupled velocity-pressure and viscoelastic subsystem.

\begin{algorithm}[htbp]
\caption{Fully discrete scheme for a general elastic energy}
\label{alg:fully1}
\begin{algorithmic}[1]
\Require Admissible initial data $(\vv_h^0,\BB_h^0,\phi_h^0)$, initial time-step size $\tau_0>0$, final time $T$, and numerical tolerances.
\State Initialise $\mu_h^0$ from \eqref{eq:mu_init} and compute $\mathbf J_h^0$ if required.
\State Set $n=0$, $t^0=0$.
\While{$t^n<T$}
    \State Choose $0<\tau_n\leq T-t^n$.
    \State Solve \eqref{eq:fdA4}--\eqref{eq:fdA5} for $(\phi_h^{n+1},\mu_h^{n+1})$.
    \State Update the required coefficients and fluxes.
    \State Solve \eqref{eq:fdA1}--\eqref{eq:fdA3} for $(\vv_h^{n+1},\pi_h^{n+1},\BB_h^{n+1})$.
    \State Verify solver convergence, admissibility of $\BB_h^{n+1}$, and
    \begin{align*}
        &|\langle\phi_h^{n+1}-\phi_h^n,1\rangle|
        \leq \mathrm{tol}_{\mathrm{mass}},
        \\
        &\widetilde E_h^{n+1}-\widetilde E_h^n
        +\tau_n\mathcal D_{\phi_h^*}^1(\vv_h^{n+1},\mu_h^{n+1},\BB_h^{n+1})
        +\mathcal D_{\mathrm{num}}^1
        \leq \mathrm{tol}_{\mathrm{energy}}.
    \end{align*}
    \State Optionally evaluate
    \eqref{eq:adaptive_energy} or
    \eqref{eq:adaptive_phase}.
    \If{all acceptance criteria are satisfied}
        \State Set $t^{n+1}=t^n+\tau_n$.
        \State Optionally adjust the next time-step size.
        \State Set $n\gets n+1$.
    \Else
        \State Reduce $\tau_n$ and repeat the time step.
        \State Abort if the minimum time-step size
        or maximum number of retries is reached.
    \EndIf
\EndWhile
\end{algorithmic}
\end{algorithm}

\begin{algorithm}[htbp]
\caption{Fully discrete scheme for a separable elastic energy}
\label{alg:fully2}
\begin{algorithmic}[1]
\Require Admissible initial data $(\vv_h^0,\BB_h^0,\phi_h^0)$, initial time-step size $\tau_0>0$, final time $T$, and numerical tolerances.
\State Initialise $\mu_h^0$ from \eqref{eq:mu_init} and compute $\mathbf J_h^0$ if required.
\State Set $n=0$, $t^0=0$.
\While{$t^n<T$}
    \State Choose $0<\tau_n\leq T-t^n$.
    \State Solve \eqref{eq:fdB4}--\eqref{eq:fdB5} for $(\phi_h^{n+1},\mu_h^{n+1})$.
    \State Update the required coefficients and fluxes.
    \State Solve \eqref{eq:fdB1}--\eqref{eq:fdB3} for $(\vv_h^{n+1},\pi_h^{n+1},\BB_h^{n+1})$.
    \State Verify solver convergence, admissibility of $\BB_h^{n+1}$, and
    \begin{align*}
        &|\langle\phi_h^{n+1}-\phi_h^n,1\rangle|
        \leq \mathrm{tol}_{\mathrm{mass}},
        \\
        &\widetilde E_h^{n+1}-\widetilde E_h^n
        +\tau_n\mathcal D_{\phi_h^*}^2(\vv_h^{n+1},\mu_h^{n+1},\BB_h^{n+1})
        +\mathcal D_{\mathrm{num}}^2
        \leq \mathrm{tol}_{\mathrm{energy}}.
    \end{align*}
    \State Optionally evaluate
    \eqref{eq:adaptive_energy} or
    \eqref{eq:adaptive_phase}.
    \If{all acceptance criteria are satisfied}
        \State Set $t^{n+1}=t^n+\tau_n$.
        \State Optionally adjust the next time-step size.
        \State Set $n\gets n+1$.
    \Else
        \State Reduce $\tau_n$ and repeat the time step.
        \State Abort if the minimum time-step size or maximum number of retries is reached.
    \EndIf
\EndWhile
\end{algorithmic}
\end{algorithm}

For the phase-field subsystems, we recommend Newton-type methods, provided that the system sizes permit their efficient implementation. For the viscoelastic subsystems \eqref{eq:fdA1}--\eqref{eq:fdA3} and \eqref{eq:fdB1}--\eqref{eq:fdB3}, Jacobian-free quasi-Newton methods, such as Broyden-type methods, or Picard fixed-point iterations may be more convenient. In particular, nodal interpolation of nonlinear terms and the discrete convective operator $\mathbf{c}_{\mathrm{cr}}$ complicate constructing the corresponding Jacobians. A further splitting between the conformation tensor and the velocity-pressure subsystem may therefore be advantageous within the nonlinear iteration.

The algorithms start from given admissible discrete data $(\vv_h^0,\BB_h^0,\phi_h^0)$ in the stated finite element spaces. When an old flux is required, its initial chemical potential is uniquely defined by the $L^2$ mass matrix through
\begin{align}
    \label{eq:mu_init}
    \la\mu_h^0,\xi_h\ra
   =\gamma\la\nabla\phi_h^0,\nabla\xi_h\ra
    +\la\Psi'(\phi_h^0)+\partial_\phi W(\phi_h^0,\BB_h^0),\xi_h\ra_h
    \quad\forall\xi_h\in\Vh,
\end{align}
followed by the physical flux formula for $\mathbf J_h^0$ above. 

Since the nonlinear systems are solved only up to a prescribed tolerance, we additionally monitor mass conservation, admissibility of the conformation tensor, and the discrete energy-dissipation inequality. 
At each finite element node, the smallest eigenvalue must exceed a given positive tolerance, and all other conditions defining $\mathcal U$ must be satisfied. These checks help identify iterates or candidates that lie outside $\mathcal U$, but they do not guarantee that the nonlinear solver stays within $\mathcal U$. 
Conservation and dissipation are checked within numerical tolerances that account for solver errors and floating-point arithmetic. If the nonlinear equations are not solved exactly, additional residual terms appear in the energy balance. The resulting deviation from the discrete energy law can also indicate adaptive time stepping, as discussed below.

\begin{remark}[Adaptive time stepping] \label{remark:adaptive-time-stepping}
Both algorithms also admit adaptive time stepping, where the time-step size $\tau_n$ is adjusted according to suitable numerical criteria.
We propose two possible strategies.

Following \cite{GuillenGonzalesTierra14}, the first strategy uses the energy-balance indicator
\begin{equation}\label{eq:adaptive_energy}
    R_E^{n+1,i}
    := \widetilde E_h^{n+1}-\widetilde E_h^n
    +\tau_n\mathcal D_{\phi_h^*}^i(\vv_h^{n+1},\mu_h^{n+1},\BB_h^{n+1}),
    \qquad i\in\{1,2\}.
\end{equation}
Given thresholds $0<\eta_E^{\min}<\eta_E^{\max}$ and $\theta>1$, the time step is rejected and reduced to $\tau_n/\theta$ if $|R_E^{n+1,i}|>\eta_E^{\max}$. If $|R_E^{n+1,i}|<\eta_E^{\min}$, the next time-step size may be increased to $\theta\tau_n$.

Alternatively, motivated by \cite{banas_nurnberg_2008_adaptive}, we consider the phase-field variation
\begin{equation}\label{eq:adaptive_phase}
    R_\phi^{n+1}
    := \frac{1}{\tau_n}
    \|\nabla(\phi_h^{n+1}-\phi_h^n)\|_0.
\end{equation}
For a prescribed tolerance $\eta_\phi>0$, the time step is reduced by a factor $1/\sqrt{2}$ if $R_\phi^{n+1}>\eta_\phi$. If $R_\phi^{n+1}<0.3\eta_\phi$, the next time-step size may be increased by a factor $\sqrt{2}$, subject to an upper bound $\tau_{\max}$.

These criteria are heuristic and are not guaranteed to estimate the local error. For an exact admissible solution, \eqref{eq:fe_energy_law} implies $R_E^{n+1,i}\leq-\mathcal D_{\mathrm{num}}^i\leq0$. Thus, $|R_E^{n+1,i}|$ includes the effect of numerical dissipation. A positive value above the solver tolerance indicates that the energy check is not satisfied. Furthermore, for a smooth solution, $R_\phi^{n+1}$ approximates $\|\nabla\partial_t\phi\|_0$ and may therefore remain large even if the time step is reduced. Hence, neither criterion guarantees that a time step will eventually be accepted.

Rejected time steps are repeated from the last accepted state, and all quantities depending on $\tau_n$, including $\hat\vv_h^n$ and $\mathcal D_{\mathrm{num}}^i$, are updated. Replacing $\tau$ by $\tau_n>0$ in the schemes and the proof preserves the energy inequality for each accepted solution, provided the solve is exact and the solution is admissible. For inexact solves, the numerical checks are still required.

\end{remark}

\section{Numerical experiments}\label{sec:exp}

We present four numerical experiments for the fully discrete schemes of Section~\ref{sec:Full}.
Section~\ref{sec:exp_setup} describes the common discretisation and the monitored quantities.
In Section~\ref{sec:exp_convergence}, we study the experimental orders of convergence in space and time of Problem~\ref{prob:fully1} and Problem~\ref{prob:fully2} for a separable elastic energy, to which both schemes apply.
In Section~\ref{sec:exp_drop}, we simulate the relaxation of an elliptic droplet with Problem~\ref{prob:fully1}, the Oldroyd-B energy and material parameters that vary by several orders of magnitude across the interface.
We check the Newtonian limit of vanishing relaxation time, observe the elastic memory of a viscoelastic droplet, and compare the results with those of Problem~\ref{prob:fully2}. In Section~\ref{sec:exp_kissing}, we consider the coalescence of two touching droplets, where one phase is viscoelastic and the other is Newtonian; we use Problem~\ref{prob:fully2} as the main scheme and Problem~\ref{prob:fully1} for comparison, and examine how the relaxation time of the viscoelastic phase modifies the oscillation of the merged droplet.
Finally, in Section~\ref{sec:exp_separation}, we apply Problem~\ref{prob:fully2} to the phase separation of a symmetric mixture in which one of the two phases is viscoelastic, so that the interfaces form spontaneously and change their topology repeatedly, and we study the influence of the elastic stresses on the coarsening morphology.

\subsection{Discretisation and common setup} \label{sec:exp_setup}

All experiments are carried out on $\Omega=(0,L)^2$ with periodic boundary conditions, i.e.\ in the setting~(B1) of Assumption~\ref{ass:boundary}, and with $L=1$ unless stated otherwise.
We divide each cell of a uniform $N\times N$ Cartesian grid into two triangles, so that the mesh size is $h=\sqrt{2}\,L/N$. We use continuous $\mathbb{P}_1$ elements for $\phi$, $\mu$ and each independent component of the symmetric conformation tensor $\BB$.
For velocity and pressure, we use either the MINI pair, i.e., continuous $\mathbb{P}_1$ velocities enriched by cubic element bubbles and continuous $\mathbb{P}_1$ pressures, or the Taylor--Hood pair $\mathbb{P}_2/\mathbb{P}_1$.
Both pairs are conforming and inf-sup stable, so that the energy estimate of Theorem~\ref{thm:fe_energy} applies without modification, cf.~Remark~\ref{rem:fully-discrete}.
The pressure is normalised to have zero mean.

In all experiments, we use the double-well potential
\begin{equation}\label{eq:exp_Psi}
    \Psi(s)=\frac{\alpha}{4}\,(s^2-1)^2, \qquad \alpha>0 ,
\end{equation}
a separable elastic energy $W(\phi,\BB)=\kappa(\phi)\widetilde W(\BB)$, a constant mobility $m$, and the stress diffusion operator $\mathcal F$ of Section~\ref{subsec:stressdiff} with coefficient $\varepsilon>0$.
The density is the affine function $\rho(s)=\tfrac12(\rho_1+\rho_{-1})+\tfrac12(\rho_1-\rho_{-1})s$, and the viscosity is affine in $s$ with the constant extensions of Assumption~\ref{Assumptions2} outside $[-1,1]$.
For $\gamma,\alpha>0$, the optimal one-dimensional profile of the diffuse interface is $\phi(x)=\tanh\bigl(x/(\sqrt2\,\xi)\bigr)$ with
\begin{equation}\label{eq:exp_sigma_xi}
    \xi=\sqrt{\gamma/\alpha},
    \qquad
    \sigma=\frac{2\sqrt2}{3}\sqrt{\gamma\alpha},
\end{equation}
where $\xi$ measures the interface thickness and $\sigma$ is the associated surface tension.

In each run, the time-step size $\tau$ is constant; the adaptive strategies in Remark~\ref{remark:adaptive-time-stepping} are not used. The starred quantities are
\begin{equation*}
    \phi^*=\phi^n, \qquad
    \vv^*=\vv^n,\qquad
    \BB^*=\BB^{n+1},  \qquad
    \mathbf J^*=\mathbf J^n,
\end{equation*}
with $\rho^*$ evaluated at $\phi^*$. The initial flux $\mathbf J_h^0$ is computed from $\mu_h^0$ in \eqref{eq:mu_init}. For equal densities, $\mathbf J$ vanishes.
This choice permits the segregated solution strategy of Algorithms~\ref{alg:fully1} and~\ref{alg:fully2}.
We solve the phase-field subsystem by Newton's method and the coupled subsystem for $(\vv,\pi,\BB)$ by a Picard-type iteration, in which the conformation tensor is corrected with the lumped mass matrix scaled by $1/\tau$.
For the Oldroyd-B energy of Section~\ref{sec:exp_drop}, the relaxation term $\beta(\phi^*)\BB\,\partial_\BB W(\phi^{n+1},\BB)=\tfrac12\beta(\phi^*)\kappa(\phi^{n+1})(\BB-\mathbf I)$ is linear in $\BB$.
We include it in the correction operator, which then becomes $\bigl(1/\tau+\tfrac12\beta(\phi^*)\kappa(\phi^{n+1})\bigr)$ times the lumped mass matrix. 
Both iterations are stopped when, for each block, the $\ell^\infty$ norm of the residual is below $10^{-11}+10^{-9}\|R_0\|_{\ell^\infty}$, where $R_0$ denotes the initial residual of that block.
A sparse direct solver solves the linear systems.
Nodal interpolations and lumped products are implemented exactly as prescribed by the schemes, and all remaining integrals are evaluated with quadrature rules that are exact for the resulting polynomial integrands.

We obtain the discrete initial data by nodal interpolation of $\phi_0$ and $\BB_0$, by $L^2$ projection of $\vv_0$ onto the discretely divergence-free velocity space, and by computing $\mu_h^0$ from \eqref{eq:mu_init}.

In every accepted time step, we record the phase-mass drift $M_h^n-M_h^0$ with $M_h^n:=\la\phi_h^n,1\ra$, the smallest nodal eigenvalue
\begin{equation*}
    \lambda_{\min}(\BB_h^n):=\min_{z\in\mathcal N_h}\lambda_{\min}\bigl(\BB_h^n(z)\bigr),
\end{equation*}
and the energy balance of Theorem~\ref{thm:fe_energy},
\begin{equation*}
    S_E^{n+1,i}
    :=\widetilde E_h^{n+1}-\widetilde E_h^n
      +\tau\mathcal D_{\phi_h^*}^i
      +\mathcal D_{\mathrm{num}}^i,
    \qquad i\in\{1,2\},
\end{equation*}
with the dissipation terms of the respective scheme.
For a solution of the discrete system, $S_E^{n+1,i}\le 0$.
We also report the indicator $R_E^{n+1,i}$ from \eqref{eq:adaptive_energy}, which satisfies $R_E^{n+1,i}\le-\mathcal D_{\mathrm{num}}^i\le 0$ for an exact solution.

We implement the schemes in Python using the legacy version of FEniCS~\cite{fenics_book_2012}, which provides the finite element spaces, the periodic degree-of-freedom maps, and the assembly of the variational forms (UFL/FFC).
We implement the scheme-specific operations, i.e., nodal interpolation and mass lumping, the time-averaged derivatives of Section~\ref{sec:time}, the tensors $\mathbf\Lambda_{i,j}$ of Problem~\ref{prob:fully2}, and the nonlinear iterations, in our own NumPy-based routines.
All linear systems are solved by sparse direct LU factorisations via PETSc~3.15~\cite{petsc-user-ref_2021}, using UMFPACK~\cite{Davis2004UMFPACK} and, for the velocity--pressure block of the larger computations, MUMPS~\cite{AmestoyEtAl2001MUMPS}.

\subsection{Convergence and comparison of the schemes}
\label{sec:exp_convergence}

We use the separable and strictly convex elastic energy
\begin{equation}\label{eq:exp_conv_energy}
    W(\phi,\BB)=\kappa(\phi)\,\widetilde W(\BB),
    \qquad
    \widetilde W(\BB)=\frac12|\BB-\mathbf I|^2-\tr{\ln\BB},
\end{equation}
so that both Problem~\ref{prob:fully1} and Problem~\ref{prob:fully2} apply.
The minimiser of $\widetilde W$ is $\BB_{\mathrm{eq}}=b_0\mathbf I$ with $b_0=(1+\sqrt5)/2$, i.e., the energy describes a material with an isotropic pre-strain.
The elastic modulus is interpolated by
\begin{equation*}
    \kappa(s)=\kappa_{-1}+(\kappa_1-\kappa_{-1})\,\omega(s),
    \qquad
    \omega(s)=
    \begin{cases}
    0, & s\leq-1,\\
    6t^5-15t^4+10t^3, & -1<s<1,\\
    1, & s\geq1,
    \end{cases}
\end{equation*}
with $t=(s+1)/2$, where $\omega\in C^2(\RR)$.
Both schemes use the MINI pair, the parameters in Table~\ref{tab:exp_conv_parameters} and the initial data
\begin{equation*}
\begin{gathered}
    \phi_0(x,y)=0.2\cos(2\pi x)\cos(2\pi y),
    \qquad
    \vv_0(x,y)=0.1
    \begin{pmatrix}
    \sin(2\pi x)\cos(2\pi y) \\
    -\cos(2\pi x)\sin(2\pi y)
    \end{pmatrix},
  \qquad
    \BB_0=
    \begin{pmatrix}
    b_0+0.1 & 0
    \\
    0 & b_0-0.1
    \end{pmatrix},
\end{gathered}
\end{equation*}
where $\vv_0$ is divergence-free and $\BB_0$ is a perturbation of the constitutive equilibrium.
All errors are evaluated at the final time $T=0.1$.

\begin{table}[pos=!htbp]
\centering\small

\begin{tabular}{@{}lcc@{\hspace{2.5em}}lc@{\hspace{2.5em}}lc@{}}
\toprule
           & $i=-1$  & $i=1$   &            &           &                 &           \\
\cmidrule(lr){2-3}
$\rho_i$   & $1$     & $2$     & $\gamma$   & $10^{-2}$ & $\beta$         & $1$       \\
$\nu_i$    & $0.1$   & $0.1$   & $\alpha$   & $1$       & $\varepsilon$   & $10^{-3}$ \\
$\kappa_i$ & $0.1$   & $0.2$   & $m$        & $10^{-2}$ & $T$             & $0.1$     \\
\bottomrule
\end{tabular}

\vspace{1.5em}

\begin{tabular}{@{}lccc@{}}
\toprule
Study & $N$ & $\tau$ & Reference \\
\midrule
Space & $8,\,16,\,32,\,64$ & $1.5625\cdot10^{-4}$
      & $N=128$, $\tau=7.8125\cdot10^{-5}$ \\
Time  & $64$ & $\{2.5,\,1.25,\,0.625,\,0.3125\}\cdot10^{-3}$
      & $N=64$, $\tau=7.8125\cdot10^{-5}$ \\
\bottomrule
\end{tabular}

\caption{Parameters of the convergence study in Section~\ref{sec:exp_convergence}.
Top: model parameters, where phase-dependent quantities are listed per phase $i\in\{-1,1\}$.
Bottom: discretisation parameters of the spatial and temporal refinement studies.
The relaxation coefficient $\beta$ is constant. By \eqref{eq:exp_sigma_xi}, $\gamma$ and
$\alpha$ correspond to $\xi=0.1$ and $\sigma\approx0.094$.}
\label{tab:exp_conv_parameters}
\end{table}

For the spatial refinement, we use the grids $N_j=8\cdot 2^j$, $j=0,\ldots,3$, and the fixed time step $\tau=1.5625\cdot 10^{-4}$.
For each scheme, we compute the reference solution with the same scheme on the grid $N_{\mathrm{ref}}=128$ with time step $\tau/2=7.8125 \cdot 10^{-5}$, which reduces the influence of temporal discretisation error.

For the temporal refinement, we fix $N=64$ and use the time steps $\tau_j=2.5 \cdot 10^{-3} \cdot 2^{-j}$, $j=0,\ldots,3$.
The reference solution is then computed with the same scheme on the same mesh with $\tau_3/4=7.8125\cdot10^{-5}$.

For $z\in\{\phi,\mu,\vv,\pi,\BB\}$, we evaluate
\begin{equation*}
    e(z)=\|z_{h,\tau}(T)-z_{\mathrm{ref}}(T)\|_{L^2(\Omega)},
\end{equation*}
where $z_{\mathrm{ref}}$ denotes the reference solution of the respective scheme and refinement study.
Since the meshes are nested, the errors are computed on the finer of the two meshes.

\begin{figure}[pos=!htbp]
    \centering
    \includegraphics[width=0.49\linewidth]{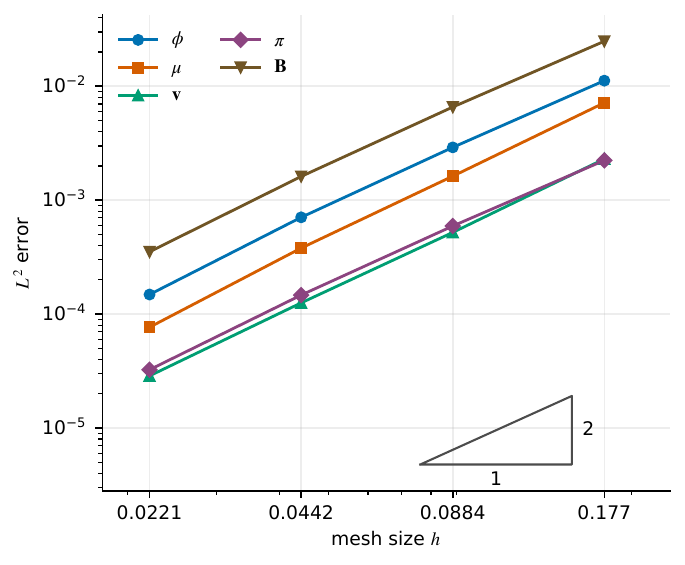}
    \includegraphics[width=0.49\linewidth]{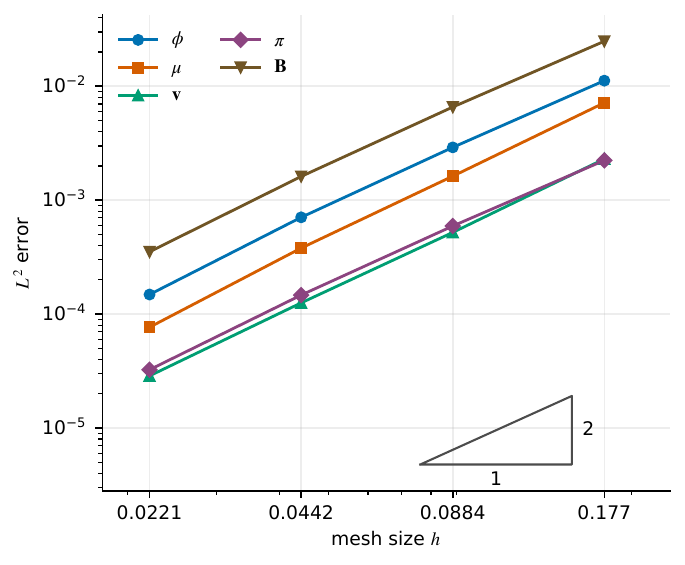}
    \caption{Spatial refinement: $L^2$ errors at $T=0.1$ for Problem~\ref{prob:fully1} (left) and Problem~\ref{prob:fully2} (right) against the respective reference solution ($N_{\mathrm{ref}}=128$, $\tau=7.8125 \cdot 10^{-5}$). The triangles indicate second order.}
    \label{fig:convergence-test-spatial}
\end{figure}

\begin{figure}[pos=!htbp]
    \centering
    \includegraphics[width=0.49\linewidth]{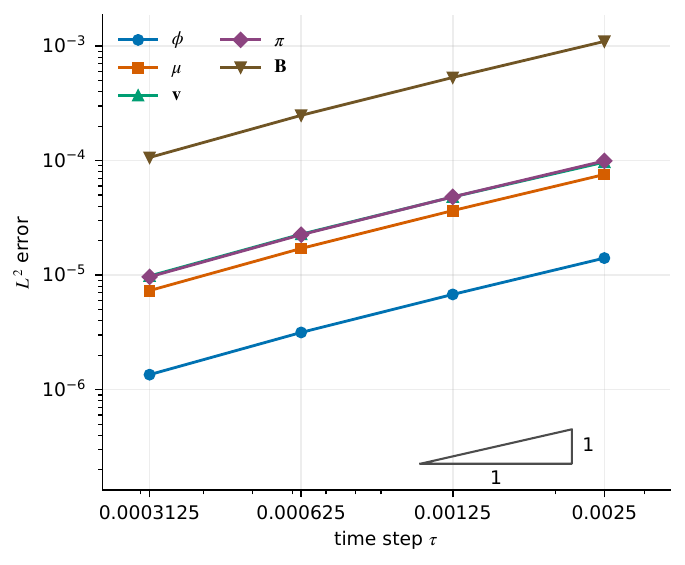}
    \includegraphics[width=0.49\linewidth]{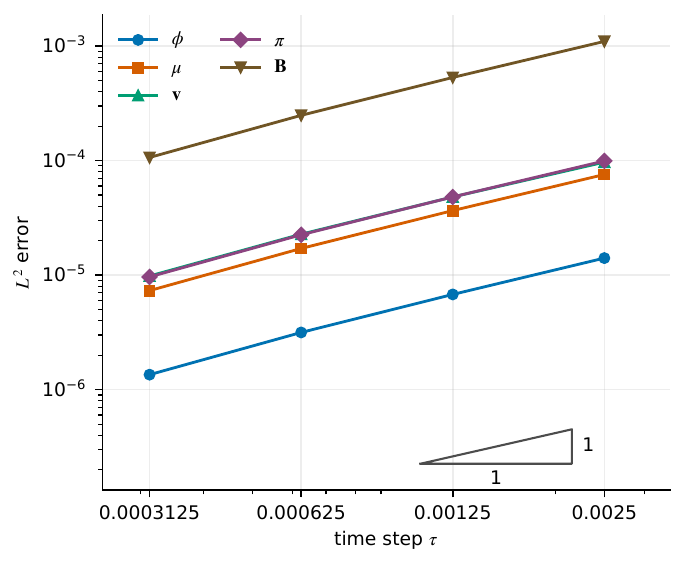}
    \caption{Temporal refinement: $L^2$ errors at $T=0.1$ for Problem~\ref{prob:fully1} (left) and Problem~\ref{prob:fully2} (right) against the respective reference solution ($N=64$, $\tau=7.8125\cdot10^{-5}$). The triangles indicate first order.}
    \label{fig:convergence-test-temporal}
\end{figure}

Figure~\ref{fig:convergence-test-spatial} shows the spatial errors.
For both schemes, all variables, including the pressure, converge with approximately second order in $L^2$.
For $\phi$, $\mu$, $\BB$ and the velocity, this is the optimal order of the respective finite element spaces.
For the $\mathbb P_1$ pressure, it exceeds the order guaranteed by standard estimates, as is frequently observed on uniform meshes.
The discrete transport operator $\mathbf c_{\mathrm{cr}}$ in Problem~\ref{prob:fully2} does not reduce the observed order, although its consistency error is only of first order by \eqref{eq:diskrete_kettenregel_error}. 
Figure~\ref{fig:convergence-test-temporal} shows the temporal errors.
They decay at first order for all variables, consistent with the first-order time discretisation in Section~\ref{sec:time}.
In both studies, the error curves of the two schemes nearly coincide; at these resolutions, the differences between the two discretisations of the elastic terms are small compared with the discretisation errors.
In all runs, the phase mass is conserved up to round-off, the conformation tensor remains positive definite, and $S_E^{n+1,i}\le0$ holds within the solver tolerance.

\subsection{Relaxation of an elliptic droplet}
\label{sec:exp_drop}
We consider a slightly elliptic droplet that relaxes towards a circle under surface tension.
Droplet retraction is an established test for diffuse-interface models of viscoelastic two-phase flow; see, e.g., \cite{yue_feng_liu_shen_2005, YueZhouFengOlliviergoochHu2006}. The droplet is either Newtonian or viscoelastic, while the surrounding fluid is (nearly) Newtonian in all cases.
This setting lets us test schemes for material parameters that vary by several orders of magnitude across the interface, check the Newtonian limit of vanishing relaxation time, and observe a viscoelastic effect absent for Newtonian fluids: an elastic droplet remembers its initial shape.
We use Problem~\ref{prob:fully1} with the Taylor--Hood pair. We use Problem~\ref{prob:fully2} for comparison at the end of this section.

\medskip
We use the Oldroyd-B energy $\widetilde W(\BB)=\frac12\tr{\BB-\ln\BB-\mathbf I}$ from Section~\ref{sec:elastic-energies} and $W(\phi,\BB)=\kappa(\phi)\widetilde W(\BB)$.
Then the elastic stress is $2\,\partial_\BB W(\phi,\BB)\BB=\kappa(\phi)(\BB-\mathbf I)$, and the relaxation term in \eqref{eq:AGGvisco} becomes $\frac12\beta(\phi)\kappa(\phi)(\BB-\mathbf I)$.
In a pure phase and without stress diffusion, we therefore recover the Oldroyd-B model with shear modulus $G$, relaxation time $\lambda$ and polymer viscosity $\eta_p=G\lambda$ by choosing
\begin{equation}\label{eq:exp_drop_identification}
    \kappa=G=\frac{\eta_p}{\lambda},
    \qquad
    \beta=\frac{2}{\kappa\lambda}=\frac{2}{\eta_p}.
\end{equation}
The solvent contributes the viscous stress $\nu\mathbb D\vv$, so that $\nu/2$ is the usual dynamic viscosity of the solvent.
Since Assumption~\ref{Assumptions} requires $\kappa,\beta>0$, a Newtonian phase is modelled by a small polymer viscosity and a short relaxation time, namely $\eta_p=10^{-4}$ and $\lambda=10^{-3}$, i.e.\ $\kappa=0.1$ and $\beta=2\cdot10^4$.
Because $\kappa$ and $\beta$ differ by orders of magnitude between the two phases, we interpolate their logarithms,
\begin{equation}\label{eq:exp_drop_interp}
    \log\kappa(s)=\bigl(1-\theta(s)\bigr)\log\kappa_{-1}+\theta(s)\log\kappa_{1},
    \qquad
    \theta(s)=3t^2-2t^3,
    \quad
    t=\min\bigl\{\max\{\tfrac{s+1}{2},0\},1\bigr\},
\end{equation}
and analogously for $\beta$.
This keeps both coefficients positive where $\phi_h$ leaves $[-1,1]$.
Moreover, $\kappa'(\pm1)=0$, so that the elastic contribution $\kappa'(\phi)\widetilde W(\BB)$ to the chemical potential acts only in the diffuse interface.
The function $\kappa$ is only $C^{1,1}$, which suffices for the discrete energy law since $\kappa'$ enters only through the time average in Lemma~\ref{lem:exacttime}.

\medskip
The droplet ($\phi=1$) is centred in the periodic unit square.
Its initial interface is an ellipse with semi-axes $a=0.275$ and $b=0.225$, with equivalent radius $R=\sqrt{ab}\approx0.249$.
We set
\begin{equation*}
    \phi_0=\tanh\Bigl(\frac{d}{\sqrt2\,\xi}\Bigr),
    \quad
    d=R\Bigl(1-\sqrt{\tfrac{(x-1/2)^2}{a^2}+\tfrac{(y-1/2)^2}{b^2}}\Bigr),
    \qquad
    \vv_0=\mathbf 0,
    \qquad
    \BB_0=\mathbf I.
\end{equation*}
In particular, the elliptic initial shape is stress-free.
We measure the deformation of the droplet by
\begin{equation*}
    D=\frac{\sqrt{Q_{11}}-\sqrt{Q_{22}}}{\sqrt{Q_{11}}+\sqrt{Q_{22}}},
    \qquad
    \mathbf Q=\int_\Omega c_h\,(\mathbf x-\bar{\mathbf x})\otimes(\mathbf x-\bar{\mathbf x})\,\mathrm dx,
\end{equation*}
where $c_h=\min\{\max\{(1+\phi_h)/2,0\},1\}$ is an indicator of the droplet and $\bar{\mathbf x}$ is its centroid.
For an ellipse aligned with the coordinate axes, $D=(a-b)/(a+b)$, so $D=0.1$ initially, and $D<0$ if the droplet is elongated vertically.

We use $\sigma=1$ and $\xi=0.025$, i.e.\ $\gamma\approx0.0265$ and $\alpha\approx42.4$ by \eqref{eq:exp_sigma_xi}, together with $m=5\cdot10^{-4}$, $\rho_{\pm1}=1$, $\nu_{\pm1}=0.1$ and $\varepsilon=10^{-5}$.
The surrounding fluid ($\phi=-1$) is Newtonian in the above sense.
For the droplet, we compare a Newtonian droplet with three viscoelastic droplets; see Table~\ref{tab:exp_drop_cases}, and refer to them by their relaxation time $\lambda_1$.
The droplets with $\lambda_1=0.01$ and $\lambda_1=0.1$ have the same polymer viscosity, while the droplets with $\lambda_1=0.1$ and $\lambda_1=10$ have the same shear modulus.
All computations use $N=64$, $\tau=10^{-3}$ and $T=1$.
Repeating the Newtonian case with the MINI pair changes $D$ by at most $1.5\cdot10^{-4}$.

\begin{table}[pos=!htbp]
\centering
\begin{tabular}{@{}lcccc@{}}
\toprule
Droplet & $\eta_{p,1}$ & $\lambda_1$ & $\kappa_1$ & $\beta_1$ \\
\midrule
Newtonian            & $10^{-4}$ & $10^{-3}$ & $0.1$ & $2\cdot10^{4}$ \\
viscoelastic, $\lambda_1=0.01$ & $0.1$ & $0.01$ & $10$ & $20$ \\
viscoelastic, $\lambda_1=0.1$  & $0.1$ & $0.1$  & $1$  & $20$ \\
viscoelastic, $\lambda_1=10$   & $10$  & $10$   & $1$  & $0.2$ \\
\bottomrule
\end{tabular}
\caption{Elastic parameters of the droplet in Section~\ref{sec:exp_drop}, related by \eqref{eq:exp_drop_identification}. The surrounding fluid has $\eta_{p,-1}=10^{-4}$ and $\lambda_{-1}=10^{-3}$, i.e.\ $\kappa_{-1}=0.1$ and $\beta_{-1}=2\cdot10^4$, in all cases.}
\label{tab:exp_drop_cases}
\end{table}

\begin{figure}[pos=!htbp]
  \centering
  \includegraphics[width=0.7\linewidth]{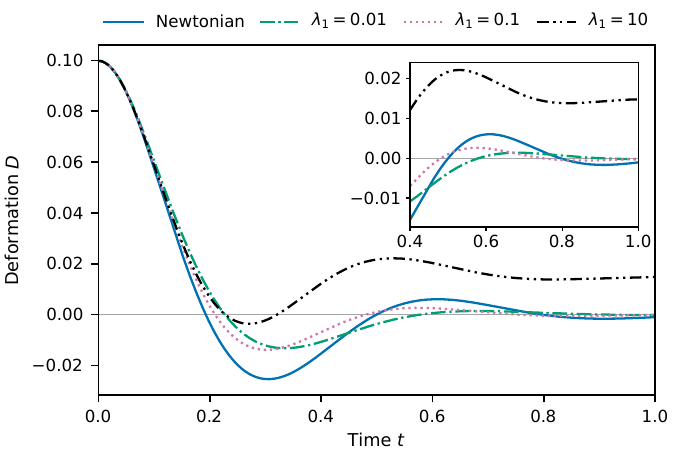}
  \caption{Deformation $D$ of the Newtonian droplet and of the viscoelastic droplets with relaxation times $\lambda_1\in\{0.01,0.1,10\}$ (Table~\ref{tab:exp_drop_cases}). The inset enlarges $t\in[0.4,1]$.}
  \label{fig:drop-deformation}
\end{figure}

\begin{figure}[pos=!htbp]
  \centering
  \includegraphics[width=\linewidth]{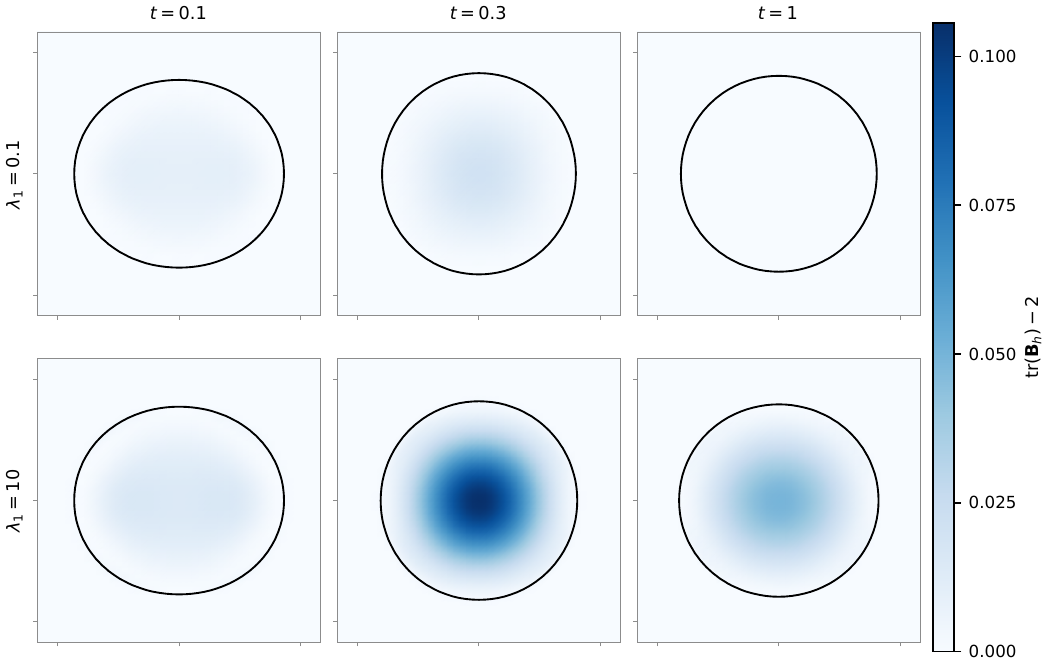}
  \caption{Elastic stretching $\tr{\BB_h}-2$ for the viscoelastic droplets with $\lambda_1=0.1$ (top) and $\lambda_1=10$ (bottom) at $t\in\{0.1,0.3,1\}$, shown on $[0.15,0.85]^2$ with the interface $\phi_h=0$ (black line). Both rows use the same colour scale.}
  \label{fig:drop-fields}
\end{figure}

\medskip
Figure~\ref{fig:drop-deformation} shows the deformation over time.
The Newtonian droplet overshoots to $D\approx-0.025$ at $t\approx0.31$ and then oscillates with decreasing amplitude.
The polymer increases the droplet's effective viscosity, and the droplets with $\lambda_1=0.01$ and $\lambda_1=0.1$ are damped more strongly, with minimal deformations of about $-0.014$.
The droplet with $\lambda_1=10$ behaves differently.
Its relaxation time exceeds the simulated time interval, so that the polymer acts almost like an elastic solid whose stress-free configuration is the initial ellipse.
During the retraction, elastic stresses build up inside the droplet and counteract the surface tension (Figure~\ref{fig:drop-fields}).
As a result, the droplet hardly overshoots and remains elongated with $D\approx0.015$ at $t=1$, whereas the Newtonian droplet has relaxed to $|D|\le10^{-3}$.
For $\lambda_1=0.1$, in contrast, the stresses relax within a fraction of the oscillation period and have almost disappeared at $t=1$.

\begin{figure}[pos=!htbp]
  \centering
  \includegraphics[width=\linewidth]{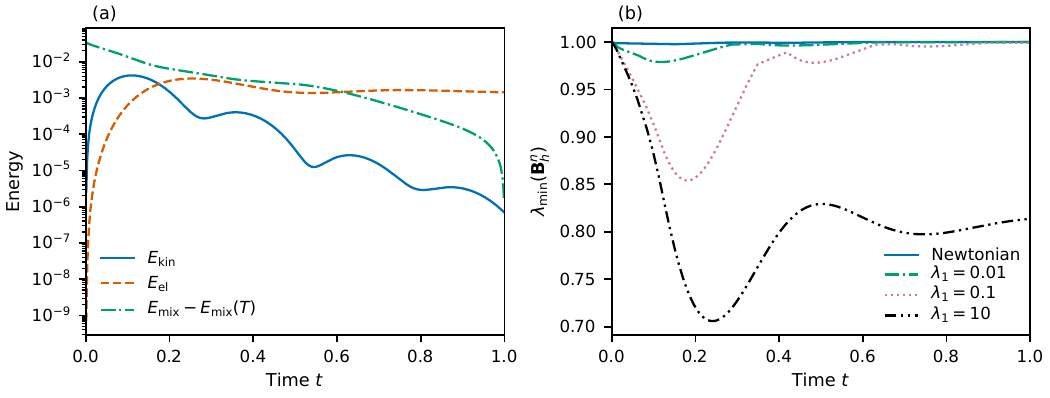}
  \caption{(a) Kinetic, elastic and mixing energy for the viscoelastic droplet with $\lambda_1=10$. (b) Smallest nodal eigenvalue $\lambda_{\min}(\BB_h^n)$ for all four droplets.}
  \label{fig:drop-energy}
\end{figure}

\medskip
In all cases, the phase mass is conserved up to round-off (absolute drift below $1.5\cdot10^{-15}$), the total energy decreases monotonically, and $S_E^{n+1,1}\le0$ holds in every time step within the solver tolerance.
The conformation tensor remains positive definite; its smallest nodal eigenvalue is about $0.85$ for $\lambda_1=0.1$ and $0.71$ for $\lambda_1=10$ (Figure~\ref{fig:drop-energy}b).
For $\lambda_1=10$, the elastic energy first grows during the retraction and about $1.4\cdot10^{-3}$ is still stored at $t=1$ (Figure~\ref{fig:drop-energy}a). Note that this energy is released only on the time scale $\lambda_1$.

\medskip
For $\lambda\to0$ at fixed $\eta_p$, the Oldroyd-B stress $\kappa(\BB-\mathbf I)$ approaches the Newtonian stress $2\eta_p\mathbb D\vv$ with an error of order $\lambda$.
To check this, we repeat the case $\lambda_1=0.01$ with $\eta_{p,1}=0.1$ and $\lambda_1\in\{0.04,0.02,0.01,0.005\}$. The maximal differences $\max_t|D(\lambda_1)-D(\lambda_1/2)|$ are $1.55\cdot10^{-3}$, $8.5\cdot10^{-4}$ and $4.3\cdot10^{-4}$, i.e.\ they decrease with the observed orders $0.87$ and $0.97$, in agreement with the expected first-order convergence.

\medskip
Since the Oldroyd-B energy is separable, we also computed all four cases with Problem~\ref{prob:fully2}, using the same parameters, initial data and solver settings.
The deformations of the two schemes differ by at most $5.7\cdot10^{-5}$ (for $\lambda_1=10$ at $t\approx0.75$).
For comparison, halving the time step changes the droplet deformation with $\lambda_1=0.1$ by up to $1.1\cdot10^{-3}$.
The second scheme also conserves the phase mass, keeps $\BB_h$ positive definite with the same smallest eigenvalue and satisfies the discrete energy inequality at every time step.
Thus, the modified transport term $\mathbf c_{\mathrm{cr}}$ of Problem~\ref{prob:fully2} has no visible effect.

\subsection{Coalescence of two touching droplets} \label{sec:exp_kissing}

As a second physical test, we consider two touching droplets that coalesce under surface tension and then relax towards a single circular droplet.
This \emph{kissing drops} configuration is a common test for energy-stable discretisations of Cahn--Hilliard--Navier--Stokes models; see, e.g., \cite{Guo2014}.
Here, we use it with a viscoelastic phase. For related diffuse-interface simulations of drop coalescence and retraction in viscoelastic fluids, we refer to \cite{yue_feng_liu_shen_2005}.
Compared with Section~\ref{sec:exp_drop}, this test involves a topology change and a large initial deformation of the merged droplet.
We use Problem~\ref{prob:fully2} with the Taylor--Hood pair. We use Problem~\ref{prob:fully1} for comparison at the end of this section.
The elastic parameters are chosen as in Section~\ref{sec:exp_drop}, see \eqref{eq:exp_drop_identification} and~\eqref{eq:exp_drop_interp}.

Two droplets ($\phi=1$) of radius $R=0.15$ are centred at $(0.35,0.5)$ and $(0.65,0.5)$ in the periodic unit square, so that they touch at $(0.5,0.5)$.
We set $\phi_0=\tanh(d/(\sqrt2\,\xi))$, where $d$ is the signed distance to the union of the two discs, positive inside the discs, together with $\vv_0=\mathbf 0$ and $\BB_0=\mathbf I$. In particular, the initial configuration is stress-free.
We use $\sigma=1$, $\xi=0.016$, $m=2.5\cdot10^{-4}$, $\rho_{\pm1}=1$, $\varepsilon=10^{-5}$, $N=100$, $\tau=5\cdot10^{-4}$ and $T=1$.
Both phases have the same dynamic viscosity $\nu/2+\eta_p=0.05$.
The Newtonian phase is modelled as in Section~\ref{sec:exp_drop} ($\eta_p=10^{-4}$, $\lambda=10^{-3}$, $\nu=0.0998$).
In the viscoelastic phase, half of the viscosity is due to the polymer, $\eta_p=0.025$ and $\nu=0.05$, i.e.\ $\beta=80$.
We denote by O/N the cases with viscoelastic Oldroyd-B droplets in a Newtonian matrix, by N/O the reverse configuration, and by N/N the Newtonian reference.
For O/N, we vary the droplet relaxation time, $\lambda_1\in\{0.03,0.1,0.5,5\}$, with $\kappa_1=\eta_p/\lambda_1$. For N/O, we use $\lambda_{-1}=0.1$.
To assess the influence of the diffuse interface, we repeat N/N with $m\in\{10^{-4},5\cdot10^{-4}\}$ and with $\xi=0.02$.

The bridge between the droplets forms within the first few time steps, mainly because the diffuse-interface profiles of the two droplets overlap.
We therefore focus on the subsequent shape oscillation of the merged droplet, which we measure by the deformation $D$ from Section~\ref{sec:exp_drop}. Initially, we observe $D=0.367$.

\begin{figure}[pos=!htbp]
\centering
\includegraphics[width=\linewidth]{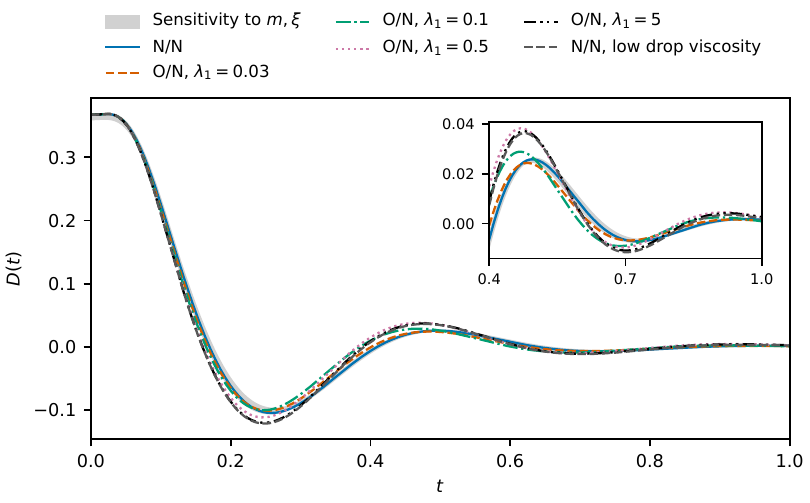}
\caption{Deformation $D$ of the merged droplet for the Newtonian reference and viscoelastic droplets with $\lambda_1 \in \{0.03, 0.1, 0.5, 5\}$. The grey dashed line (``N/N, low drop viscosity'') shows a Newtonian droplet with viscosity equal to the solvent viscosity, $\nu_1/2=0.025$, of the viscoelastic droplets, which is the high-frequency limit of their dynamic viscosity. The grey band shows the range of the Newtonian runs with varied $m$ and $\xi$. The inset enlarges $t\in[0.4,1]$.}
\label{fig:kissing-deformation}
\end{figure}

\begin{figure}[pos=!htbp]
\centering
\includegraphics[width=\linewidth]{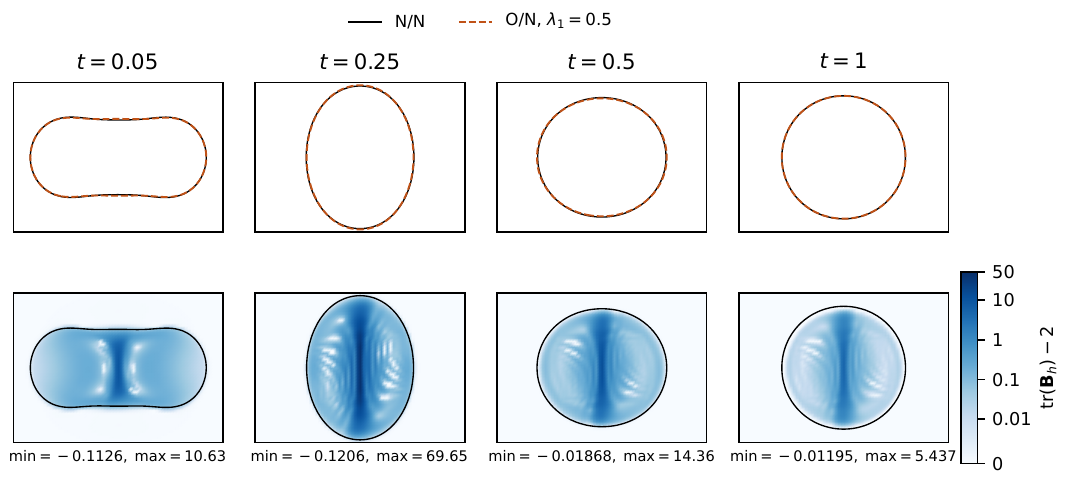}
\caption{Top: zero level set $\{\phi_h=0\}$ for N/N (solid) and O/N with $\lambda_1=0.5$ (dashed) at $t\in\{0.05,0.25,0.5,1\}$. The two contours are almost indistinguishable. Bottom: $\tr\BB_h-2$ for O/N with $\lambda_1=0.5$ at the same times, with the zero level set $\{\phi_h=0\}$ in black.
}
\label{fig:kissing-snapshots}
\end{figure}

Figure~\ref{fig:kissing-deformation} shows that the merged droplet first contracts horizontally, overshoots to $D\approx-0.10$ at $t\approx0.25$, and then undergoes damped oscillations. Figure~\ref{fig:kissing-snapshots} shows some snapshots.
Table~\ref{tab:kissing} lists the period and the amplitudes of the first three extrema relative to N/N.
The variations of $m$ and $\xi$ change the period by at most $1.5\,\%$ and the amplitudes by at most $9\,\%$.
For $\lambda_1=0.03$, the deviations from N/N are of the same order (period $-2.6\,\%$, amplitudes $-3$ to $-6\,\%$).
For larger relaxation times, the droplet oscillates faster and is less damped. Here, the period decreases by $3$--$6\,\%$, and the second and third extrema are larger by $12$--$48\,\%$ and $26$--$51\,\%$, respectively.
The same trend, with the period reduced by $9\,\%$, occurs if the matrix, instead of the droplet, is viscoelastic (N/O, $\lambda_{-1}=0.1$).

\begin{table}[pos=!htbp]
\centering
\begin{tabular}{@{}lrrrr@{}}
\toprule
Case & Period & $\Delta A_1$ (\%) & $\Delta A_2$ (\%) & $\Delta A_3$ (\%) \\
\midrule
N/N & 0.468 & -- & -- & -- \\
O/N, $\lambda_1=0.03$ & 0.456 & $-3.4$ & $-5.7$ & $-5.2$ \\
O/N, $\lambda_1=0.1$ & 0.441 & $-4.2$ & $+11.9$ & $+26.0$ \\
O/N, $\lambda_1=0.5$ & 0.450 & $+6.7$ & $+48.4$ & $+34.4$ \\
O/N, $\lambda_1=5$ & 0.454 & $+14.8$ & $+43.8$ & $+51.2$ \\
N/O, $\lambda_{-1}=0.1$ & 0.426 & $+1.3$ & $+15.8$ & $+34.9$ \\
N/N, droplet viscosity $0.025$ & 0.454 & $+16.1$ & $+40.9$ & $+60.5$ \\
\addlinespace
N/N, variation of $m$ and $\xi$ & $\pm0.007$ & $\pm6.4$ & $\pm3.6$ & $\pm8.7$ \\
\bottomrule
\end{tabular}
\caption{Period of the shape oscillation and relative change of the amplitudes $A_1$, $A_2$, $A_3$ of the first three extrema of $D$ with respect to N/N. The last row gives the largest deviation from N/N among the runs with $m\in\{10^{-4},5\cdot10^{-4}\}$ and $\xi=0.02$.}
\label{tab:kissing}
\end{table}

Qualitatively, this follows from the linear response of the Maxwell part of the Oldroyd-B model at the Newtonian oscillation frequency $\omega=2\pi/0.468\approx13.4$, i.e.\ $\lambda_1\omega\approx0.4$, $1.3$, $6.7$ and $67$.
The polymer viscosity $\eta_p/(1+\lambda_1^2\omega^2)$ decreases with $\lambda_1$, which reduces the damping, while the storage modulus $\eta_p\lambda_1\omega^2/(1+\lambda_1^2\omega^2)$ is largest for $\lambda_1\omega\approx1$, consistent with the shortest period for $\lambda_1=0.1$. For $\lambda_1\omega\gg1$, both vanish, and the droplet approaches a Newtonian droplet with the solvent viscosity $\nu/2=0.025$.
To test this interpretation, we repeat N/N with the droplet viscosity reduced to $\nu_1/2=0.025$.
The deformation then differs from that of O/N with $\lambda_1=5$ by at most $1.9\cdot10^{-3}$, i.e., about $0.5\,\%$ of the initial value, and the periods agree to within $5\cdot10^{-4}$.
For $\lambda_1=0.5$, the deviation from this Newtonian reference reaches $1.2\cdot10^{-2}$, since the modulus $\kappa_1=\eta_p/\lambda_1=0.05$ is still ten times larger than for $\lambda_1=5$ and the droplet retains a noticeable elastic response.

In the cases above, the elastic modulus is small compared with the capillary pressure, e.g.\ $\kappa_1R/\sigma\approx0.04$ for $\lambda_1=0.1$, and the interfaces hardly differ at fixed times.
To obtain a visible elastic effect, we consider an additional O/N case with $\eta_p=0.25$, $\nu_1=0.05$ and $\lambda_1=0.1$ in the droplet, i.e.\ $\kappa_1=2.5$, $\beta_1=8$ and $\kappa_1R/\sigma=0.375$. The matrix is unchanged.
We compare it with a Newtonian droplet of the same total viscosity $0.275$ and with a viscoelastic droplet with $\lambda_1=0.01$. The latter has the same functions $\nu(\phi)$ and $\beta(\phi)$, so that the two viscoelastic cases differ only in the relaxation time.

\begin{figure}[pos=!htbp]
  \centering
  \includegraphics[width=0.9\linewidth]{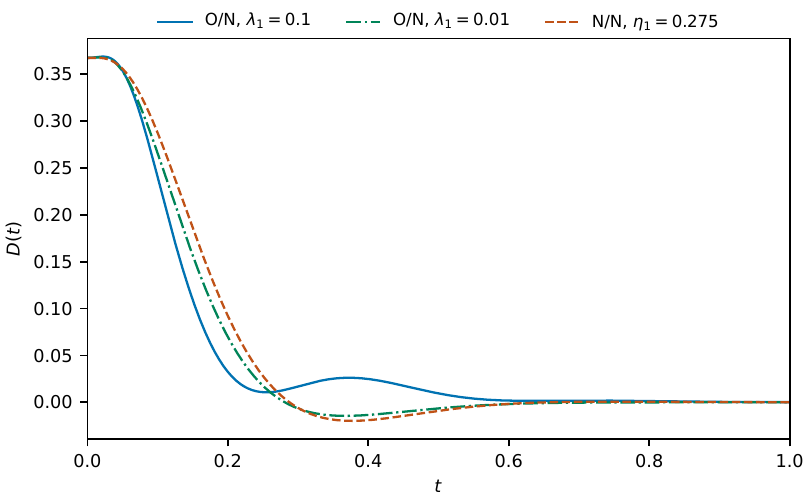}
  \caption{Deformation $D$ for viscoelastic droplets with $\eta_p=0.25$ and $\lambda_1\in\{0.1,0.01\}$ and for a Newtonian droplet with the same total viscosity $0.275$.}
  \label{fig:kissing-strong-deformation}
\end{figure}

\begin{figure}[pos=!htbp]
  \centering
  \includegraphics[width=\linewidth]{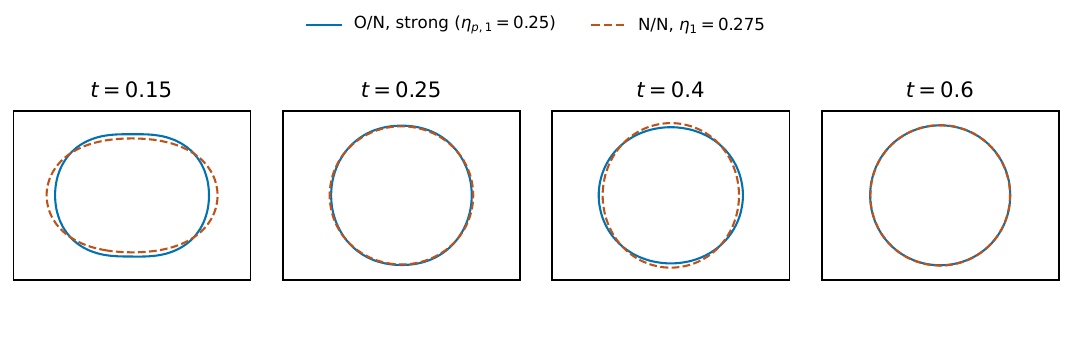}
  \caption{Zero level set $\{\phi_h=0\}$ for the strongly elastic droplet ($\eta_p=0.25$, $\lambda_1=0.1$, solid) and the Newtonian droplet with the same total viscosity (dashed) at $t\in\{0.15,0.25,0.4,0.6\}$.}
  \label{fig:kissing-strong-contours}
\end{figure}

Figures~\ref{fig:kissing-strong-deformation} and~\ref{fig:kissing-strong-contours} show the results.
For $\lambda_1=0.1$, the retraction stops before the droplet becomes circular. The deformation has a local minimum of $0.011$ at $t\approx0.26$ and increases again to $0.026$ at $t\approx0.37$, i.e.\ the droplet partially recoils towards its initial elongated shape.
This is an elastic effect: for $\lambda_1=0.01$, the droplet overshoots to $D\approx-0.015$ at $t\approx0.37$, similarly to the Newtonian droplet with $D\approx-0.020$ at $t\approx0.38$.
Hence, at $t=0.4$, the droplet with $\lambda_1=0.1$ and the Newtonian droplet are elongated in different directions.
Moreover, the droplet with $\lambda_1=0.1$ initially retracts faster than the Newtonian one, and the deformations differ by up to $0.077$ at $t\approx0.15$.
This difference is only partly due to the elasticity. The difference between the two relaxation times is at most $0.048$, while the case $\lambda_1=0.01$ still differs from the Newtonian droplet by up to $0.029$. This is presumably due to the logarithmic interpolation~\eqref{eq:exp_drop_interp}, which yields a lower viscosity in the diffuse interface.

\begin{figure}[pos=!htbp]
  \centering
  \includegraphics[width=\linewidth]{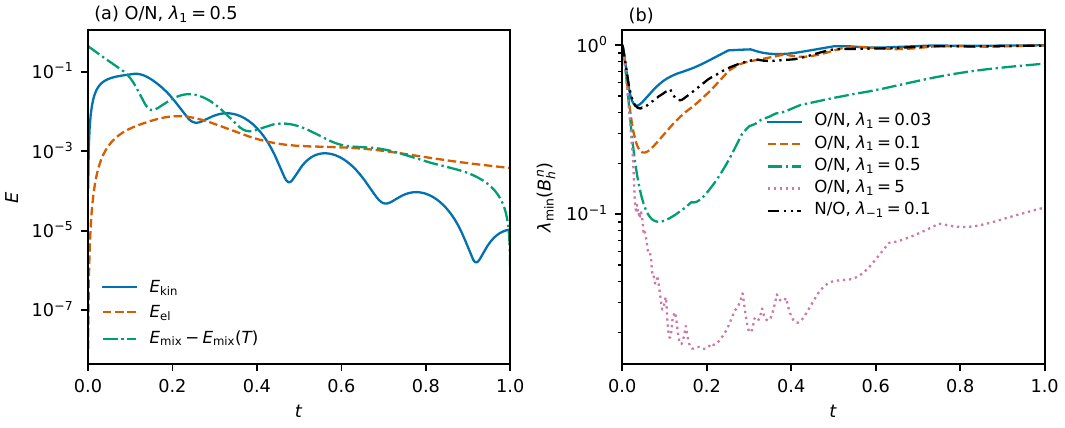}
  \caption{(a) Kinetic, elastic and mixing energy for O/N with $\lambda_1=0.5$. (b) Smallest nodal eigenvalue $\lambda_{\min}(\BB_h^n)$ for the viscoelastic cases.}
  \label{fig:kissing-preservation}
\end{figure}

The elastic stresses concentrate in a thin region along the vertical centre line of the former neck (Figure~\ref{fig:kissing-snapshots}), where the flow compresses the conformation tensor in the horizontal direction.
There, the smallest nodal eigenvalue of $\BB_h$ decreases to $0.23$, $0.09$ and $0.016$ for $\lambda_1=0.1$, $0.5$ and $5$, respectively (Figure~\ref{fig:kissing-preservation}b), but $\BB_h$ remains positive definite in all runs.
The elastic energy stays below $1\,\%$ of the mixing energy.
In all runs with Problem~\ref{prob:fully2}, the phase mass is conserved up to machine precision (absolute drift below $5\cdot10^{-15}$), and $S_E^{n+1,2}\le0$ holds in every time step within the solver tolerance.

For $\lambda_1=0.1$, we repeated the computation with Problem~\ref{prob:fully1}. The deformations of the two schemes differ by at most $1.2\cdot10^{-4}$, the total energies by at most $2\cdot10^{-5}$ relative to $E(0)$, and the periods agree. For Problem~\ref{prob:fully1}, the discrete energy inequality holds at every time step as well.
For $\lambda_1=0.5$, they agree to within $10^{-5}$ up to $t\approx0.09$, but Problem~\ref{prob:fully1} compresses $\BB_h$ more strongly near the centre of the neck (smallest eigenvalue $0.04$ instead of $0.09$), and its Picard iteration fails shortly afterwards. In contrast, Problem~\ref{prob:fully2} completes this case, even when restarted from the state of Problem~\ref{prob:fully1}.
This suggests that Problem~\ref{prob:fully2} may be more robust when $\BB_h$ is strongly compressed, although the compressed region is only a few mesh cells wide so that the difference may partly reflect the limited resolution.

\subsection{Phase separation with a viscoelastic phase} 
\label{sec:exp_separation}

As a final application, we simulate the phase separation of a symmetric mixture in which one of the two phases is viscoelastic.
Unlike in Sections~\ref{sec:exp_drop} and~\ref{sec:exp_kissing}, the interfaces are not prescribed; they form spontaneously from a nearly homogeneous state, and the topology changes repeatedly.
We are interested in how the elastic stresses arise during this process and how they affect the shape of the domains.

We use Problem~\ref{prob:fully2} with the Taylor--Hood pair on the periodic unit square, with $N=100$, $\tau=5\cdot10^{-4}$, $\sigma=1$, $\xi=0.016$, $m=3\cdot10^{-4}$, $\rho_{\pm1}=1$, $\varepsilon=10^{-5}$, and final time $T=1.2$. 
The initial data are $\phi_0=0.05\,\zeta$, where the nodal values of $\zeta$ are independent and uniformly distributed in $[-1,1]$, together with $\vv_0=\mathbf 0$ and $\BB_0=\mathbf I$. In particular, the mixture is initially stress-free.
The elastic parameters are chosen as in Section~\ref{sec:exp_drop}, see \eqref{eq:exp_drop_identification} and~\eqref{eq:exp_drop_interp}.
The phase $\phi=1$ is Newtonian with dynamic viscosity $0.05$ ($\nu_1=0.0998$, $\eta_p=10^{-4}$, $\lambda=10^{-3}$).
For the phase $\phi=-1$, we compare four cases, which start from the same $\phi_0$:
\begin{itemize}
    \item two viscoelastic phases with $\lambda_{-1}=0.3$ and $\lambda_{-1}=0.03$, where $\nu_{-1}=0.05$ and $\eta_p=0.25$, i.e.\ $\beta_{-1}=8$, $\kappa_{-1}\approx0.83$ and $8.3$, respectively, and total viscosity $\nu_{-1}/2+\eta_p=0.275$;
    \item two Newtonian phases with the total viscosity $0.275$ and with the solvent viscosity $\nu_{-1}/2=0.025$ of the viscoelastic phases.
\end{itemize}
The two viscoelastic cases have the same functions $\nu(\phi)$ and $\beta(\phi)$ and differ only in the relaxation time. Their comparison therefore shows the influence of the elasticity.

\begin{figure}[pos=!htbp]
  \centering
  \includegraphics[width=\linewidth]{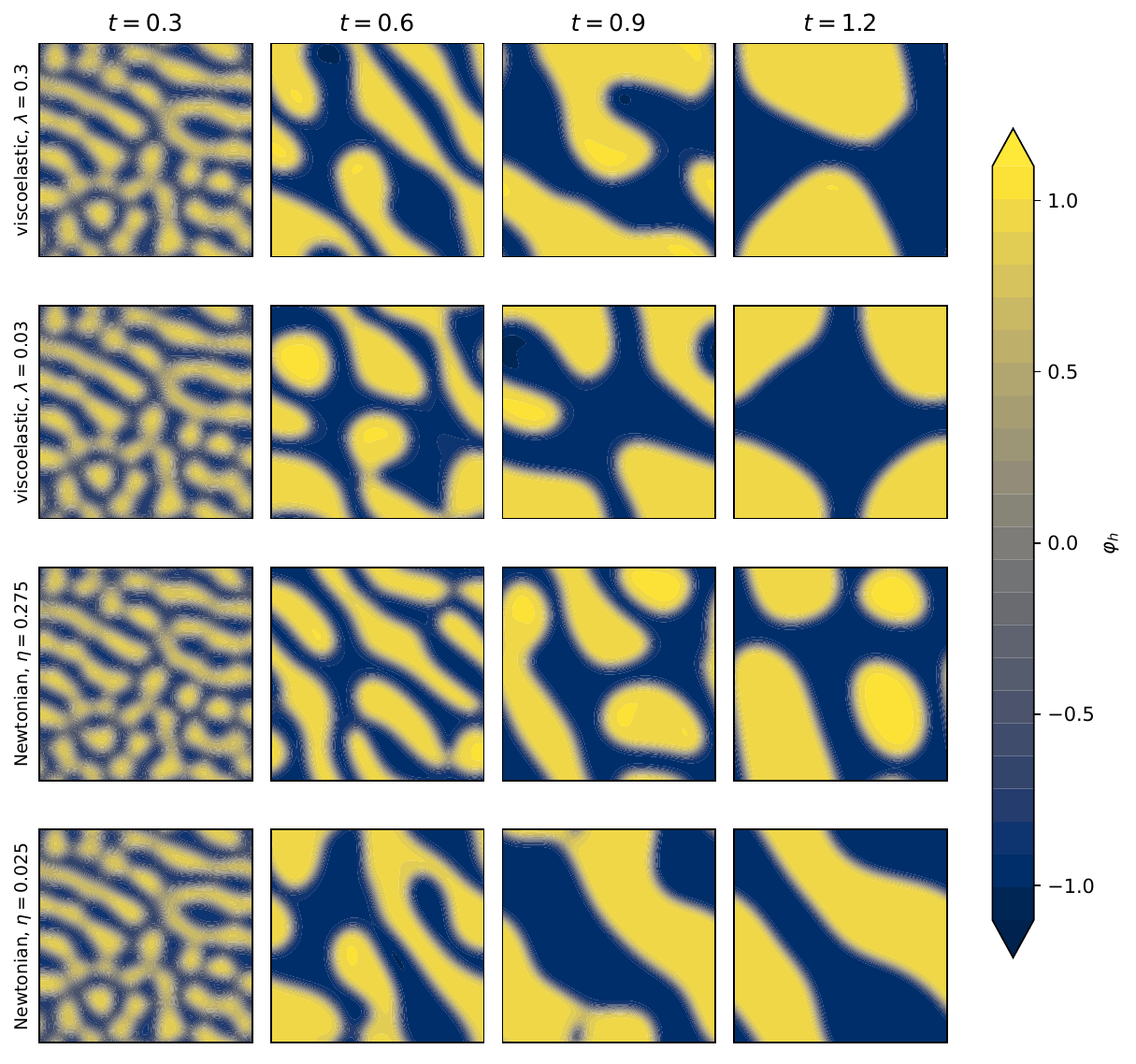}
  \caption{Phase field $\phi_h$ at $t\in\{0.3,0.6,0.9,1.2\}$ for different materials in the phase $\phi=-1$ (blue). From top to bottom: viscoelastic with $\lambda_{-1}=0.3$ and $\lambda_{-1}=0.03$, Newtonian with viscosity $0.275$ and $0.025$. All cases start from the same initial data.}
  \label{fig:ps-snapshots}
\end{figure}

Figure~\ref{fig:ps-snapshots} shows the evolution of the phase field.
The mixture first separates into thin, interconnected domains. This stage is dominated by diffusion, and at $t=0.3$ all cases still have nearly the same morphology.
Afterwards, surface tension drives a flow that retracts and merges the domains, and the cases evolve differently.
For the Newtonian phase with viscosity $0.275$, the other phase breaks up early into separate, rounded domains. For the viscosity $0.025$, the coarsening is faster, and both phases remain connected and form a wide band.

Both viscoelastic cases coarsen faster than the Newtonian case with the same total viscosity.
A likely reason is the viscosity in the diffuse interface. Due to the interpolation function~\eqref{eq:exp_drop_interp}, the total viscosity at $\phi=0$ is about $0.04$ in the viscoelastic cases, compared with $0.16$ in the Newtonian case.
Moreover, the elasticity mainly affects the shape of the domains.
At $t=1.2$, the phase $\phi=1$ forms a single domain (up to periodicity) in both viscoelastic cases. For $\lambda_{-1}=0.3$, it has nearly straight edges and pronounced corners, whereas it is more rounded for $\lambda_{-1}=0.03$.

\begin{figure}[pos=!htbp]
  \centering
  \includegraphics[width=0.85\linewidth]{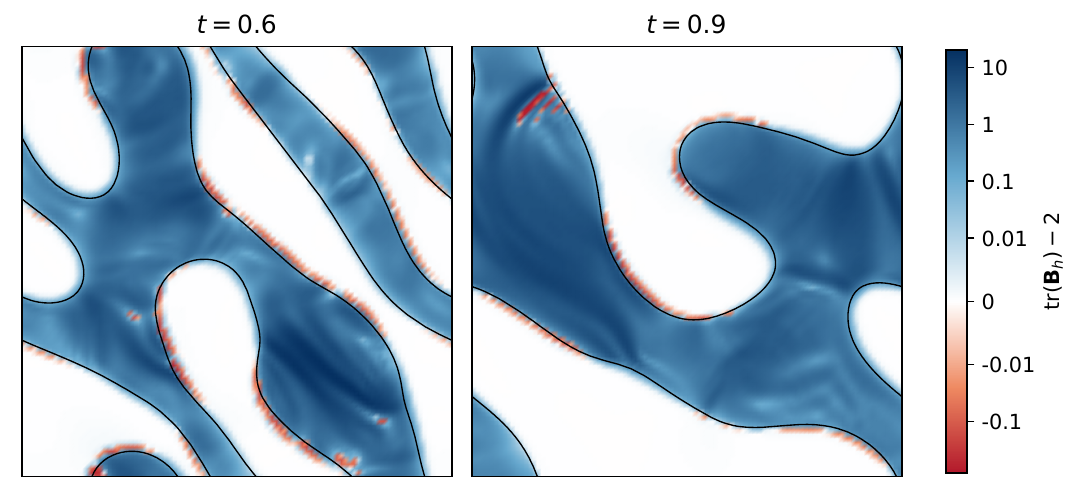}
  \caption{$\tr{\BB_h}-2$ for $\lambda_{-1}=0.3$ at $t=0.6$ and $t=0.9$ on a symmetric logarithmic colour scale, which is linear in $[-0.01,0.01]$. The black lines show the interface $\{\phi_h=0\}$.}
  \label{fig:ps-trace}
\end{figure}

\begin{figure}[pos=!htbp]
  \centering
  \includegraphics[width=\linewidth]{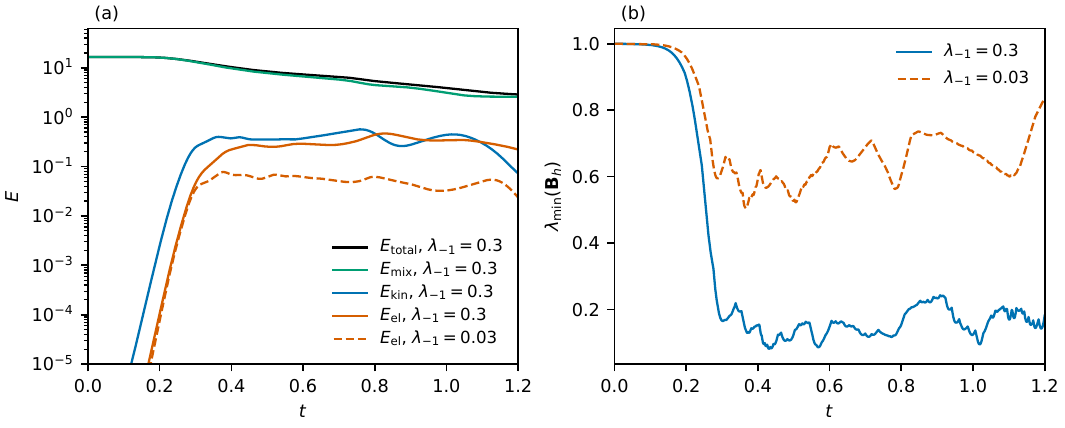}
  \caption{(a) Total, mixing, kinetic and elastic energy for $\lambda_{-1}=0.3$, and elastic energy for $\lambda_{-1}=0.03$ (dashed). (b) Smallest nodal eigenvalue $\lambda_{\min}(\BB_h^n)$ for both viscoelastic cases.}
  \label{fig:ps-preservation}
\end{figure}

Figure~\ref{fig:ps-trace} shows where the elastic stresses arise for $\lambda_{-1}=0.3$.
Since $\tr{\BB}-2$ vanishes in the stress-free state $\BB=\mathbf I$, it measures polymer stretching.
In the Newtonian phase, $\BB_h$ stays close to $\mathbf I$, while the viscoelastic phase is stretched almost everywhere.
The stretching is far from uniform. It is concentrated in elongated bands inside the viscoelastic domains, where $\tr{\BB_h}-2$ exceeds $10$ at $t=0.6$.
These bands are generated by the flow: when neighbouring domains retract or merge, the viscoelastic phase between them is stretched, and the stress persists for a time of order $\lambda_{-1}$ after the event.
At $t=0.9$, the stretched regions follow the curved viscoelastic strand on the left and the bridges between the domains of the other phase.
The associated tension acts along these strands in addition to the surface tension, which is consistent with the straight edges observed at $t=1.2$.

Figure~\ref{fig:ps-preservation}a shows the energies. The total energy decreases, and the elastic energy builds up once the flow sets in at $t\approx0.2$.
For $\lambda_{-1}=0.3$, it reaches up to $12.5\,\%$ of the mixing energy, compared with $2.0\,\%$ for $\lambda_{-1}=0.03$.
Its maximum at $t\approx0.83$ follows shortly after the maximum of the kinetic energy at $t\approx0.76$, and it temporarily exceeds the kinetic energy. This indicates that part of the kinetic energy is stored elastically before it is dissipated.

Despite the topological changes and the strong stretching, the scheme remains robust.
For $\lambda_{-1}=0.3$ and $0.03$, the smallest nodal eigenvalues of $\BB_h$ are $0.08$ and $0.50$ for $t\le1.2$ (Figure~\ref{fig:ps-preservation}b), so that $\BB_h$ remains positive definite.
The phase mass is conserved up to machine precision, and $S_E^{n+1,2}\le0$ holds in every time step.

We emphasise that this comparison is qualitative.
The morphology depends on the random initial data, and from $t\approx0.9$ on, the domains are comparable in size to the periodic domain.

A quantitative study of the coarsening would require larger domains and averages over many realisations.

\FloatBarrier   
\section*{Statements and Declarations}

\paragraph{Acknowledgements.}
This work originated from discussions during A.B. ~'s visit to the University of Regensburg in 2025. A.B.~gratefully acknowledges the hospitality and support received during his visits to Regensburg. 

\paragraph{Funding.}
D.T.~was partially supported by the Research Training Group 2339 IntComSin of the Deutsche Forschungsgemeinschaft (DFG, German Research Foundation) -- Project-ID 321821685. A.B. acknowledges funding from the Mainz Institute of Multiscale Modeling (M3ODEL). This work was also supported by the German Research Foundation (DFG) within the Priority Programme SPP 2256 under the project ``Variational quantitative phase-field modelling and simulation of powder bed fusion additive manufacturing'' (project number 441153493). Further support was provided by the RMU through MULTIMIX and the Gutenberg Research College.

\paragraph{Data and Code Availability.}
The code and data are available on reasonable request.

\paragraph{Use of AI Tools.}
AI tools (Claude Opus 5.5, Anthropic) were used only for spell check and editing. All mathematical results, proofs and numerical experiments were created and implemented by the authors, who take full responsibility for the content of the paper.

\bibliographystyle{plainurl}
\bibliography{lit}

\end{document}